\documentclass{article}
\usepackage{amsmath}
\usepackage{amsthm}
\usepackage{amssymb,comment}
\usepackage{color}
\usepackage{graphicx}
\usepackage{apptools}
\usepackage{chngcntr}

\usepackage{yfonts}
\usepackage{hyperref}
\hypersetup{
    colorlinks=true,
    linkcolor=blue,
    filecolor=magenta,      
    urlcolor=cyan,
    }
\usepackage[backend=biber]{biblatex}
\usepackage{xurl}
\usepackage{hyperref}
\newtheorem*{remark}{Assumption}

\newtheorem{thm}{Theorem}
\newtheorem{lemma}[thm]{Lemma}

\newtheorem{ex}[thm]{Example}
\newtheorem{corollary}[thm]{Corollary}
\newtheorem{defi}[thm]{Definition}
\newtheorem{prop}[thm]{Proposition}
\newtheorem{rk}[thm]{Remark}

\AtAppendix{\counterwithin{thm}{section}}
\AtAppendix{\counterwithin{equation}{section}}

\newcommand{\rr}{{\mathbb{R}}}

\newcommand{\nn}{{\mathbb{N}}}

\newcommand{\E}{{\mathbb{E}}}

\newcommand{\mM}{{\mathbb{M}}}
\newcommand{\PP}{{\mathbb{P}}}
\newcommand{\wW}{{\mathbb{W}}}
\newcommand{\QQ}{{\mathbb{Q}}}
\newcommand{\e}{\varepsilon}
\newcommand{\vip}{\vskip.2cm}
\newcommand{\indiq}{\hbox{\rm 1}{\hskip -2.8 pt}\hbox{\rm I}}
\newcommand{\dd}{{\rm d}}

\newcommand{\cX}{{\mathcal{X}}}
\newcommand{\cG}{{\mathcal{G}}}

\newcommand{\cZ}{{\mathcal{Z}}}

\newcommand{\cU}{{\mathcal{U}}}
\newcommand{\cR}{{\mathcal{R}}}
\newcommand{\cL}{{\mathcal{L}}}

\newcommand{\cM}{{\mathcal{M}}}
\newcommand{\cN}{{\mathcal{N}}}
\newcommand{\cF}{{\mathcal{F}}}
\newcommand{\cP}{{\mathcal{P}}}
\newcommand{\cA}{{\mathcal{A}}}
\newcommand{\cI}{{\mathcal{I}}}
\newcommand{\cB}{{\mathcal{B}}}

\newcommand{\cH}{{\mathcal{H}}}
\newcommand{\cD}{{\mathcal{D}}}
\newcommand{\cJ}{{\mathcal{J}}}
\newcommand{\cE}{{\mathcal{E}}}

\newcommand{\ig}{[\![}
\newcommand{\id}{]\!]}

\newcommand{\bla}{\color{black}}

\newcommand{\gM}{\mathfrak{M}}
\newcommand{\gC}{\mathfrak{C}}
\usepackage{todonotes}

\begin{document}

\title{A pathwise Large Deviation Principle for Mean-Field Branching diffusion processes}

\author{
Giovanni Conforti\thanks{Dipartimento di Matematica ``Tullio Levi-Civita'',
Università degli Studi di Padova, 
Via Trieste 63, 35121 Padova, Italy.
Email: giovanni.conforti@unipd.it}
\and
Yoan Tardy\thanks{CMAP, École Polytechnique, CNRS, Institut Polytechnique de Paris, 91120 Palaiseau, France. Email: yoan.tardy@polytechnique.edu}
\and
Milica Toma\v{s}evi\'{c}\thanks{CMAP, École Polytechnique, CNRS, Institut Polytechnique de Paris, 91120 Palaiseau, France. Email: milica.tomasevic@polytechnique.edu}
}

 \maketitle
\begin{abstract}
  We establish a large deviation principle for the empirical path distribution of a system
of interacting branching diffusion processes. Each individual evolves according to a
stochastic differential equation, and dies at a given rate and is replaced by a random
number of new individuals. The drift, the diffusion matrix and the branching rates all
depend on the empirical measure of the living particles. Our result holds under suitable
growth and regularity assumptions, and gives the first large deviation principle for such
systems. The proof follows the weak convergence approach of Budhiraja, Dupuis and Fischer,
and uses a variational representation for functionals of both Brownian motion and Poisson
random measures to handle demographic events. As an
application, we obtain a variational characterization of the most likely evolution of a
system of interacting branching Brownian motions conditioned on its configurations at two
times. This formulates the Schr\"odinger problem for branching systems and connects with
regularized unbalanced mass transport.   
\end{abstract}

\medskip
\noindent\textbf{2020 Mathematics Subject Classification:}
60F10, 60J80, 60K35, 60J60, 49Q22.

\medskip
\noindent\textbf{Keywords:}
large deviations, branching diffusions, mean-field interaction, McKean–Vlasov, propagation of chaos, weak convergence approach.

\tableofcontents

\section{Introduction}

Systems of branching diffusion processes \cite{athreyaBranchingProcesses1972} are a fundamental tool for modeling complex biological phenomena \cite{BansayeMeleard2015}. More recently, they have found applications in other research fields, including stochastic control and game theory \cite{kharroubiStochasticTargetProblem2024,claisseOptimalControlMcKeanVlasov2025}, stochastic optimal mass transport \cite{baradat_lavenant_2025}, and generative modeling \cite{grau2026generative}.
The evolution of a system of branching diffusive particles is governed by three ingredients: a drift field $b$, a diffusion matrix $\sigma$, and branching rates $\gamma$ regulating demographic events. Informally, each living individual follows the trajectory of a stochastic differential equation with drift $b$ and diffusion matrix $\sigma$ until it dies and is replaced by a random number of new individuals.
As in classical McKean--Vlasov theory, interactions between individuals are of mean-field type, meaning that both $b$ and $\sigma$ depend on the empirical measure of the living particles. Importantly, in the setting of the present work, the branching rates $\gamma$ also feature the same kind of mean-field dependence.

In the limiting large population regime where the initial size $N$ of an exchangeable system of diffusion processes goes to infinity, its empirical measure normalized by this initial size $N$ is expected to converge to the solution of a deterministic non-linear PDE of Fokker--Planck type with an additional nonlocal reaction term in the presence of branching.  This law of large numbers is equivalent, for exchangeable systems without branching, to the propagation of chaos \cite{sznitman2006topics} where one also characterizes the trajectorial limit as a solution to a non-linear SDE of McKean--Vlasov type. Considerable progress has been made towards rigorous propagation of chaos results for interacting diffusions without branching in different settings, see the review  \cite{chaintron2022propagation}. With branching, large population limits towards the corresponding PDE start with the foundational work of \cite{FournierMeleard2004}. Since then, there has been a lot of work in this direction,  for a more recent setting treating several interacting subpopulations of diffusion processes see for example \cite{FontbonaMeleard2015}. However, the first trajectorial propagation of chaos results taking demographic events into account have appeared only much more recently \cite{FontbonaMunoz2022,claisseMcKeanVlasovBranchingDiffusion2024,caoQuantitativeWeakPropagation2026}. 
There the limiting process is itself a system of branching diffusion processes  non linear in the sense that  drift, diffusion and branching rate depend on the law of the empirical measure of the individuals.

\paragraph{Large deviations for branching diffusion processes} A natural next step in the analysis of the limiting behavior of interacting diffusions is to establish a large deviations principle (LDP). Intuitively, if we describe the size of the system through a scale parameter $N$, the LDP states that, as $N\rightarrow+\infty$, the probability of the system following a given trajectory different from its mean-field limit is exponentially small in $N$. The exponential decay rate depends on the trajectory one wishes to observe what is called the rate function. The first LDPs for systems of interacting diffusions were derived in the seminal works of Tanaka \cite{tanaka1984limit} and of Dawson and G\"artner \cite{dawsont1987large}. 
Since then, many other important contributions have followed; see \cite{chaintron2022propagationii} for a survey of recent results in this direction.

The primary goal of this paper is to establish the first large deviation principle for the empirical path distribution of interacting branching diffusion processes. This is achieved in Theorem \ref{mainthm} under suitable growth and regularity assumptions, which we shall make precise later. This result advances our understanding of rare events for branching diffusions 
and opens up new perspectives in stochastic mass transport. Indeed, the authors of \cite{baradat_lavenant_2025} have already explored the idea of relying on branching diffusions to construct a model for regularized unbalanced mass transport. The problem they consider there can be seen to be equivalent to that of minimizing the rate function \eqref{eq:cout} under constraints on the marginal distributions of the system at times $0$ and $T$. Doing so amounts to formulating a version of the Schr\"odinger problem \cite{LeoSch} for branching Brownian motion without interaction. Our large deviation principle shows that, if one wants to find the most likely evolution of a system of \textit{interacting} branching Brownian motions conditionally on the observation of its configuration at times $0$ and $T$, the natural thing to do is to optimize the corresponding version of \eqref{eq:cout}. This yields an optimization problem that naturally formulates Schr\"odinger's original question \cite{Schr32} for branching systems. It is the branching analogue of the mean-field Schr\"odinger problem introduced in \cite{backhoff2020mean}, which deserves to be studied in depth in future work.

\paragraph{Proof strategy.}
The proof closely follows the strategy of Budhiraja--Dupuis--Fischer \cite{bdf}, but several additional difficulties arise in our setting. 
First, since the driving noise is not purely Brownian but also includes a Poissonian component, we use the variational representation introduced by Budhiraja--Dupuis--Maroulas \cite{bdm}, rather than the classical Brownian representation of Bou\'e--Dupuis \cite{boue1998variational}. Second, the space $\gM$ of trajectories has a more abstract structure, making the topological analysis considerably more involved. Third, the use of jump processes to encode demographic events introduces discontinuities in the martingale problem associated with the controlled propagation of chaos, making the passage to the limit in this martingale problem more delicate. Fourth, recovering the full Poisson point process in the limit requires the construction of a new functional that captures the Poissonian randomness while retaining all of its information in the limiting procedure. Finally, in order to avoid dealing with infinitely many individuals, we stop the process when the population size exceeds a prescribed threshold. 
For a fixed $T$, one expects only a finite, and typically small, number of individuals to be born during $[0,T]$. Nevertheless, working with a stopped process in the large deviation analysis requires a rigorous justification for removing this localization at the level of the limiting problem. We provide this justification in Section \ref{sec:justif}.

\section{Preliminary Notations}
We introduce some notation here that we will need shortly. 
\begin{itemize}
    \item For $a\in \nn$, $b\in \nn$ such that $a\le b$, we will denote by $\ig a,b\id$ the set $\{ a ,a+1,\dots, b-1,b\}.$
    \item For all $x$, $y \in \rr$, we set $|x,y| = (x\wedge y, x\vee y)$.
\item If $f : \cU\times\rr^d \to \rr$ and $\mu = \sum_{i=1}^p \delta_{x_i} \in \cM_f(\cU\times \rr^d)$ then we denote $\langle f,\mu\rangle = \sum_{i=1}^p f(x_i)$.
    \item We use the so-called Ulam-Neveu-Harris notation for trees
$$
\cU = \cup_{n\ge 0} (\nn^*)^n,
$$
with the convention $(\nn^*)^0 = \{ \emptyset \}$.
\item An element $i=(i_1,\dots,i_n)$ of $\cU$ should be thought of as the label of the $i_n$-th son of the element labeled by $(i_1,\dots,i_{n-1})$, the label of the first ancestor being $\emptyset$. 
\item If $i = (i_1,\dots, i_n) \in \cU$, we set $|i| = n$ and call it the generation of $i$ and if $i = (i_1,\dots i_n)$, $j = (j_1,\dots j_m)\in \cU$, we write $ij = (i_1,\dots i_n, j_1,\dots j_m)$ for the concatenation of $i$ and $j$. In particular, $i\emptyset = i$. Moreover if $j\in \nn^*$ by a slight abuse of notation we write $ij$ instead of $(i_1,\dots,i_n,j)$. For any $i = (i_1,\dots i_n) \in \cU \setminus \{ \emptyset\}$, we write $i^- = (i_1,\dots i_{n-1})$ if $n\ge 2$ and $i^- = \emptyset$ if $n=1$. 
\item We equip $\cU$ with a graph structure: we say that if $i$, $j\in \cU$, there is an edge between $i$ and $j$ if and only if $i = j^-$ or $j = i^-$. Finally, we endow $\cU$ with the topology induced by the graph distance $d_\cU$. We equip $\cU\times \rr^d$ with the product topology that is induced by the metric 
$$
((i,x),(j,y)) \in (\cU\times \rr^d)^2\mapsto d_\cU(i,j) \vee \|x-y\|.
$$
\item We set 
$$
\cM_f(\cU\times\rr^d) = \{ \sum_{p=1}^m \delta_{i_p,x_p}, m\in \nn, (i_p,x_p)_{p\in \ig 1,m\id} \in (\cU\times^rr^d)^{\ig 1,m\id} \}
$$
the set of measures on $\cU\times \rr^d$ only composed of finite number of dirac masses. We equip it with the distance $\dd_{LP} = \dd_{LP}' /(1+\dd_{LP}')$, where $\dd_{LP}'$ is the L\' evy-Prokhorov distance associated with the usual topology on $\cU\times\rr^d$.  This distance is topologically equivalent to $\dd_{LP}'$ and $\cM_f(\cU\times\rr^d)$ is still a Polish space when endowed with this metric but $\dd_{LP}$ has the advantage of being bounded.
\item We denote $\cM(\cU\times \rr^d)$ the set of finite measures on $\cU\times \rr^d$ and $\cX := \cD([0,T], \cM(\cU\times \rr^d))$, the space of c\`adl\`ag  $\cM(\cU\times \rr^d)$-valued process. 
\item Let $\Lambda '$ be the set of increasing function $\lambda$ mapping $\rr_+$ into $\rr_+$ (in particular, $\lambda (0) = 0$, $\lim_{t\to \infty} \lambda (t) = \infty$ and $\lambda$ is continuous). Let $\Lambda$ be the set of Lipschitz continuous functions $\lambda \in \Lambda '$ such that
$$
\gamma (\lambda) = \sup_{t>s \ge 0} \Big| \log\Big( \frac{\lambda (t) - \lambda (s)}{t-s}\Big) \Big|< \infty. 
$$
For $x$, $y \in \cX_\infty:= \cD(\rr_+,\cM_f(\cU\times \rr^d))$, define, 
\begin{align}\label{distancebp}
d(x,y) = \inf_{\lambda \in \Lambda} \Big[ \gamma (\lambda) \vee \int_0^\infty e^{-u}d(x,y,\lambda,u) \dd u \Big],
\end{align}
where 
$$
d(x,y,\lambda,u) = \sup_{t\ge 0} \dd_{LP}(x(t\wedge u),y(\lambda(t) \wedge u))
$$
The space $\cX_\infty$ equipped with the distance $d$ is a Polish space. Observe that since $\cX$ is a closed set of $\cX_\infty$ for this topology (see \cite{ek}), then $(\cX,d)$ is also a Polish space.
\item for all $m\in \cD([0,T],\cM_f(\cU\times \rr^d))$, all $t\in [0,T]$, we denote $\cN_t(m) = \{i\in \cU : m_t(\{i\}\times \rr^d) >0\}$ the set of live individual at time $t$.
\item Let $(\cX_i,\cF_i)_{i\in I}$ a family of measurable spaces with $I$ a countable set. If $\mu$ is a measure on the product space $\prod_{i\in I}\cX_i$ endowed with the product $\sigma$-algebra , then we denote for all $i\in I$, $\mu^{\cX_i}$ the measure such that $\mu^{\cX_i}(A) = \mu (\prod_{j\in I\setminus \{i\}} \times A )$ for all $A\in \cF_i$.
\end{itemize}

\section{Main results and definitions }\label{sec:mainresults}
Fix $N\ge 1$ and $K\ge 2$. In this work, we establish 
a large deviation principle for a system of  $N$ interacting measure-valued processes that track the evolution in time of diffusion processes with demographic events.  This system  will be called  \textit{interacting branching diffusion} ($\mathrm{IBD}$) and we start by introducing it in a general way.
Informally, the dynamics of the individuals in the system is as follows: during its lifetime, an individual $i\in \cU$ follows a diffusion process with given drift and diffusion coefficients until it gets replaced by $k\in \ig 0,K\id$ new individuals. The dynamics of the system is of mean-field type. That is, the drift and diffusion matrix of each individual and the rate at which demographic events occur depend on the state of the population.


\vip
 Let $(\Omega,\cF, (\cF_t)_{t\in [0,T]},\PP)$ be a given filtered probability space. To model the demographic events, we consider possibly random $(\cF_t)_{t\in [0,T]}$-adapted intensities, $q = (q^j_k)_{j\in \cU,k\in \ig 0,K\id}$. Let $i\in \cU$, $k\in \ig 0,K\id$. Here, $q^{i}_{k}(s)\dd s$ is the rate at which the $i$-th individual gives birth to $k$ offspring. The time at which this event occurs corresponds to the first jump time of the following (thinned) Poisson process, 
\begin{equation}
    \label{def:jumpprocess}
    N^{q,i, k}_t := \int_0^t\int_\cD\indiq_{i=j, k=\ell, r\le q^i_k(s)}\overline N (\dd s, \dd j,\dd \ell,\dd r), \quad t\ge 0,
\end{equation}
where $\overline N$ is a Poisson measure on $[0,T]\times  \cU\times \ig 0,K\id\times \rr_+ $ ( with $\cD :=\cU\times \ig 0,K\id\times \rr_+ $) with intensity  $ \dd s\otimes \sum_{i\in \cU} \delta_i\otimes \sum_{k= 0}^K \delta_k\otimes \dd r$. The following definition is introduced since through our work we will use different probability spaces because we will work with weak convergences and stochastic control.
\begin{defi}\label{def:stobasis}
For all $N\ge 1$, $(\Omega,\cF,(\cF_t)_{t\in[0,T]}, \PP,(B^p,\bar{N}^p)_{p\in \ig 1,N\id})$ is a stochastic basis if 
\begin{itemize}
\item[i)] $
 (\Omega,\cF,(\cF_t)_{t\in [0,T]},\PP)
$ is a filtered probability space satisfying the usual conditions.
\item[ii)] $(B^p)_{p\in \ig 1,N\id}:=((B^{p,i}_t)_{t\in [0,T]})_{p\in \ig 1,N\id,i\in \cU}$ is a family of i.i.d $d$-dimensional  $(\cF_t)_{t\in [0,T]}$-adapted standard Brownian motions,
\item [iii)] $(\overline N^p)_{p\in \ig 1,N\id}$ is a family of i.i.d Poisson point processes with intensity measure $\dd s\otimes\sum_{i\in \cU} \delta_i \otimes \sum_{k\in \ig 0,K\id} \delta_k\otimes  \dd r$, independent from $(B^{p})_{p\in \ig 1,N \id}$, such that $((\overline N^p([0,t)\times \cdot))_{p\in \ig 1,N\id})_{t\in [0,T]}$ is $(\cF_t)_{t\in [0,T]}$-adapted.
\end{itemize}
\end{defi}
The path we will consider does belong to $\cX$ but enjoys some additional properties. This is the reason we introduce the notion of {\it Branching Path}, which is a more precise description of the space where lie the trajectories of our process of interest. 
A Branching Path is an element of $\cX$ for which is encoded a certain genealogy in its labels and positions at birth. 
\begin{defi}\label{def:bp}
We say that $x\in \cX$ is a {\it branching path} if for all $t\in [0,T]$, we have that $x_t \in \cM_{f}(\cU\times \rr^d)$ and if there exists $m(x)\ge 2$, $0=t_1(x)<t_2(x)<\dots <t_{m(x)}(x) =T$ and a sequence $(\cN_k(x))_{k\in \ig 0,m(x)\id}$ of subsets of $\cU$ such that
\begin{itemize}
\item[$(i)$] there exists $n(x)\ge 1$ such that $\cN_0(x) = \ig 1, n(x)\id$,
\item[$(ii)$] for all $k\in \ig 0,m(x)-3\id$, there exists an element $i_k(x)\in \cN_k(x)$, an integer $m_k(x)\in \nn \setminus \{ 1\}$ such that if $m_k(x)\ge 2$,  
$$
\cN_{k+1}(x) = (\cN_k(x)\setminus \{i_k(x)\})\cup \{ i_k(x)\ell, \ell \in \ig 1,m_k(x)\id\},
$$ 
and if $m_k(x) = 0$, then $\cN_{k+1}(x) = \cN_k(x)\setminus \{i_k(x)\}$,
\item[$(iii)$] for all $k\in \ig 0,m(x)\id$, there exists a family 
$$
\{ (z^i_t(x))_{t\in [t_k(x),t_{k+1}(x)]}, i\in \cN_k(x) \},
$$
of elements of $C([t_k(x),t_{k+1}(x)],\rr^d)$ such that for all $k\in \ig 1,m(x)\id$, all $i\in \cN_k(x)$, $z^i_{t_k(x)}(x) = z^{i^-}_{t_k(x)}(x)$ and for all $t\in [t_k(x),t_{k+1}(x)]$, 
$$
x_t = \sum_{i\in \cN_k(x)} \delta_{(i,z^i_t(x))}.
$$ 
\end{itemize}
\end{defi}

We set $\gM$ the set of branching paths. Let $\triangle$ be a cemetery point. We can define the applications $m :\gM \to \nn\setminus \{0,1\}$, $t_k : \gM \to [0,T]\cup\{\triangle\}$, $\cN_k : \gM \to \cP(\cU)\cup\{\triangle\}$, $m_k : \gM \to \nn\setminus \{ 0,1\}\cup\{\triangle\}$, $z^i : \gM \to C([t_k(x),t_{k+1}(x)],\rr^d)\cup \{ \triangle\}$,   such that if $x\in \gM$, $m(x)$, $t_k(x)$, $\cN_k(x)$, $m_k(x)$, $z^i(x)$ are as above if it makes sense or equal to $\triangle$ otherwise.

\vip
 
We proceed with the precise definition of an IBD. The formalism is a bit technical, but just stipulate that we are defining a collection of interacting diffusions indexed by $N\geq 1$ different trees. We set $\wW = C([0,T],\rr^{d})^{\cU}$ and 
\begin{align*}
    \mM := \mM( &[0,T]\times \cD) = \Big\{ \sigma\mbox{-finite measure } m \mbox{ on } [0,T]\times \cD\\
&\mbox{ such that for all } (i,k,s,r)\in [0,T]\times \cD, m(\{i,k,s,r\}) \in \nn \Big\}.
\end{align*}
Let us fix the drift $b: \rr^d \times \cP( \cM(\cU\times \rr^d))\to \rr^d$, the diffusion matrix $\sigma: \rr^d \times \cP( \cM(\cU\times \rr^d))\to \rr^{d\times d}$, and for $k\in \ig 0,K\id$, $\gamma_k: \rr^d \times \cP( \cM(\cU\times \rr^d)) \to \rr_+$ the rate for one individual to die and giving birth to $k$ offspring. The assumptions on the coefficients will be made precise below. We set 
\begin{defi}[$N$-IBD]\label{def:IBD}
Let  $N\ge 1$, $K\ge 2$, $\nu^N_0 = (\tilde \nu^1_0, \dots, \tilde\nu^N_0)\in (\cP(\rr^d))^N$. We say that 
\begin{equation*}
(\Omega,\mathcal{F},(\mathcal{F}_t)_{t\in [0,T]},\PP, (B^p,\bar{N}^p)_{p\in \ig 1,N\id},\mu^N)
\end{equation*}
is a $N$-$\mathrm{IBD}$ if the following holds.
\begin{enumerate}
\item[i)] The tuple $(\Omega,\mathcal{F},(\mathcal{F}_t)_{t\in [0,T]},\PP, (B^p,\bar{N}^p)_{p\in \ig 1,N\id})$ is a stochastic basis on which are defined $\mu^N \in \cP(\gM\times \wW\times \mM)$ and $((m^p_t)_{t\in [0,T]})_{p\in \ig 1,N\id}\in \gM$ where
$$
\mu^N = \frac1N \sum_{p=1}^N \delta_{((m^p_{t})_{t\in [0,T]},B^p, \overline{N}^p)}.
$$
\item[ii)] For all $p\in \ig 1,N\id$, $(m^p_t)_{t\in [0,T]}$ is a $(\cF_t)_{t\in [0,T]}$-adapted process characterized as follows:
\begin{itemize}
\item Consider for all $s\in [0,T]$, all $i\in \cU$, all $k\in \ig 0,K\id$, \[q^{p,i}_k(s) = \indiq_{i\in \cN_s(m^p)}\gamma_k(X^{p,i}_s,\mu^{\gM,N}_s)\] 
where $\mu^{\gM,N}_s := \frac1N \sum_{p=1}^N \delta_{m^p_s}$ and the corresponding process $(N^{q^p,i,k}_t)_{t\in [0,T]}$ built from $\overline N^p$ as in \eqref{def:jumpprocess}. If  $(N^{q^p,i,k}_t)_{t\in [0,T]}$ jumps at time $t$, then 
\begin{itemize}
    \item if $i\notin \cN_t(m^p)$ nothing happens, i.e. $\cN_{t}(m^p) = \cN_{t-}(m^p)$,
    \item if $i\in \cN_t(m^p)$ and $k\ge 1$, the individual $i$ is removed from $\cN_t(m^p)$ and replaced by $i1,\dots, ik$, i.e. $\cN_{t}(m^p) = (\cN_{t-}(m^p)\setminus \{i\})\cup \{i1,\dots,ik\}$
    \item if $i\in \cN_t(m^p)$ and $k=0$, $i$ is removed without being replaced, i.e., $\cN_{t}(m^p) = \cN_{t-}(m^p)\setminus \{i\}$.
\end{itemize}
\item there exists a family of $\rr^d$-valued processes $((X^{p,i}_t)_{t\in [0,T]})_{i\in \cU,p\in \ig 1,N\id}$ such that for all $t\in [0,T]$, 
$$
m^p_t = \indiq_{|\cN_t(m^p)|<\infty} \sum_{i\in \cN_t(m^p)} \delta_{(i,X^{p,i}_t)},
$$
and for all two consecutive jump times of $(\cN_t(m^p))_{t\in [0,T]}$ $T_1$ and $T_2$, we have for all $i\in \cN_{T_1}(m^p)\setminus \cN_{T_1-}(m^p)$,
\begin{align*}
 X^{p,i}_t = X^{p,i^-}_{T_1^-} + \int_{T_1}^t \sigma (X^{p,i}_s,\mu^{\gM,N}_s )\dd B^{p,i}_s +\int_{T_1}^t  b(X^{p,i}_s,\mu^{\gM,N}_s )\dd s,\quad \mbox{ for all } t\in [T_1,T_2],
\end{align*}
and for all $i\in \cN_{T_1}(m^p)\cap \cN_{T_1-}(m^p)$,
\begin{align*}
 X^{p,i}_t = X^{p,i}_{T_1^-} + \int_{T_1}^t \sigma (X^{p,i}_s,\mu^{\gM,N}_s )\dd B^{p,i}_s +\int_{T_1}^t  b(X^{p,i}_s,\mu^{\gM,N}_s )\dd s,\quad \mbox{ for all } t\in [T_1,T_2],
\end{align*}
where $(X^{p,\emptyset} _0)_{p\in \ig 1,N\id} $ follows the law $\tilde\nu^1_0\otimes \dots\otimes \tilde\nu^N_0$.
\end{itemize}
\end{enumerate}

\end{defi}

\vip

Our main goal is to show that a large deviation principle holds for $(\mu^{\gM,N}_t)_{t\in [0,T], N\geq 1}$, where for all $N\ge 1$, $\mu^{\gM,N}$ is issued from a $N-\mathrm{IBD}(\nu^N_0,\sigma,b,\gamma)$  with $\sigma$, $b$, $\gamma$ smooth in a sense that will be made precise below, and $\nu^N_0 \to \nu_0 \in \cP(\rr^d)$ in the weak sense. 

Following \cite{bdf}, we will do so by showing that the Laplace principle holds for  $(\mu^{\gM,N}_t)_{t\in [0,T], N\geq 1}$, which is equivalent, see \cite{bde}-Section 1.2.
In order to state our main result, we need to introduce the notion of {\it controlled McKean-Vlasov branching diffusion} ($\mathrm{CMVBD}$). It is simply a controlled version of the mean-field limit of ($\mathrm{IBD}$) (see Definition \ref{def:MVBD} below).  Let us start with the set of admissible controls with respect to a given filtration that will be made precise later.

\vip

Fix $(\Omega,\cF,(\cF_t)_{t\in [0,T]},\PP,(B^p,\overline N^p)_{p\in \ig 1,N\id})$ a stochastic basis as in Definition \ref{def:stobasis}. We define $\mathrm{Adm}$ as the set of couples $\beta = (u,q)$ of predictable processes for the filtration $(\cF_t)_{t\in [0,T]}$ where $u = (u^i)_{i\in \cU}$, $q = (q^i)_{i\in \cU}$ for all $i\in \cU$, $u^i : [0,T] \to \rr^{d}$ and $q^i = (q^i_k)_{k\in \ig 0,K\id} : [0,T] \to \rr_+^{\ig 0,K\id}$ are measurable. Here $u$ represents a potential control of the (Brownian) trajectories, and $q$    a potential control of the branching events.

\vip

\begin{defi}[CMVBD]\label{def:CMVBD}
Let $K\ge2$, $\nu_0 \in \cP(\rr^d)$. We say that the tuple
$$
(\Omega,\cF,(\cF_t)_{t\in [0,T]},\PP, \beta,(m_t(\beta))_{t\in [0,T]},B, \overline N )
$$
is a $\mathrm{CMVBD}$ if the following holds.
\begin{enumerate}
    \item[i)] $(\Omega,\cF,(\cF_t)_{t\in [0,T]},\PP,B,\bar N)$ is a stochastic basis on which is defined $(\beta,(m_t(\beta))_{t\in [0,T]})$.
\item[ii)] $\beta$ is an element of $\mathrm{Adm}$ and we write $\beta = (u,q)$,
\item[iii)]  $m(\beta) \in \gM$ is a $(\cF_t)_{t\in [0,T]}$-adapted process defined as follows
\begin{itemize}
\item for all $s\in [0,T]$, all $i\in \cU$, all $k\in \ig 0,K\id$,
\begin{equation}
    (q\gamma)^{i}_k(s)=q^{i}_k(s)\gamma_k(X^i_s,\mu^\gM_s(\beta)),
\end{equation}
where $\mu^\gM_s(\beta) = \cL(m_s(\beta))$ and the corresponding process $(N^{q\gamma,i,k}_t)_{t\in [0,T]}$ built from $\overline N$ (see \eqref{def:jumpprocess}). If  $(N^{q\gamma,i,k}_t)_{t\in [0,T]}$ jumps at the time $t$, then 
\begin{itemize}
    \item if $i\notin \cN_t(m(\beta))$ nothing happens, i.e. $\cN_{t}(m (\beta)) = \cN_{t-}(m(\beta))$,
    \item if $i\in \cN_t(m(\beta))$ and $k\ge 1$, the individual $i$ is removed from $\cN_t(m(\beta))$ and replaced by $i1,\dots, ik$, i.e. $\cN_{t}(m(\beta)) = (\cN_{t-}(m(\beta))\setminus \{i\})\cup \{i1,\dots,ik\}$
    \item if $i\in \cN_t(m(\beta))$ and $k=0$, $i$ is removed without being replaced, i.e., $\cN_{t}(m(\beta)) = \cN_{t-}(m(\beta))\setminus \{i\}$.
\end{itemize}
\item There exists a family of $\rr^d$-processes $((X^i_t)_{t\in [0,T]})_{i\in \cU}$ such that for all $t\in [0,T]$,
$$
m_t(\beta) = \indiq_{|\cN_t(m(\beta))|<\infty} \sum_{i\in \cN_t(m)} \delta_{(i,X^i_t)},
$$
and for all two consecutive jump times of $(\cN_t(m(\beta)))_{t\in [0,T]}$ $T_1$ and $T_2$, we have for all $i\in \cN_{T_1}(m(\beta))\setminus \cN_{T_1-}(m(\beta))$,
\begin{align}\label{eq:SDEbetweentimeMV}
 X^{i}_t = X^{i^-}_{T_1^-} + \int_{T_1}^t \sigma (X^{i}_s,\mu^{\gM}_s(\beta) )\dd B^{i}_s +\int_{T_1}^t  b(X^{i}_s,\mu^{\gM}_s(\beta) )\dd s,\quad \mbox{ for all } t\in [T_1,T_2],
\end{align}
and for all $i\in \cN_{T_1}(m(\beta))\cap \cN_{T_1-}(m(\beta))$,
\begin{align*}
 X^{i}_t = X^{i}_{T_1^-} + \int_{T_1}^t \sigma (X^{i}_s,\mu^{\gM}_s(\beta) )\dd B^{i}_s +\int_{T_1}^t  b(X^{i}_s,\mu^{\gM}_s(\beta) )\dd s,\quad \mbox{ for all } t\in [T_1,T_2],
\end{align*}
where $X_0^{\emptyset}$ follows the law $\nu_0$.
\end{itemize}

\end{enumerate}
\end{defi}
We will sometimes precise $\mathrm{CMVBD}(\nu_0,\sigma,b,\gamma)$ to specify the parameters.
\begin{rk}\label{rk:thetacuneloi}
(i) We will  write  $\mathrm{CMVBD}(x,\sigma,b,\gamma)$ instead of $\mathrm{CMVBD}(\nu_0,\sigma,b,\gamma)$ when $x\in \rr^d$ and $\nu_0 = \delta_x$.

 \vip

 (ii) One can alternatively consider $((N^{q,i,k}_t)_{t\in [0,T]})_{i\in \cU,k\in \ig 0,K\id}$ instead of the family of processes  $((N^{q\gamma,i,k}_t)_{t\in [0,T]})_{i\in \cU,k\in \ig 0,K\id}$ and the SDE
 $$
 X^i_t = X^{i^-}_{T_1^-} + \int_{T_1}^t \sigma (X^i_s,\mu^\gM_s(\beta)) \dd B^i_s  + \int_{T_1}^t u^i_s \dd s,
 $$
 instead of \eqref{eq:SDEbetweentimeMV} for example in the previous definition. We call such a process a $\mathrm{CMVBD}^*(\nu_0,\sigma,b,\gamma)$. This would be useful later on to include the drift in the control part in order to only deal with the second one.

 \vip

 (iii)  If on a filtered probability space $(\Omega,\cF,(\cF_t)_{t\in [0,T]},\PP)$, an admissible control $\beta$ and a family $N=(N^{i,k})_{i\in \cU,k\in \ig 0,K\id}$ of Poisson processes are given, one can define the same way as we did in Definition \ref{def:CMVBD} the tupple $(\Omega,\cF,(\cF_t)_{t\in [0,T]},\PP,\mu,\beta,W,N)$ which we will call a weak $\mathrm{CMVBD}^*$. Of course we define analoguously weak $\mathrm{CMVBD}$'s. 
\end{rk}

\vip

The set $\gM$ equipped with the inherited distance of $\cX$ is also a Polish space thanks to the following for which the proof is postponed to Appendix~\ref{sec:appBP}.
\begin{prop}\label{prop:ferme}
The set $\gM$ is a closed subset of $\gM$. Moreover, let $(x^n)_{n\ge 0}$ be a sequence of elements of $\gM$ converging to $x\in \gM$. Then for $n$ large enough, we have that $m(x^n) = m(x)$ and for all $k\in \ig 1,m(x)\id$, we have that $\cN_k(x^n) = \cN_k(x)$. Moreover, for all $k\in \ig 1,m(x)\id$, $t_k(x^n) \to t_k(x)$ and 
$$
\sup_{s\in [0,T] : \cN_s(x^n)=\cN_s(x)}\| (x^n)_s - x^i_s \| \to 0 \quad \mbox{ as } n\to \infty.
$$
\end{prop}
This additionaly implies that $\cP(\gM)$ is also a Polish space for the associated weak convergence topology. Let us remind the reader that an application $I:\cP(\gM) \to [0,\infty]$ is called a rate function if for all $M\in \rr_+$, the set $\{ \theta \in \cP (\gM) : I(\theta)\le M\}$ is compact. We say that a Laplace principle holds for $(\mu^{\gM,N}_t)_{t\in [0,T]}$ with rate function $I$ if for all continuous bounded $F : \cP(\gM) \to \rr$,
$$
-\frac1N \log \Big( \E\Big[ \exp ( -NF((\mu^{\gM,N}_t)_{t\in [0,T]}))\Big]\Big) \to \inf_{\theta \in \cP(\gM)} \{I(\theta)+F(\theta)\} \mbox{ as } N\to \infty.
$$
According to \cite[Corollary 1.2.5]{bde}, it is sufficient to prove the last equality for all $F:\cP(\gM) \to \rr$ which are bounded and Lipschitz.

\vip

A last notion we introduce to express our Laplace principle is the notion of relaxed controls. Then we will give our main hypothesis and state our main result. 

\vip

 We set $E_1$ set of sequences $(x_i)_{i\in \cU}$ with values in $\rr^{d}$  and $E_2$ the set of sequences $(y^i_k)_{i\in \cU,k\in \ig 0,K\id}$ with values in $\rr_+$. These spaces are provided with the norms
\begin{gather*}
\|\cdot\|_{E_1} : x \in E_1 \mapsto \Big[\sum_{i\in \cU} \|x^i\|^2\Big]^{1/2},\\
\|\cdot\|_{E_2} : y \in E_2 \mapsto \sum_{i\in \cU}\sum_{k= 0}^K y^i_k.
\end{gather*}

We set $\cR$ to be the set of all positive
measures $\rho$ on $\cB(E_1\times E_2 \times [0, T ])$ such that $\rho(E_1\times E_2 \times [0, t]) = t$ for all $t \in [0, T ]$. We will call it the space of all
deterministic relaxed controls on $E_1\times E_2\times [0, T]$. Since $\cB (E_1\times E_2 )$ is countably
generated, the time derivative of $\rho$ exists almost everywhere and is a measurable
mapping $\rho_t : [0, T ] \to \cP (E_1\times E_2 )$ such that $\rho(\dd t,\dd x,\dd y) = \rho_t (\dd x, \dd y) \dd t.$

\vip

Denote by $\cR_1$ the space of deterministic relaxed controls with finite first moments, that is,
$$
\cR_1 = \Big\{ \rho\in \cR : \int_{[0,T]\times E_1\times E_2}(\|x\|_{E_1} + \|y\|_{E_2}) \rho(\dd t,\dd x,\dd y) < \infty\Big\}.
$$
We equip $\cR_1$ with the topology of
weak convergence of measures and of first moments. This topology turns $\cR_1$ into a Polish space (see \cite{r} Section 6.3). Taking a relaxed control $\rho$, we set for all $t\ge 0$, 
$$
u(t) = \int_{E_1\times E_2} x \rho_t(\dd x, \dd y)\in E_1 \quad \mbox{ and } \quad q(t) = \int_{E_1\times E_2} y \rho_t(\dd x, \dd y)\in E_2.
$$

\vip

\begin{rk}\label{rk:rigidetorelaxed}
From now on, we always consider Definition~\ref{def:CMVBD} with relaxed controls, meaning we call a tuple
$$
 (\Omega,\cF,(\cF_t)_{t\in [0,T]},\PP,\rho,m(\rho),B,\overline N)
$$
a $\mathrm{CMVBD}(\nu,\sigma,b,\gamma)$ any  tuple such that
$$
 (\Omega,\cF,(\cF_t)_{t\in [0,T]},\PP,\beta, m(\rho))
$$
is a $\mathrm{CMVBD}(\nu,\sigma,b,\gamma)$ where $\beta = (u,q)$ with for all $t\in [0,T]$,
$$
u(t) = \int_{E_1\times E_2} x \rho_t(\dd x, \dd y)\quad \mbox{ and }\quad q(t) = \int_{E_1\times E_2} y \rho_t(\dd x, \dd y).
$$
\end{rk}

\vip

We set $\cZ = \gM\times \cR_1\times \wW\times \mM$ which we endow with the product topology making it a Polish space. Thus, if $(\Omega,\cF,(\cF_t)_{t\in [0,T]},\PP,\beta,m(\beta), B, \overline N)$ is a $\mathrm{CMVBD}(\nu_0,\sigma,b,\gamma)$, then we can naturally associate it to $\Theta \in \cP(\cZ)$ which is the law of $(m(\beta),\beta,B, \overline N)$. Moreover, recalling Remark \ref{rk:thetacuneloi}-(iii), if $(\Omega,\cF,(\cF_t)_{t\in [0,T]},\PP,\beta,m(\beta), B, N)$ is a weak $\mathrm{CMVBD}(\nu_0,\sigma,b,\gamma)$, then we can naturally associate it to $\Theta \in \cP(\cZ_w)$ which is the law of $(m(\beta),\beta,B, N)$  with $\cZ_w =  \gM\times \cR_1\times \wW\times \mM_w$ (with $\mM_w = \cD([0,T], \nn )^{\cU\times\ig 0,K\id}$) equipped with the Borel $\sigma$-algebra for the product topology.

\vip

Denote  for all $(a_k)_{k\in \ig 0,K\id}$, $(b_k)_{k\in \ig 0,K\id}\in \rr_+^{\ig 0,K\id}$, 
    \begin{equation}
        \label{eq:h}
         h(a|b) = \sum_{k=0}^K \Big[\frac{a_k}{b_k} \log \Big( \frac{a_k}{b_k} \Big) - \frac{a_k}{b_k} + 1\Big]b_k,
    \end{equation}
    where, by convention, $0\log 0-0+1=1$ and $\infty \log (\infty) - \infty +1 = \infty$. We are ready to give our main result. The main assumptions will be given directly after.

\begin{thm}\label{mainthm}
Suppose that Assumption $\text{(A)}$  holds. For $\Theta\in \cP(\cZ)$, let 
 \begin{align}\label{eq:cout}
   \gC(\Theta):= \int_\cZ& \int_0^T\int_{E_1\times E_2}  \Big[\frac12 \|x\|_{E_1}^2 \nonumber \\
   &+ \int_{E_1\times E_2}\int_{\cU\times\rr^d} h(y^i\gamma (z^i,\Theta^\gM_s)|\gamma (z^i,\Theta^\gM_s))m_s(\dd i,\dd z)\Big] \rho_s(\dd x, \dd y)\dd s\Theta(\dd m,\dd\rho,\dd w,\dd\nu),
\end{align}
where for all $k\in \ig 0,K\id$, 
$$
(y^i\gamma (z^i,\Theta^\gM_s))_k = y^i_k \gamma_k(z^i,\Theta^\gM_s),
$$
and we write $m_s = \sum_{i\in \cN_t(m)} \delta_{(i,z^i_s)}$. Then the family $((\mu^{\gM,N}_t)_{t\in [0,T]})_{N\ge 1}$ satisfies the Laplace principle with rate function 
\begin{align}
    I(\theta) = \inf_{\Theta \in \cP_\infty : \Theta^\gM = \theta} \gC(\Theta),
\end{align}
where $\cP_\infty = \cP_\infty(\nu_0,\sigma,b,\gamma)$ is the set of measures $\Theta$ on $(\cZ,\cB(\cZ))$ that satisfy the following two properties:
\begin{itemize}
    \item[i)] $\Theta$ is the law associated to a $\mathrm{CMVBD}(\nu_0,b,\sigma, \gamma)$,
    \item[ii)]  We have that $\gC(\Theta)<\infty.$
\end{itemize}
\end{thm}

Notice that in $\gC$ the first part in the sum corresponds to the classical entropic cost when one controls a diffusion, see \cite{bdf}. In the same vein, the second term represents the entropic cost issued from the controls on the demographic events similar to the one in \cite{baradat_lavenant_2025}.

Let us now give the main hypothesis we need for our main result that are in the  same spirit as the ones in \cite{bdf} with additional attention on the demographic features of our model. 

\vip
\begin{remark}[A]
\label{ass:A1}(A1)[\textit{Initial conditions}] There exists $\nu_0 \in \cP(\rr^d)$ such that $N^{-1}\sum_{p=1}^N \delta_{x^{p,N}} \to \nu_0$ as $N\to \infty$.

\vip

\label{ass:A2}(A2)[\textit{Regularity of the coefficients}] The coefficients $\sigma$, $b$ and $\gamma$ are continuous and 
\begin{itemize}
     \item there exists $0<\lambda\le \Lambda<\infty$ such that for all $x\in \rr^d$, all $\Xi\in \cP(\gM)$, $$
     \mbox{for all } y\in \rr^d, \quad \lambda\|y\|\le \|\sigma(x,\Xi)y\|\le \Lambda\|y\|,
     $$
     \item
     $
     \sup_{x\in \rr^d} \sup_{\Xi\in \cP(\gM)}b(x,\Xi) < \infty, \quad \mbox{ and } \quad \sup_{k\in \ig 2,K\id,x\in \rr^d, \Xi \in \cP(\gM)} \gamma_k(x,\Xi) <\infty $\\
     \item $ \inf_{k\in \ig 0,K\id, x\in \rr^d,\Xi\in \cP(\gM)} \gamma_k(x,\Xi)>0,
     $,\\
     \item $ \Xi \in \cP(\gM) \mapsto\sup_{x\in \rr^d} \gamma_0(x,\Xi)$ is locally bounded.
\end{itemize}
Moreover, there exists a constant $\|\gamma\|_{Lip}$ such that for all $\Xi_1$, $\Xi_2 \in \cP(\gM)$, all $x$, $y\in \rr^d$,
$$
\max_{k\in \ig 0,K\id}|\gamma_k (x,\Xi_1) - \gamma_k (y,\Xi_2)|\le \|\gamma\|_{Lip} (\|x-y\| + d^\gM_{LP}(\Xi_1,\Xi_2)),
$$
where $d^\gM_{LP}$ is the Lévy Prokhorov distance associated with the distance $d$ on $\gM$.

\vip

\label{ass:A3}(A3)[\textit {Strong existence and uniqueness}](a) For all $N\ge 1$, given a filtered probability space $(\Omega,\cF,(\cF_t)_{t\in [0,T]},\PP)$ with a family of i.i.d Brownian motions $(B^p)_{p\in \ig 1,N\id} :=((B^{p,i}_t)_{t\in [0,T]})_{i\in \cU}$ and a family of i.i.d Poisson point process $(\overline N^p)_{p\in \ig 1,N\id}$ with intensity measure $\dd s\otimes \sum_{i\in \cU}\delta_i \otimes \sum_{k\in \ig 0,K\id}\delta_k\otimes  \dd r$, there exists $\mu^N\in \cP(\cZ)$ such that 
$$
(\Omega,\cF,(\cF^{c}_t)_{t\in [0,T]}, \PP, \mu^N)
$$
is a $N-\mathrm{IBD}$ with $\mu^{\wW\times \mM,N}= N^{-1}\sum_{p=1}^N \delta_{(B^{p}, \overline N^p)}$ and $(\cF^{c}_t)_{t\in [0,T]}$ the canonical filtration generated by $((B^{p,i}_t)_{t\in [0,T]})_{p\in \ig 1,N\id,i\in \cU}$ and $((\overline N^p([0,t)\times \cdot))_{t\in [0,T]})_{p\in \ig 1,N\id})$. Moreover, if there exists $\tilde\mu^N$ such that 
$$
(\Omega,\cF,(\cF^{c}_t)_{t\in [0,T]}, \PP, \tilde\mu^N)
$$
is also a $N-\mathrm{IBD}$ with $\mu^{\wW\times \mM,N}=\tilde\mu^{\wW\times \mM,N}$ then $(\mu^{\gM,N}_t)_{t\in [0,T]}$ and $(\tilde\mu^{\gM,N}_t)_{t\in [0,T]}$ are indistinguishable.

\vip

(b) The classical SDE with diffusion coefficient $\sigma$ and drift coefficient $b$ has the strong existence and pathwise uniqueness properties.

\vip

\label{ass:A4}(A4)[\textit{Weak uniqueness}] 
For any two weak $\mathrm{CMVBD}^*(\mu_0,\sigma,b,\gamma)$ with associated laws $\Theta_1$ and $\Theta_2$ such that
$$
\Theta_1^{\cR_1\times \wW\times \mM_w} = \Theta_2^{\cR_1\times \wW\times \mM_w}
$$
 we have $\Theta_1 =\Theta_2$. In particular, if $\Theta_1$ and $\Theta_2$ are associated with $\mathrm{CMVBD}^*$'s, then $\Theta_1^{\cR_1\times\wW\times \mM} =\Theta_2^{\cR_1\times\wW\times \mM}$, implies that $\Theta_1 =\Theta_2$. 

\vip

\label{ass:A5}(A5)[\textit{Tightness}] If a sequence of $N-\mathrm{CIBD}^*((x^{p,N})_{p\in \ig 1,N\id}, \sigma,b,\gamma)$ (see Definition \ref{def:CIBD} and Remark \ref{rk:remarkcontrol}-(iv)), associated with a sequence $(\Omega^N, \cF^N, (\cF^N_t)_{t\in [0,T]},\PP^N)$ of filtered probability spaces and a sequence $(\mu^N(\rho^N))_{N\ge 1}$ of elements of $\cP(\cZ)$, satisfies
$$
\sup_{N\ge 1}\E^N [\gC(\mu^N(\rho^N))] < \infty,
$$
then the family $((\mu^{\gM,N}_t(\rho^N))_{t\in [0,T]})_{N\ge 1}$ is a tight in $\cP(\gM)$.
\end{remark}

Here are some remarks concerning the hypothesis we have made. 
For the assumption (A1), we do not allow the initial conditions to be random only for the sake of simplicity and to avoid additional technicalities. The continuity of coefficients (A2) is necessary for some technical parts of the proof (see Sections \ref{sec:CPOC}, \ref{sec:lowerbound} and \ref{sec:justif}). Strong existence (A3) is necessary as in \cite{bdf} to show the variational formula (see Section~\ref{variationalformula}). As we pass through tightness arguments, weak uniqueness (A4) for the limit is also necessary. A difference with \cite{bdf} is that since we suppose that $\sigma$ is invertible we can easily check this hypothesis, which we do in Section \ref{sec:justif} below. Of course one can relax the assumption on the invertibility of $\sigma$ if one suppose some uniqueness assumption as in \cite{bdf}, which we do not here.  The tightness hypothesis (A5) is an assumption that provides tightness under some entropic control which is the version of the hypothesis (A5) in \cite{bdf} adapted to our case.
\begin{ex}
    We present here an example of a model that often appears in the literature on branching and interacting diffusions and on which our result applies (see Appendix \ref{subsec:exemple} for verification of the hypothesis).
    The particles live in $\rr^d$ and for simplicity, 
we suppose that $\sigma =1$, $b(x,\mu) = K\star \mu (x)$, where $K$ is Lipschitz and bounded on $\rr^d$. For the branching rates, we have two possibilities: binary branching or death by competition.  Namely, either binary branching occurs with a rate $a(x)$ that is bounded and Lipshitz in $x$ or  death occurs with a rate that depends on the whole population of the form $C\ast \mu(x)$ where $C(\cdot)$ is also Lipschitz and bounded from above and below by positive constants (this echoes competition between individuals). That is, in our notation $\gamma_2(x,\mu)= a(x)$ and $\gamma_0(x,\mu)=C\ast\mu(x)$ and all the other  $(\gamma_k (x,\mu))_{k\ge 0, k\ne 0,2} = 0$.
If we start with $N$ individuals at $t=0$, such a model is exactly an $N$-$\mathrm{IBD}$ in the sense of Definition~\ref{def:IBD}.
\end{ex}

\section{Further Definitions}
We collect here some missing definitions that we will use in our proof. We first give the definition of controlled $\mathrm{IBD}$'s in a similar way as in Definition \ref{def:IBD}, taking into account the controls that act on trajectories and on branching mechanisms.

\begin{defi}[$N$-CIBD]\label{def:CIBD}
Let  $N\ge 1$, $K\ge 2$, $\nu^N_0 = (\tilde\nu^1_0, \dots, \tilde\nu^N_0)\in (\cP(\rr^d))^N$. We say that 
$$
(\Omega,\cF,(\cF_t)_{t\in [0,T]},\PP,\beta:=(\beta^p)_{p\in \ig 1,N\id}, \mu^N(\beta))
$$
is a $N$-$\mathrm{CIBD}$ if the following holds.
\begin{enumerate}
\item[i)]The tuple $(\Omega,\cF,(\cF_t)_{t\in [0,T]},\PP, (B^p,\bar N^p)_{p\in \ig 1,N\id})$ is a stochastic basis on which is defined $\mu^N(\beta)$ where
$$
\mu^N(\beta) = \frac1N \sum_{p=1}^N \delta_{(m^p_t(\beta))_{t\in [0,T]},\beta^p,B^p, \overline N^p)}.
$$
\item [ii)] $(\beta^p)_{p\in \ig 1,N\id}$ is a family of elements of $\mathrm{Adm}$ with respect to the filtration $(\cF_t)_{t\in [0,T]}$ and  we write for $p\in \ig 1,N\id$, $\beta^p = (u^p,q^p)$.
\item[iii)] For all $t\in [0,T]$, for all $p\in \ig 1,N\id$, $(m^p_t(\beta))_{t\in [0,T]}\in \gM$ is a  $(\cF_t)_{t\in [0,T]}$-adapted defined in the following way:
\begin{itemize}
\item Consider for all $s\in [0,T]$, $(q\gamma)^{p,i}_k(s) = q^{p,i}_k(s)\gamma_k(X^{p,i}_s,\mu^{\gM,N}_s(\beta))$, where $\mu^{\gM,N}_s(\beta) = \frac1N\sum_{p=1}^N\delta_{(m^p_t(\beta))_{t\in [0,T]}}$ and the corresponding process $(N^{(q\gamma)^p,i,k}_t)_{t\in [0,T]}$ built from $\overline N^p$ (see \eqref{def:jumpprocess}). If  $(N^{(q\gamma)^p,i,k}_t)_{t\in [0,T]}$ jumps at the time $t$, then 
\begin{itemize}
    \item if $i\notin \cN_t(m^p(\beta))$ nothing happens, i.e. $\cN_{t}(m^p(\beta)) = \cN_{t-}(m^p(\beta))$,
    \item if $i\in \cN_t(m^p(\beta))$ and $k\ge 1$, the individual $i$ is removed from $\cN_t(m^p(\beta))$ and replaced by $i1,\dots, ik$, i.e. $\cN_{t}(m^p(\beta)) = (\cN_{t-}(m^p(\beta))\setminus \{i\})\cup \{i1,\dots,ik\}$
    \item if $i\in \cN_t(m^p(\beta))$ and $k=0$, $i$ is removed without being replaced, i.e., $\cN_{t}(m^p(\beta)) = \cN_{t-}(m^p(\beta))\setminus \{i\}$.
\end{itemize}

\item There exists a family of $\rr^d$-valued processes $((X^{p,i}_t)_{t\in [0,T]})_{i\in \cU,p\in \ig 1,N\id}$ such that for all $t\in [0,T]$, 
$$
m^p_t(\beta) =\indiq_{|\cN_t(m^p(\beta))|<\infty} \sum_{i\in \cN_t(m^p(\beta))} \delta_{(i,X^{p,i}_t)},
$$
and for all two consecutive jump times of $(\cN_t(m^p(\beta)))_{t\in [0,T]}$ $T_1$ and $T_2$, we have for all $i\in \cN_{T_1}(m^p(\beta))\setminus \cN_{T_1-}(m^p(\beta))$,
\begin{align}\label{eq:SDEbetweentime1}
 X^{p,i}_t \!=\! X^{p,i^-}_{T_1^-}\! +\!\! \int_{T_1}^t \sigma (X^{p,i}_s,\mu^{\gM,N}_s(\beta) )\dd B^{p,i}_s \!+\!\!\int_{T_1}^t  b(X^{p,i}_s,\mu^{\gM,N}_s(\beta) )\dd s,\quad \!\!\mbox{ for all } t\in [T_1,T_2],
\end{align}
and for all $i\in \cN_{T_1}(m^p(\beta))\cap \cN_{T_1-}(m^p(\beta))$,
\begin{align*}
 X^{p,i}_t \!=\! X^{p,i}_{T_1^-} \!+\! \int_{T_1}^t \sigma (X^{p,i}_s,\mu^{\gM,N}_s(\beta) )\dd B^{p,i}_s \!+\!\int_{T_1}^t  b(X^{p,i}_s,\mu^{\gM,N}_s(\beta) )\dd s,\quad \!\mbox{ for all } t\in [T_1,T_2],
\end{align*}
where $(X^{p,\emptyset} _0)_{p\in \ig 1,N\id} $ follows the law $\nu^1_0\otimes \dots\otimes \nu^N_0$.
\end{itemize}
\end{enumerate}

\end{defi}
The following is similar to Remark \ref{rk:thetacuneloi}.
\begin{rk}\label{rk:remarkcontrol}
(i) We will write $N$-$\mathrm{IBD}(x^N,b,\sigma,\gamma)$ and $N$-$\mathrm{CIBD}(x^N,b,\sigma,\gamma)$ instead of the notations $N$-$\mathrm{IBD}(\nu^N_0,b,\sigma,\gamma)$ and $N$-$\mathrm{CIBD}(\nu^N_0,b,\sigma,\gamma)$  when $x^N = (x_1,\dots, x_N)\in (\rr^d)^N$ and $\nu^N_0 = (\delta_{x_1} , \dots , \delta_{x_N})$.

\vip

(ii) Notice that a $N$-$\mathrm{IBD}(\nu^N_0,b,\sigma,\gamma)$ is a $N$-$\mathrm{CIBD}(\nu^N_0,b,\sigma,\gamma)$ where $\beta = (0,1)$.

\vip

(iii)Observe that for all $p\in \ig 1,N\id$, the process $(\cN_t(m^p(\beta)))_{t\in [0,T]}$ with $\beta = (u,q) \in \mathrm{Adm}$ as described above can be defined only using $(q\gamma)^p$ (defined as in Definition \ref{def:CIBD}) posing $\cN^{q,\gamma}_0 = \ig 1,N\id$. Thus, it will be useful later on for a fixed $\beta =(u,q) \in \mathrm{Adm}$ to consider $(\cN^{q,\gamma}_t)_{t\in [0,T]}$ built as above in the first point of $\mathrm{v)}$.

\item 

(iv) An alternative definition is to consider the processes $((N^{q^p,i,k}_t)_{t\in [0,T]})_{p\in \ig 1,N\id,i\in \cU,k\in \ig 0,K\id}$ instead of $((N^{(\gamma q)^p,i,k}_t)_{t\in [0,T]})_{p\in \ig 1,N\id,i\in \cU,k\in \ig 0,K\id}$ and the SDE
$$
 X^{p,i}_t = X^{p,i^-}_{T_1^-} + \int_{T_1}^t \sigma (X^{p,i}_s,\mu^{\gM,N}_s(\beta) )\dd B^{p,i}_s + \int_{T_1}^t u^{p,i}_s \dd s
$$
instead of \eqref{eq:SDEbetweentime1} in the previous definition. We call such a process a $N$-$\mathrm{CIBD}^*(\nu_0^N,\sigma,b,\gamma)$. This nuance will be crucial since we will use $\mathrm{CIBD}$'s to state our theorem but use $\mathrm{CIBD}^*$'s in the proof for technical reasons that will appear later. 
\end{rk}
If we start from $N$-$\mathrm{IBD}(\nu^N_0,b,\sigma,\gamma)$ and we look at its controlled version $N$-$\mathrm{CIBD}(\nu^N_0,b,\sigma,\gamma)$, notice that, under the right conditions, the second one is absolutely continous w.r.t the first one and that the controlled process distorts the trajectories in a classical way, but it also affects the demographic events. Namely, if we note $\beta=(u, q)$,  the controlled framework may delay or accelerate the jumps of size $k\in \ig 0,K\id$ of the individual $i \in \cU$ issued from the ancestor $p$ by changing their intensity by a factor $ q^{p,i}_{k}(t)$. Hence, the demography of the new process can't exceed the one of the intial process. For example, if in the original setting we can only have two or three children, then in the controlled setting the process can only have two or three children (only two or only three are possible) but no more (otherwise it would not be absolutely continuous to the uncontrolled process). 

\vip

Now we also define the McKean-Vlasov branching diffusion ($\mathrm{MVBD}$) associated to an N-$\mathrm{IBD}$ for the sake of completeness of the picture. One should see it, as shown in \cite{jc} for sufficiently smooth coefficients, as the limit of N-$\mathrm{IBD}$ as $N \to \infty$.
\begin{defi}[MVBD]\label{def:MVBD}
Let $K\ge 2$, $\nu_0 \in \cP(\rr^d)$. We say that
$$
(\Omega,\cF,(\cF_t)_{t\in [0,T]},\PP, (m_t)_{t\in [0,T]}, B, \overline N)
$$
(and we set $\mu = \cL((m_t)_{t\in [0,T]}, B, \overline N)$) is a $\mathrm{MVBD}$ if the following holds.
\begin{enumerate}
    \item[i)] The tuple $(\Omega,\cF,(\cF_t)_{t\in [0,T]},\PP, B,\bar N)$ is a stochastic basis on which is defined $(m_t)_{t\in [0,T]}$.
\item[ii)]  $m \in \gM$ is a $(\cF_t)_{t\in [0,T]}$-adapted process satisfying
\begin{itemize}
\item Consider for all $s\in [0,T]$, all $i\in \cU$, all $k\in \ig 0,K\id$, $q^{i}_k(s) = \indiq_{i\in \cN_s(m)}\gamma_k(X^{i}_s,\mu^\gM_s)$ (where $\mu^\gM_s := \cL (m_s)$) and the corresponding process $(N^{q,i,k}_t)_{t\in [0,T]}$ built from $\overline N$ (see \eqref{def:jumpprocess}). If  $(N^{q,i,k}_t)_{t\in [0,T]}$ jumps at the time $t$, then 
\begin{itemize}
    \item if $i\notin \cN_t(m)$ nothing happens, i.e. $\cN_{t}(m) = \cN_{t-}(m)$,
    \item if $i\in \cN_t(m)$ and $k\ge 1$, the individual $i$ is removed from $\cN_t(m)$ and replaced by $i1,\dots, ik$, i.e. $\cN_{t}(m) = (\cN_{t-}(m)\setminus \{i\})\cup \{i1,\dots,ik\}$
    \item if $i\in \cN_t(m)$ and $k=0$, $i$ is removed without being replaced, i.e., $\cN_{t}(m) = \cN_{t-}(m)\setminus \{i\}$.
\end{itemize}
\item there exists a family of $\rr^d$-processes $((X^i_t)_{t\in [0,T]})_{i\in \cU}$ such that for all $t\in [0,T]$,
$$
m_t = \indiq_{|\cN_t(m)|<\infty} \sum_{i\in \cN_t(m)} \delta_{(i,X^i_t)},
$$
and for all two consecutive jump times of $(\cN_t(m))_{t\in [0,T]}$ $T_1$ and $T_2$, we have for all $i\in \cN_{T_1}(m)\setminus \cN_{T_1-}(m)$,
\begin{align}\label{eq:SDEbtweentime2}
 X^{i}_t = X^{i^-}_{T_1^-} + \int_{T_1}^t \sigma (X^{i}_s,\mu^{\gM}_s )\dd B^{i}_s +\int_{T_1}^t  b(X^{i}_s,\mu^{\gM}_s )\dd s,\quad \mbox{ for all } t\in [T_1,T_2],
\end{align}
and for all $i\in \cN_{T_1}(m)\cap \cN_{T_1-}(m)$,
\begin{align*}
 X^{i}_t = X^{i}_{T_1^-} + \int_{T_1}^t \sigma (X^{i}_s,\mu^{\gM}_s )\dd B^{i}_s +\int_{T_1}^t  b(X^{i}_s,\mu^{\gM}_s )\dd s,\quad \mbox{ for all } t\in [T_1,T_2],
\end{align*}

where $\mu^\gM_s = \cL(\mu_s)$ and $X_0^{\emptyset}$ follows the law $\nu_0$.
\end{itemize}
\end{enumerate}
\end{defi}
The following is the counterpart of \ref{rk:rigidetorelaxed} for $N$-$\mathrm{CIBD}$'s.
\begin{rk}
From now on, we always consider Definition~\ref{def:CIBD} with relaxed controls, meaning we call a tuple
$$
 (\Omega,\cF,(\cF_t)_{t\in [0,T]},\PP,\rho:=(\rho^p)_{p\in \ig 1,N\id}, \mu^N(\rho))
$$
a $N$-$\mathrm{CIBD}(\nu,\sigma,b,\gamma)$ any  tuple such that
$$
 (\Omega,\cF,(\cF_t)_{t\in [0,T]},\PP,\beta:=(\beta^p)_{p\in \ig 1,N\id}, \mu^N(\rho))
$$
is a $N$-$\mathrm{CIBD}(\nu,\sigma,b,\gamma)$ where for all $p\in \ig 1,N\id$, $\beta^p = (u^p,q^p)$ with for all $t\in [0,T]$,
$$
u^p(t) = \int_{E_1\times E_2} x \rho^p_t(\dd x, \dd y)\quad \mbox{ and }\quad q^p(t) = \int_{E_1\times E_2} y \rho^p_t(\dd x, \dd y).
$$
\end{rk}
Let us end this section with a comment concerning the different possibilities for the definition of the cost according to the notion of process we consider.
\begin{rk}
\label{rk:cstar}
(i) Since the  expression $\gC(\Theta)$ makes sense for every $\Theta \in \cP(\cZ)$, if 
$$
(\Omega,\cF,(\cF_t)_{t\in [0,T]},\PP,\rho, \mu^N(\rho))
$$
is a $N-\mathrm{CIBD}(\nu_0,\sigma,b,\gamma)$, then one can define similarly the "cost" $\gC(\mu^N(\rho))$ of $\mu^N(\rho)$ as in \ref{eq:cout}.

\vip

(ii) One can alternatively define $\cP^*_\infty(\nu_0,\sigma,b,\gamma)$, the set for which we the measures are associated to a $\mathrm{CMVBD}^*(\nu_0,\sigma,b,\gamma)$, and we replace $\gC$ by $\gC^*$, where for all $\Theta \in \cP(\cZ)$,
\begin{align*}
     \gC^*(\Theta):= \int_\cZ \int_0^T\int_{E_1\times E_2} &\sum_{i\in \cU} \Big[\frac12\|\sigma (z^i_s,\Theta^\gM_s )^{-1}(x^i - b(z^i_s,\Theta^\gM_s))\|^2\nonumber \\
   &+ h\Big(y^i|\gamma (z^i_s , \Theta^\gM_s)\Big)\Big] \rho_s(\dd x, \dd y)\dd s\Theta(\dd m,\dd\rho,\dd w,\dd\nu)<\infty.
\end{align*}
\end{rk}

\section{Proof strategy}
\label{sec:strategy}

Fix $K\ge 2$. As in \cite{bdf} the proof starts from a variational formula (see also \cite{bdm}), which contains in particular the analogue formula for Brownian randomness and the one for Poisson randomness. First, 
in our case we need to restrict ourself to trees of finite size having at most $M$ generations and at most $M$ children in each generation.  We denote them by $\cU_M = \cup_{n\in \ig 0,M\id} \ig 1,K\id^n$. The reason is that we want to apply a Girsanov argument in the proof on a finite family of Brownian motions in order to circumvent the issue of convergence in the exponential martingale if we were to use a countable family of Brownian motions. The stopping time we will use to this end will be, in addition, chosen such that the drift is bounded and the rates of demographic events are bounded by above and below by a positive constant.\\
Then, following the proof's strategy of \cite{bdf}, we will prove for all $M\in \nn^*$,  a localized lower bound (see Section \ref{sec:lowerbound}) and a localized upper-bound (see Section \ref{sec:upperbound}).  The crucial point in order to prove these two bounds is to establish a controlled propagation of chaos result. This is the most technical and original part of the paper.

\vip

Let us now develop more the above steps and introduce some necessary notations. 

\vip

In the whole proof, we will work with $\mathrm{CIBD}^*$'s, $\mathrm{CMVBD}^*$'s and $\gC^*$ for technical reasons that will arise in Section \ref{sec:upperbound}. On the contrary, arguments in Sections \ref{sec:CPOC} and \ref{sec:lowerbound} are not deeply affected by this change. Let us quickly mention how to pass from one to the other. We define for all $\Xi \in \cP(\gM)$, all $m  \in \gM$ such that $m:= \Big( \sum_{i\in \cN_t(m)}\delta_{(i,z^i_t)}\Big)_{t\in [0,T]}$ the following mappings:
\begin{gather*}
    \pi_1(\Xi,m) \!:\! (t,x,y) \in [0,T]\times E_1\times E_2 \mapsto \Big(t, (\sigma^{-1}(z^i_t,\Xi(t))[x^i - b(z^i_t, \Xi(t))])_{i\in \cU},y\Big)\! \in \![0,T]\!\times \!E_1\!\times \!E_2,\\
    \pi_2(\Xi,m) : (t,x,y) \in [0,T]\times E_1\times E_2 \mapsto \Big(t,x,(\gamma (z^i_t,\Xi(t))y^i)_{i\in \cU}\Big) \in [0,T]\times E_1\times E_2.
\end{gather*}
They are naturally invertible with explicit inverses
\begin{gather*}
    (\pi_1(\Xi,m))^{-1} \!:\! (t,x,y) \in \![0,T]\!\times \!E_1\!\times \!E_2 \mapsto \Big(t, (\sigma(z^i_t,\Xi(t))x^i + b(z^i_t, \Xi(t)))_{i\in \cU},y\Big)\! \in \![0,T]\!\times \!E_1\!\times \!E_2,\\
    (\pi_2(\Xi,m))^{-1} : (t,x,y) \in [0,T]\times E_1\times E_2 \mapsto \Big(t,x,(y^i /\gamma (z^i_t,\Xi(t)))_{i\in \cU}\Big) \in [0,T]\times E_1\times E_2.
\end{gather*}
It is clear that for any fixed $\Xi\in \cP(\gM)$, $m \in \gM$, we have $\pi_1(\Xi,m) \circ \pi_2(\Xi,m) = \pi_2(\Xi,m) \circ \pi_1(\Xi,m)$. Let $\Theta \in \cP(\cZ)$. There exists a probability space $(\Omega,\cF,(\cF_t)_{t\in [0,T]}, \PP)$ and a $\cZ$-valued random variable $(\mu, \rho, W,\overline N)$ such that $\cL_\PP(\mu, \rho,W,\overline N) = \Theta$. We then define, with slight abuse of notations, for all $i,j\in \{-1,0,1\}$ $(\pi_1)^{i}(\pi_2)^j\#\Theta$ as the law under $\PP$ of
$$
(m, (\pi_1(\Theta^\gM,m))^i(\pi_2(\Theta^\gM,m))^j\# \rho,W,\overline N).
$$
Thus, one can see that if $\Theta \in \cP_\infty$, then $(\pi_1)^{-1}(\pi_2)^{-1}\# \Theta \in \cP^*_\infty$, so that there is a bijection between $\cP_\infty$ and $\cP^*_\infty$. Thus, we observe that
$$
\inf_{\Theta\in \cP_\infty} \gC(\Theta) = \inf_{\Theta^*\in \cP_\infty^*}\gC^*(\Theta^*),
$$
recalling Theorem~\ref{mainthm} for the definition of $\cP_\infty$  and $\gC$ and Remark~\ref{rk:cstar} for the definitions of  $\gC^*$. 

\vip

Let us now start with the localization argument. If $M>0$, $N\ge 1$ and 
$$
(\Omega,\cF, (\cF_t)_{t\in [0,T]},\PP,(B^p,\bar N^p)_{p\in \ig 1,N\id})
$$
is a stochastic basis, we set 
\begin{gather*}
    B_M =(B^p_M)_{p\in \ig 1,N\id} = (B^{p,i})_{p\in \ig 1,N\id, i\in \cU_M}\\
    \overline N_M = (\overline N^p ( (\cdot \cap ([0,T]\times\cD_M)))_{p\in \ig 1,N\id}.
\end{gather*}
For every $\beta =(u,q) \in \mathrm{Adm}$, we can associate to it $\beta_M=(u_M, q_M)$ where $u_M = (u^{p,i})_{p\in \ig 1,N\id,i\in \cU_M}$, $q_M = (q^{p,i}_k)_{p\in \ig 1,N\id, i\in \cU_M, k\in \ig 0,K\id}$. We introduce $N_M^{q_M} = (N^{p,q^p_M}_M)_{p\in \ig 1,N\id}$ where for all $p\in \ig 1,N\id$, $N_M^{p,q^p_M}$ is a Poisson Random measure on $\cU_M\times \ig 0,K\id\times [0,T]\times \rr_+$ defined as
$$
N^{p,q^p_M}_M(\{i\}\times \{k\}\times [0,t]\times A) = \indiq_{i\in \cU_M} \int_0^t \int_A \indiq_{r\le q^{p,i}_k(s)} \overline N^p (\{i\},\{k\}, \dd s, \dd r),
$$
for every $i\in \cU$, $k\in \ig 0,K\id$, $A\in \cB(\rr_+)$. 

\vip

We set for all $M>0$, all $m =\Big( \sum_{i\in \cU}\delta_{(i,z^i_t)}\Big)_{t\in [0,T]} \in \gM$,
\begin{align}\label{eq:tauM}
\tau_M(m)= \tau^1_M(m)\wedge \tau^2_M(m),
\end{align}
where 
\begin{gather}
    \tau^1_M(m) := \inf \Big\{ t\ge 0 : \sup_{s\in [0,t]}\sup_{i\in \cN_s(m)}\|z^i_s\| \ge M\Big\},\label{eq:tau1M} \\
    \tau^2_M(m) = \inf \Big\{ t\ge 0 : m_t (\cU_M^c \times \rr^d) >0\Big\},\label{eq:tau3M}
\end{gather}
where for all $s\in [0,T]$, we have set $\Theta^\gM_s = \pi_s \#\Theta^\gM$ with $\pi_s$ the evaluation at time $s$.

\vip

The stopping time $\tau^1_M(m)$ represents the first time the drift is too large. The stopping time $\tau^2_M(m) $ is the first time $m$ charges a label that is longer than $M$. Meaning that for a branching process this represents the first time when it surpasses $M$ generations.

\vip

Finally, if $M\in \nn^*$ and $\mu^N(\rho)$ is associated to a $N-\mathrm{CIBD}$, we set 
\begin{align}\label{eq:mesureempiriquecutée}
\mu^{\gM,N,M}(\rho) = \frac1N\sum_{p=1}^N \delta_{m^{p,M}(\rho)},
\end{align}
where for all $p\in \ig 1,N\id$,
$$m^{p,M}_t(\rho) =\begin{cases}
     \sum_{i\in \cN^p_{t\wedge \tau_M}\cap \cU_M} \delta_{X^{p,i}_{t}}, \quad  t\in [0,\tau^p_M),\\
    \lim_{t\to (\tau^p_M)^-} m^{p,M}_t(\rho), \quad  t\ge \tau^p_M,
    
\end{cases}
$$
where $(\cN^p_t)_{t\in [0,T]} = (\cN^p_t(m^p(\rho)))_{t\in [0,T]}$, $\tau^p_M = \tau_M(m^p(\rho))$ with $\mu^p (\rho)$ and $((X^{p,i}_t)_{t\in [0,T]})_{i\in \cU}$ are as in Definition \ref{def:CIBD}. If one takes $M=\infty$ then by convention we set $\mu^{\gM,N,\infty}(\rho) = \mu^{\gM,N}(\rho)$.

\vip

Now let us take $M\in \nn^*$ and a $N$-IBD$(x^N,\sigma,b,\gamma)$ whose empirical measure is  $\mu^{N}$. We will show in Lemma \ref{lem:existforte} that assumption (A3) implies that $\mu^{\gM,N,M}$ is a measurable function of $(B^p_M)_{p\in \ig 1,N\id}$ and $(N_M^{q^p_M})_{p\in \ig 1,N\id}$ where for all $p\in \ig 1,N\id$, all $i\in \cU_M$, all $k\in \ig 0,K\id$, all $t\in [0,T]$, $q^{p,i}_k(t) = \gamma_k(X^{p,i}_t, \mu^{\gM,N,M}_t)$. This will imply that for all $F : \cP(\gM) \to \rr$ measurable and bounded the following variational formula holds:
\begin{align*}
-&\frac1N  \log \E\Big[ e^{-NF((\mu^{N,M}_t)_{t\in [0,T]})}\Big] = \\
&\inf_{\tilde \rho = (\tilde u,\tilde q)\in \mathrm{Adm}} \frac1N\sum_{p=1}^N\E\Big[\int_0^{T\wedge\tau_M(m^p(\tilde \rho),\mu^{N}(\tilde \rho))} \sum_{i\in \cN^{\tilde\rho^p}_t}(\frac12\|\sigma (X^{p,i}_t,\mu^{N,M}_t)^{-1}(\tilde u^{p,i}(t) - b(X^{p,i}_t,\mu^{N,M}_t))\|^2\\
&+ h(\tilde q^{p,i}(t) |\gamma (X^{p,i}_t,\mu^{N,M}_t) )\dd t + F((\mu^{N,M}_t(\tilde \rho))_{t\in [0,T]}) \Big],
\end{align*}
where $(\cN^{\rho^p}_t)_{t\in [0,T]}$ is defined in Remark~\ref{rk:remarkcontrol}.

\vip

Since we consider localized $N-\mathrm{CIBD}^*$, its limit as $N\to \infty$ will not be simply a stopped $\mathrm{CMVBD}^*$ since its law is also modified by the localization. We then need to define the notion of localized $\mathrm{CMVBD}^*$:
\begin{defi}\label{def:locCMVBD}
Let $M\in \nn \cup\{ \infty\}$, $\nu \in \cP(\rr^d)$. We say that
$$
(\Omega,\cF,(\cF_t)_{t\in [0,T]},\PP,B_M, \overline N_M , \beta^M,(m^M_t(\beta^M))_{t\in [0,T]})
$$
is a $M$-localized $\mathrm{CMVBD}^*(\nu,\sigma,b,\gamma)$ if 
\begin{enumerate}
    \item[i)] There exists $B$, $\bar N$ such that $(\Omega,\cF,(\cF_t)_{t\in [0,T]},\PP,B,\bar N)$ is a stochastic basis on which is defined the tuple
$$
(\beta^M,(m^M_t(\beta^M))_{t\in [0,T]}),
$$
and such that $(B_M,\bar N_M) = ((B^{i})_{i\in \cU_M},\bar N(\cdot,(\cdot \cap \cU_M)))$.
\item[ii)] $\beta^M$ is defined as in Remark \ref{rk:rhocoupe} from $\beta$ an element of $\mathrm{Adm}$ with respect to the filtration $(\cF_t)_{t\in [0,T]}$ and we write $\beta^M = (u^M,q^M)$.
\item[iii)]  $m^M(\beta^M) \in \gM$ is a $(\cF_t)_{t\in [0,T]}$-adapted process given by
\begin{itemize}
\item Consider for all $s\in [0,T]$, all $i\in \cU$, all $k\in \ig 0,K\id$, $q^{M,i}_k(s)$ (see $\mathrm{iv)}$) and the corresponding process $(N^{M,q,i,k}_t)_{t\in [0,T]}$ built from $\overline N$ (see \eqref{def:jumpprocess}). If  $(N^{M,q,i,k}_t)_{t\in [0,T]}$ jumps at the time $t$, then 
\begin{itemize}
    \item if $i\notin \cN_t(m^M(\beta^M))$ nothing happens, i.e. $\cN_{t}(m^M(\beta^M)) = \cN_{t-}(m^M(\beta^M))$,
    \item if $i\in \cN_t(m^M(\beta^M))$ and $k\ge 1$, the individual $i$ is removed from $\cN_t(m^M(\beta^M))$ and replaced by $i1,\dots, ik$, i.e. $\cN_{t}(m^M(\beta^M)) = (\cN_{t-}(m^M(\beta^M))\setminus \{i\})\cup \{i1,\dots,ik\}$
    \item if $i\in \cN_t(m^M(\beta^M))$ and $k=0$, $i$ is removed without being replaced, i.e., 
    $$
    \cN_{t}(m^M(\beta^M)) = \cN_{t-}(m^M(\beta^M))\setminus \{i\}.
    $$
\end{itemize}
\item there exists a family of $\rr^d$-processes $((X^i_t)_{t\in [0,T]})_{i\in \cU_M}$ such that for all $t\in [0,T]$,
$$
m^M_t(\beta^M) = \sum_{i\in \cN_t(m^M)\cap \cU_M} \delta_{(i,X^i_t)},
$$
and for all two consecutive jump times of $(\cN_t(m^M(\beta^M)))_{t\in [0,T]}$ $T_1$ and $T_2$, we have for all $i\in \cN_{T_1}(m^M(\beta^M))\setminus \cN_{T_1-}(m^M(\beta^M))$,
\begin{align}\label{eq:SDEbtweentime3}
 X^{i}_t =& X^{i^-}_{T_1^-} +\int_{T_1}^{t\wedge \tau_M} \sigma (X^{i}_s,\mu^{\gM,M}_s(\beta^M) )\dd B^{i}_s\notag \\
&+\int_{T_1}^{t\wedge \tau_M} b(X^{i}_s,\mu^{\gM,M}_s(\beta^M) )\dd s,\quad \mbox{ for all } t\in [T_1,T_2],
\end{align}
and for all $i\in \cN_{T_1}(m^M(\beta^M))\cap \cN_{T_1-}(m^M(\beta^M))$,
\begin{align*}
 X^{i}_t =& X^{p,i}_{T_1^-} +\int_{T_1}^{t\wedge \tau_M} \sigma (X^{i}_s,\mu^{\gM,M}_s(\beta^M) )\dd B^{i}_s \\
 &+\int_{T_1}^{t\wedge \tau_M}  b(X^{i}_s,\mu^{\gM,M}_s(\beta^M) )\dd s,\quad \!\mbox{ for all } t\in [T_1,T_2],
\end{align*}
where $\mu^{\gM,M}_s(\beta^M)= \cL(m^M_s(\beta^M))$, $\tau_M = \tau_M(m
^M(\beta^M))$ (see \eqref{eq:tauM}) and $X_0^{\emptyset}$ follows the law $\nu$.
\end{itemize}

\end{enumerate}
\end{defi}
 We set $\wW_M = C([0,T], \rr^d)^{\cU_M}$,
\begin{align*}
    \mM_M := \mM( &[0,T]\times \cD_M) = \Big\{ \sigma\mbox{-finite measure } m \mbox{ on } [0,T]\times \cD_M\\
&\mbox{ such that for all } (i,k,s,r)\in [0,T]\times \cD_M, m(\{i,k,s,r\}) \in \nn \Big\}.
\end{align*}
and
$$
\cZ_M = \gM\times\cR^M_1\times \wW_M\times \mM_M,
$$
where $\cR^M_1$ is defined in Section \ref{sec:preliminaries}. Let $\cP^M_\infty = \cP^M_\infty(\nu_0,\sigma,b,\gamma) $ the set of measures $\Theta$ on $(\cZ_M,\cB(\cZ_M))$ that satisfies the properties:
\begin{itemize}
    \item[i)] $\Theta$ is the law associated to a $M$-localized $\mathrm{CMVBD}(\nu_0,\sigma,b,\gamma)$,
    \item[ii)]  We have that $\gC_M(\Theta)<\infty,$
\end{itemize}
where
\begin{align}\label{eq:coutlocalisé}
    \gC_M(\Theta) := \int_{\cZ_M} \int_0^{T}&\int_{E^M_1\times E^M_2} \sum_{i\in \cN_t(\mu^M)} \Big[\frac12 \|x^i\|^2 \nonumber \\
   &+ h\Big(y^i|\gamma \Big(\int \indiq_{i=j} v  \mu_s (\dd j, \dd v) , \Theta^\gM_s)\Big)\Big)\Big] \rho_s(\dd x, \dd y)\dd s\Theta(\dd\mu,\dd\rho,\dd w,\dd \nu).
\end{align}
Moreover, we analoguously define $(\cP^M_\infty)^*$ and $\gC_M^*$ as in the beginning of the section. We need in addition the following notation. 
\begin{defi}\label{def:restrictM}
    Let $\Theta \in \cP(\cZ)$ and $((\mu_t)_{t\in [0,T]}, (\rho^i), B,\overline N)$ a realization of $\Theta$ on some probability space. We define $\Theta^M$ as the law of $((\mu_{t\wedge \tau_M})_{t\in [0,T]}, \rho^M, B_M,\overline N_M)$, where $\rho^M$ is defined in Remark \ref{rk:rhocoupe}
\end{defi}
Now, we turn to the lower and upper bound. As mentioned,  following  \cite{bdf}, we will prove for all $M\in \nn^*$,
\begin{itemize}
\item a localized lower bound (see Section \ref{sec:lowerbound}) : for all sequence $(\Theta_N)_{N\ge 1}$ of $\cP(\cZ_M)$ such that for all $N\ge 1$, $\Theta_N$ is naturally associated to a $N-CIBD$ with $\sup_{N\ge 1}\gC_M((\Theta_N)^M) < \infty$, we have
$$
\liminf_{N\to \infty} \gC (\Theta_N^M) + \E [F((\Theta_N^M)^\gM)] \ge \inf_{\Theta \in \cP^M_\infty} \gC(\Theta^M) + F((\Theta^M)^\gM),
$$
\item a localized upper-bound (see Section \ref{sec:upperbound}) : for every $\Theta \in \cP^M_\infty$, there exists a sequence $(\Theta_N)_{N\ge 1}$ of elements of $\cP(\cZ_M)$ such that for all $N\ge 1$, $\Theta_N$ is naturally associated to a $N-CIBD$ such that
\end{itemize}
$$
\limsup_{N\to \infty} \gC (\Theta^M_N) + \E [F((\Theta_N^M)^\gM)] \le \gC(\Theta^M) + F((\Theta^M)^\gM).
$$
As mentioned, the core argument for these two bounds is to establish a controlled propagation of chaos result. The latter is obtained  through the use of a martingale problem.  One difficulty is to keep track of the joint law between the marginals, notably between the particle system and the driving noises. The dependence on the Brownian noise is already well understood using the trick of \cite{bdf}. Namely, this consists  in joining in the martingale problem  the trivial SDE on the motion of the driving Brownian noise to the SDE of the particle system, in order to capture the correlations. However, the correlations between the particle system and the Poissonian noise are more delicate to understand. As in the Brownian case, we join a dynamic representing the Poissonian noise in the martingale problem. We set for all $t\ge 0$, all $z = (\mu, \rho, w,\nu)\in \cZ$, 
$$
P_t(z) = \int_0^t \int_{\cD_M} \psi (i,k,r) \nu (\dd s, \dd  i,\dd k,\dd r),
$$
where $\psi : \cD\to \rr_+$, (defined in \eqref{eq:psi}), is an injective application such that $\int_\cD \psi (i,k,r)\dd i \dd k \dd r < \infty$ (ensuring that $P_t(z)$ is a.s. finite.) The injectivity of $\psi$ ensures that $(P_t(z))_{t\in [0,T]}$ characterizes $\nu$. 

\vip

However, a delicate point is that the jump part of the functional used for the martingale problem is not necessarily continuous. An amusing effect is that, in the case where the relaxed control converges only weakly and not pointwise (which has to be treated in our case), the randomness of the relaxed control contaminates the intensity of jumps at the limit, resulting in the appearance of an extra parameter representing a phenomenon of "random selection" in the limiting Poisson noise. This property is properly explained in Remark \ref{rk:randomnesscontamination}. Of course, this does not affect the law of the particle system on its own, but the structure of dependence between the particle system and the Poissonian noise. 

\vip

Finally, one needs to remove the $M$-localization, which is done in Section \ref{sec:justif}. The idea to localize large deviation principles using stopping times seems to be also new.

\section{Space of relaxed controls in the localized setting}
\label{sec:preliminaries}
In this section we fix $M\in \nn$. As for the definition of relaxed controls in Section \ref{sec:mainresults}, we follow the constructions in \cite{bdf} in the restricted case. Let $E^M_1$ the set of sequences $(x_i)_{i\in \cU_M}$ with values in $\rr^{d}$  and $E^M_2$ the set of sequences $(y^i_k)_{i\in \cU_M, k\in \ig 0,K\id}$ with values in $\rr_+$. Theses spaces are provided with the norms
\begin{gather*}
\|\cdot\|_{E^M_1} : x \in E^M_1 \mapsto \Big[\sum_{i\in \cU_M} \|x^i\|^2\Big]^{1/2},\\
\|\cdot\|_{E^M_2} : y \in E^M_2 \mapsto \sum_{i\in \cU_M}\sum_{k= 0}^K y^i_k.
\end{gather*}

\vip

We set $\cR^M$ the space of all
deterministic relaxed controls on $[0, T] \times E^M_1\times E^M_2$ that is the set of all positive
measures $\rho$ on $\cB([0, T ] \times E^M_1\times E^M_2 )$ such that $\rho( [0, t]\times E^M_1\times E^M_2 ) = t$ for all $t \in [0, T ]$. Since $\cB (E^M_1\times E^M_2 )$ is countably
generated, the time derivative of $\rho$ exists almost everywhere and is a measurable
mapping $\rho_t : [0, T ] \to \cP (E^M_1\times E^M_2 )$ such that $\rho (\dd t, \dd x, \dd y) = \rho_t (\dd x, \dd y) \dd t.$

\vip

Denote by $\cR^M_1$ the space of deterministic relaxed controls with finite first moments, that is,
$$
\cR^M_1 = \Big\{ \rho\in \cR^M : \int_{[0,T]\times E^M_1\times E^M_2}(\|x\|_{E^M_1} + \|y\|_{E^M_2}) \rho(\dd t,\dd x, \dd y) < \infty\Big\}.
$$
We equip $\cR^M_1$ with the topology of
weak convergence of measures plus convergence of first moments. This topology turns $\cR^M_1$ into a Polish space (see \cite{r} Section 6.3). Taking a predictable relaxed control $\rho$, setting for all $t\in [0,T]$, 
$$
u(t) = \int_{E^M_1\times E^M_2} x \rho_t(\dd x, \dd y)\in E^M_1 \quad \mbox{ and } \quad \tilde q(t) = \int_{E^M_1\times E^M_2} y \rho_t(\dd x, \dd y)\in E^M_2.
$$
\begin{rk}
\label{rk:jensen}
If $\rho \in \cR_1^M$, then one can build the averaged relaxed control $\hat\rho \in \cR^M_1$ as
$$
\hat \rho (\dd t,\dd x, \dd y) = \delta_{u(t),\tilde q(t)}(\dd x ,\dd y) \dd t.
$$
Moreover, one can see that thanks to the Jensen's inequality, for all deterministic $d\times d$ matrix valued application $(A_t)_{t\in [0,T]}$, all $x_0$, $y_0 \in E_2^M$,
\begin{align*}
\int_0^T\! \Big[\sum_{i\in \cU_M} \frac12 \|A_t(x^i+x_0)\|^2 \!+\! h(y|y_0)\Big] &\rho_t(\dd x , \dd y) \dd t \ge \int_0^T \!\Big[ \sum_{i\in \cU_M}\frac12\|A_t(u^i(t) + x_0)\|^2 \!+\! h(\tilde q(t)|y_0)\Big] \dd t\\
&= \int_0^T \Big[\sum_{i\in \cU_M} \frac12 \|A_t(x^i+x_0)\|^2 + h(y|y_0)\Big] \hat\rho_t(\dd x ,\dd y) \dd t,
\end{align*}
(see \eqref{eq:h} for the definition of $h$).
We say that $\hat \rho$ is the averaged relaxed control generated by $\rho$. 
\end{rk}

\begin{rk}\label{rk:rhocoupe}
    For example, if $\rho \in \cR_1$, then we can write it $\rho_t(\dd x,\dd y)\dd t$ by definition, and for all $t\in [0,T]$, if $(X_t,Y_t)$ is a realisation of $\rho_t$, then we define $\rho^M_t$ as the law of $((X^i)_{i\in \cU_M}, (Y^i_k)_{i\in \cU_M, k\in \ig 0,K\id})$ and we define 
    $$
    \rho^M(\dd t, \dd x ,\dd y) := \rho_t^M(\dd x , \dd y)\dd t.
    $$
Then $\rho^M \in \cR^M_1$.
\end{rk}
All in all, we can consider (see Section \ref{sec:strategy})
$$
\cZ_M = \gM\times \cR^M_1 \times \wW_M\times \mM_M.
$$
Recalling Proposition~\ref{prop:ferme}, we get that $\cZ_M$  is a Polish space as a countable product of Polish spaces.

\vip

We end this Section with a technical Lemma.
\begin{lemma}\label{lem:contrho}
Let $F, F^1,\dots F^n,\dots $ be applications from $E^M_1\times E^M_2\times [0,T]$ to $\rr$ such that for all $(x,y)\in E^M_1\times E^M_2$, for $\lambda$-a.e. $s\in [0,T]$, $F$ is continuous at $(x,y,s)$ and there exists a constant $C\in (0,\infty)$ and a non increasing sequence of closed sets $(I_n)_{n\ge 1}$ such that $\lambda(I_n)\to 0$ as $n\to \infty$ and for all $y\in E^M_2$, all $s\in [0,T]$,
 \begin{gather*}
 \sup_{x\in E^M_1}\sup_{s\in [0,T]} |F(x,y,s)| \le C(1+\|y\|_{E^M_2}),\\
\sup_{x\in E^M_1} |F^n(x,y,s)-F(x,y,s)|\le (1+\|y\|_{E^M_2})(  G^n(s)+ C\indiq_{s\in I_n}),
\end{gather*}
with $\sup_{n\ge 1}\sup_{s\in [0,T]}G^n(s)\le C$ and for $\lambda$-a.e. $s\in [0,T]$,  
 $G^n(s)\to 0$ as $n\to \infty$. Then,
$$
\Big|\int_0^T \int_{E^M_1\times E^M_2} F^n(x,y,s) \rho^n_s(\dd x,\dd y)\dd s - \int_0^T \int_{E^M_1\times E^M_2}F(x,y,s) \rho_s(\dd x,\dd y)\dd s\Big|\to 0 
$$
as $n\to \infty$ for every sequence $(\rho^n)_{n\ge 0}$ of elements of $\cR^M_1$ converging to some $\rho \in \cR_1^M$.
\end{lemma}
\begin{proof}
Let $(F^n)_{n\ge 1}$, $(\rho^n)_{n\ge 1}$, $F$, and $\rho$ as in the statement. Setting
\begin{align*}
\Delta_n =\Big|\int_0^T \int_{E^M_1\times E^M_2} F^n(x,y,s) \rho^n_s(\dd x,\dd y)\dd s - \int_0^T \int_{E^M_1\times E^M_2} F(x,y,s) \rho_s(\dd x,\dd y)\dd s\Big|,
\end{align*}
the triangular inequality gives $\Delta_n\le \Delta_n^1 + \Delta^2_n$ with 
\begin{gather*}
    \Delta^1_n =\Big|\int_0^T \int_{E^M_1\times E^M_2} F^n(x,y,s) \rho^n_s(\dd x,\dd y)\dd s - \int_0^T \int_{E^M_1\times E^M_2}F(x,y,s) \rho^n_s(\dd x,\dd y)\dd s\Big|,\\
    \Delta^2_n =\Big|\int_0^T \int_{E^M_1\times E^M_2} F(x,y,s) \rho^n_s(\dd x,\dd y)\dd s - \int_0^T  \int_{E^M_1\times E^M_2} F(x,y,s) \rho_s(\dd x,\dd y)\dd s\Big|.
\end{gather*}
By the continuity and uniform integrability hypothesis on $F$ and the mapping theorem, $\Delta^2_n \to 0$ as $n\to \infty$. Moreover, by hypothesis we have $\Delta^1_n \le \Delta^{1,1}_n + \Delta^{1,2}_n$ where
\begin{gather*}
\Delta^{1,1}_n =  \int_0^TG^n(s)\int_{E^M_1\times E^M_2} (1+\|y\|_{E^M_2}) \rho^n_s(\dd x,\dd y) \dd s,\\
\Delta^{1,2}_n = C \int_{I_n}\int_{E^M_1\times E^M_2} (1+\|y\|_{E^M_2}) \rho^n_s(\dd x,\dd y) \dd s.
\end{gather*}
Fix $\e>0$. Since $\rho \in \cR^M_1$, we can fix $A>0$ such that 
$$
\int_0^T\int_{E^M_1\times E^M_2} \indiq_{\|y\|_{E^M_2}\ge A}(1+\|y\|_{E^M_2})\rho_s(\dd x,\dd y)\dd s \le \e.
$$
Then, we get
$$
\Delta^{1,1}_n \le A \int_0^T G^n(s) \dd s + C\int_0^T \int_{E^M_1\times E^M_2} \indiq_{\|y\|_{E^M_2} \ge A}(1+\|y\|_{E^M_2})\rho^n_s(\dd x,\dd y) \dd s. 
$$
According to the assumption on the sequence $(G^n)_{n\ge 1}$, the dominated convergence theorem and the Portemanteau theorem, we get that $\limsup_{n\ge 0} \Delta^{1,1}_n \le (C+1)\e$. This concludes that $\Delta^{1,1}_n \to 0$ as $n\to \infty$.

\vip

It ony remains to prove that $\Delta^{1,2}_n \to 0$ as $n\to \infty$. Since $(I_n)_{n\ge 1}$ is a non increasing sequence of closed sets, if we fix $n_0\in \nn$, we have thanks to the Portemanteau theorem, 
$$
\limsup_{n\to \infty}\int_{I_n}\int_{E^M_1\times E^M_2} (1+\|y\|_{E^M_2}) \rho^n_s(\dd x,\dd y) \dd s \le \int_{I_{n_0}}\int_{E^M_1\times E^M_2} (1+\|y\|_{E^M_2}) \rho_s(\dd x,\dd y) \dd s.
$$
The monotone convergence theorem allows us to conclude since $\rho \in \cR^M_1$.

\end{proof}

\section{Localized variational formula }\label{variationalformula}
A first step when proving Theorem~\ref{mainthm} is to obtain the following variational formula. Its proof is a slight adaptation of \cite[Thm. 3.1]{bdm} to Poisson processes with non constant intensity through a Girsanov argument. 
\begin{prop}\label{prop:formulevariationelle}
Let $M\in \nn$, $N\geq 1$, and a stochastic basis $(\Omega,\cF,\PP,(B^p,\bar N^p)_{p\in \ig 1,N\id})$. We set $(B^p_M)_{p\in \ig 1,N\id} := ((B^{p,i}_t)_{t\in [0,T]})_{p\in \ig 1,N\id, i \in \cU_M}$, $\bar N_M = \bar N(\cdot,(\cdot \cap \cU_M))$ and a process
$$
N^\lambda_M = (N^{p,\lambda^p}_M)_{p\in \ig 1,N\id}, \quad \mbox{ where for all } p\in \ig 1,N\id, \quad \lambda^p = (\lambda^{i,p}_k(B_M,N^\lambda_M))_{i\in \cU_M, k\in \ig 0,K\id }
$$
 with for all $p\in \ig 1,N\id$, all $i\in \cU_M$, all $k\in \ig 0,K\id$, $\lambda^{p,i}_k$ is a deterministic and measurable application and the process $(\lambda^{p,i}_k(B_M,N^\lambda_M)(t))_{t\in [0,T]}$ is predictable with respect to the filtration generated by $(B_M,\overline N_M)$ and bounded by above and by below by a positive constant. (see the beginning of Section \ref{sec:strategy} for the definition of $N^{p,\lambda^p}_M$.)

\vip

Then for all $F : \wW_M^{\ig 1,N\id} \times \mM_M^{\ig 1,N\id} \to \rr$ measurable and bounded,
\begin{align*}
-\frac1N \log \E\Big[ e^{-NF(B_M, N_M^{\lambda})}\Big] =&\inf_{\tilde\rho = (\tilde u,\tilde q)\in \mathrm{Adm}} \E\Big[ \int_0^{T} \frac1N\sum_{p=1}^N\sum_{i\in \cU_M}(\frac{\|\tilde u^{p,i}(t)|^2}{2} \\
&+ h(\tilde q^{p,i}(t) |\lambda^{i,p}(B_M + \tilde u_M, N^{\tilde q_M}_M)(t) )\dd t + F(B_M +\tilde u_M,N_M^{\tilde q_M}) \Big],
\end{align*}
see \eqref{eq:h} for the definition of $h$ and the beginning of Section \ref{sec:strategy} for the definitions of $\tilde q_M$ and $N_M^{\tilde q_M}$.
\end{prop}
\begin{proof}
We remark that the variational formula in \cite[Thm. 3.1]{bdm} works only for Poisson processes with constant intensity. As the initial intensity is non constant equal to $\lambda$, we resort to the use of the Girsanov theorem (see e.g~\cite[Ch. III, Thm. 5.45]{js}) conditionally to $B_M$. This is possible since $\ig 0,K\id  \times\cU_M\times [0,T]$ is compact, $B_M$ and $\overline{N}_M$ are independent under $\PP$ and by the boundedness property of $\lambda$. We get for all measurable and bounded $g : \mM_M \to \rr$, 
$$
\E\Big[g(N_M^{\lambda})|B_M\Big] = \E \Big[ g(N_M^{1_M}) e^{\psi_M(B_M, N_M^{1_M})}|B_M\Big], 
$$
with $1_M = (1^p_M)_{p\in \ig 1,N\id}$ where for all $p\in \ig 1,N\id$, $1^p_M = (1)_{i\in \cU_M}$ and
\begin{equation*}
    \begin{split}
      \Psi_M(B_M, N_M^{1_M})= \sum_{p=1}^N\sum_{i\in \cU_M}\sum_{k=0}^K\int_{[0,T]\times [0,1]} \log(\lambda^{p,i}_k(B_M, N^{1_M}_M)(s)) N^{p,1^p_M}_M(\{i\},\{k\},\dd s, \dd r) \\ +\sum_{p=1}^N\sum_{i\in \cU_M}\sum_{k=0}^K \int_{[0,T] \times [0,1]} (-\lambda^{p,i}_k(B_M, N^{1_M}_M)(s) + 1)\dd s \dd r,
    \end{split}
\end{equation*}
with $\Psi_M$ measurable. Applying the above transformation,  we get
\begin{align}\label{eeee}
-\frac1N \log \E\Big[ e^{-NF((B_M, N_M^{\lambda})}\Big] = -\frac1N \log \E\Big[ e^{-NF(B_M, N_M^{1_M}) + \Psi_M(B_M, N_M^{1_M})}\Big].
\end{align}
Let us now cut-off the functional on the right hand side in a convenient way in order to apply \cite[Thm. 3.1]{bdm} on it. For $A>0$, let $\tilde F_{A} := A\vee \tilde F\wedge (-A)$, with $\tilde F = (-NF +\Psi_M)$. 
According to \cite[Thm. 3.1]{bdm}, we get 
\begin{align*}
-\frac1N &\log \E\Big[ e^{\tilde F_{A}(B_M, N_M^{1_M})}\Big]\\
&= \inf_{(\tilde u,\tilde q)\in \mathrm{Adm}} \frac1N\sum_{p=1}^N\E\Big[ \int_0^T \sum_{i\in \cU_M}(\frac{|\tilde u^{p,i}(t)|^2}{2} +h(\tilde q^{p,i}(t) |1) )\dd t -\frac{\tilde F_{A} (B_M + \tilde u_M, N_M^{\tilde q_M})}{N})\Big].
\end{align*}
Let us take the limit $A \to \infty$ in the above equation. In the left hand side, since we can write 
\begin{align*}
    e^{\tilde F_{A}(B_M, N_M^{1_M})} =&  \indiq_{\tilde F(B_M, N_M^{1_M}) > 0}e^{A\wedge \tilde F(B_M, N_M^{1_M})} + \indiq_{\tilde F(B_M, N_M^{1_M}) \le 0} e^{\tilde F(B_M, N_M^{1_M})\vee (- A)},
\end{align*}
we can apply twice the monotone convergence theorem. In the right hand side, we apply Lemma~\ref{cvinf}, and we get
\begin{align}\label{eq:varformtilde}
-\frac1N \log \E\Big[ e^{\tilde F(B_M, N_M^{1_M})}\Big] =& \inf_{(\tilde u,\tilde q)\in \mathrm{Adm}} \frac1N \sum_{p=1}^N \E\Big[ \int_0^T \frac1N\sum_{i\in \cU_M}(\frac{|\tilde u^{p,i}(t)|^2}{2}\notag \\
&+h(\tilde q^{p,i}(t) |1) )\dd t + (F-N^{-1}\Psi_M)(B_M + \tilde u_M, N_M^{\tilde q_M}))\Big]. 
\end{align}
Now it remains to arrange the terms in the right hand side of \eqref{eq:varformtilde} such that, combined with \eqref{eeee}, we obtain the desired result.  Note that what is missing is the cost related to the generalized entropy $h$ between $\tilde q$ and the initial rate.

\vip

Using the definition of $h$, this gives in \eqref{eq:varformtilde},
\begin{align}\label{eq:varform2}
-\frac1N \log &\E\Big[ e^{\tilde F(B_M, N_M^{1_M})}\Big]= \inf_{(\tilde u,\tilde q)\in \mathrm{Adm}} \frac1N \sum_{p=1}^N\E\Big[ \int_0^T \sum_{i\in \cU_M}(\frac{|\tilde u^{p,i}(t)|^2}{2} \nonumber\\
&+\sum_{k=1}^K(\tilde q^{p,i}_k(t) \log(\tilde q_k^{p,i}(t)) - \tilde q^{p,i}_k(t) +1 )\dd t + (F-N^{-1}\Psi_M)(B_M + \tilde u_M, N_M^{\tilde q_M}))\Big].
\end{align}
In addition, note that for all $(\tilde u,\tilde q)\in \mathrm{Adm}$,
\begin{align*}
\E [\Psi_M (B_M+\tilde u_M,N_M^{\tilde q_M})] =& \frac1N \sum_{p=1}^N \E \Big[ \sum_{i\in \cU_M} \sum_{k=0}^K \int_0^T  (\tilde q^{p,i}_k(s) \log (\lambda^{i,p}_k(B_M + \tilde u_M, N^{\tilde q_M}_M)(s)) \\
&- \lambda^{i,p}_k(B_M + \tilde u_M, N^{\tilde q_M}_M)(s) + 1)\dd s  \Big].
\end{align*}
Plugging the above in \eqref{eq:varform2} we obtain, recalling the definition of $h$,
\begin{align*}
-\frac1N \log \E\Big[ e^{\tilde F(B_M, N_M^{1_M})}\Big]=& \inf_{(u,\tilde q)\in \mathrm{Adm}}\frac1N \sum_{p=1}^N \E\Big[ \int_0^T\sum_{i\in \cU_M}(\frac{|u^{p,i}(t)|^2}{2} \\
&+ h(\tilde q^{p,i}(t)|\lambda^{i,p}(B_M + \tilde u_M, N^{\tilde q_M}_M)(t))\dd t + F(B_M + \tilde u_M, N_M^{\tilde q_M}))\Big], 
\end{align*}
which concludes the proof combined with \eqref{eeee}
\end{proof}
Let $N\ge 1$ and $(\Omega,\cF,(\cF_t)_{t\in [0,T]},\PP, \mu^N)$ be a $N-\mathrm{IBD}(\nu^N_0, \sigma,b,\gamma)$. Assuming Lemma \ref{lem:existforte}, and gathering with Proposition \ref{prop:formulevariationelle}, we immediately get the following:
\begin{corollary}
Suppose that (A3) holds for the coefficients $\sigma$, $b$, $\gamma$. Then,

\vip

(i) for all $F : \cP(\gM) \to \rr$ measurable and bounded and all $M\in \nn^*$,
\begin{align*}
-\frac1N \log \E\Big[ e^{-NF(\mu^{\gM,N,M})}\Big] =& \inf_{\tilde\rho = (\tilde u,\tilde q)\in \mathrm{Adm}} \frac1N \sum_{p=1}^N\E\Big[ \int_0^{T\wedge \tau^p_M} \sum_{i\in \cN_t^{\tilde \rho}}\Big(\frac{|\tilde u^{p,i}(t)|^2}{2}\\
&+ h(\tilde q^{p,i}(t) |\gamma (X^{p,i}_t,\mu^{\gM,N,M}_t(\tilde \rho)) \Big)\dd t + F(\mu^{\gM,N,M}(\tilde\rho)) \Big],
\end{align*}
where $h$ defined in \eqref{eq:h}, $\mu^{\gM,N,M}(\tilde \rho)$ is defined as in \eqref{eq:mesureempiriquecutée} with respect to $\mu^N(\tilde \rho)$ which is a $N-\mathrm{CIBD}$ controlled by an extension of $\tilde \rho$, $\cN^{\tilde \rho}$ is as in Remark \ref{rk:remarkcontrol} and for all $p\in \ig 1,N\id$, $\tau^p_M =\tau_M(m^p(\tilde \rho))$.

\vip

(ii) for all $F : \cP(\gM) \to \rr$ measurable and bounded and all $M\in \nn^*$,
\begin{align*}
-&\frac1N \log \E\Big[ e^{-NF(\mu^{\gM,N,M})}\Big] =\\
&\inf_{\tilde\rho = (\tilde u,\tilde q)\in \mathrm{Adm}} \frac1N \sum_{p=1}^N\E\Big[ \int_0^{T\wedge \tau^p_M} \sum_{i\in \cN_t^{\tilde \rho}}\Big(\frac12\|\sigma(X^{p,i}_t,\mu^{\gM,N,M}_t(\tilde\rho))^{-1}(\tilde u^{p,i}(t) - b(X^{p,i},\mu^{\gM,N,M}_t(\tilde \rho))\|^2 \\
&+ h(\tilde q^{p,i}(t) |\gamma (X^{p,i}_t,\mu^{\gM,N,M}_t(\tilde \rho)) \Big)\dd t + F(\mu^{\gM,N,M}(\tilde\rho)) \Big],
\end{align*}
where $\mu^{N,M}(\tilde \rho)$ is a $N-\mathrm{CIBD}^*$ controlled by an extension of $\tilde \rho$, with the same notations as above.
\end{corollary}
\begin{proof}
Since (ii) is an immediate consequence of (i) using the change of variable 
$$
v^{p,i}(t) = \sigma(X^{p,i}_t,\mu^{\gM,N,M}_t(\tilde \rho))^{-1}(\tilde u^{p,i}(t) - b(X^{p,i}_t,\mu^{\gM,N,M}_t(\tilde \rho)))
$$
for all $t\in [0,T]$, all $p\in \ig 1,N\id$, all $i\in \cU_M$, it is sufficient to prove point (i).

\vip

Let us immediately consider the truncated version $\mu^{N,M}$. Thanks to Lemma \ref{lem:existforte} (which we establish immediately after this proof), there exists $H:\wW_M^{\ig 1,N\id} \times \mM_M^{\ig 1,N\id}  \to    \cP(\gM) $ measurable  such that $\mu^{\gM,N,M}= H(B_M,N_M^{q_M})$, with $q$ defined as in Definition \ref{def:IBD}-iii) (first bullet).

\vip

By Proposition \ref{prop:formulevariationelle} and Definition \ref{def:IBD}-iii) (first bullet), we have
\begin{align*}
-\frac1N \log \E\Big[ e^{-NF(\mu^{\gM,N,M})}\Big] =& \inf_{\tilde\rho = (\tilde u,\tilde q)\in \mathrm{Adm}} \frac1N \sum_{p=1}^N\E\Big[ \int_0^{T} \Big( \sum_{i\in\cU_M}\frac{|\tilde u^{p,i}(t)|^2}{2} \\
&+ \sum_{i\in \cN_t^{\tilde \rho}\cap \cU_M}h(\tilde q^{p,i}(t) |\gamma (X^{p,i}_t, H(B_M+\tilde u_M, N_M^{\tilde q_M})(t)))\Big)\dd t \\
&+ F(H(B_M+\tilde u_M, N_M^{\tilde q_M}) \Big].
\end{align*}
According to Lemma \ref{lem:existforte}, $H(B_M+\tilde u_M, N_M^{\tilde q_M}) = \mu^{\gM,N,M}(\tilde \rho)$, which gives that
\begin{align*}
-\frac1N \log \E\Big[ e^{-NF(\mu^{\gM,N,M})}\Big] =& \inf_{\tilde\rho = (\tilde u,\tilde q)\in \mathrm{Adm}} \frac1N \sum_{p=1}^N\E\Big[ \int_0^{T} \Big(\sum_{i\in \cU_M}\frac{|\tilde u^{p,i}(t)|^2}{2}\\
&+ \sum_{i\in \cN_t^{\tilde \rho}}h(\tilde q^{p,i}(t) |\gamma (X^{p,i}_t, \mu^{\gM,N,M}_t(\tilde \rho)))\Big)\dd t \\
&+ F(\mu^{\gM,N,M}(\tilde \rho)) \Big].
\end{align*}
To conclude, it remains to observe that since $ F(\mu^{\gM,N,M}(\tilde \rho))$ does not depend on $\tilde u^{p,i}(t)$ for all couple $(p,i,t) \in \ig 1,N\id \times \cU_M \times [0,T]$ such that $i\notin \cN_t^{\tilde \rho}$ and does not depend on $(\tilde u^{p,i}(t),\tilde q^{p,i}(t))$ for all couple $(p,i,t) \in \ig 1,N\id \times \cU_M \times [0,T]$ such that $t<\tau^p_M$, one can replace $((\tilde u^{p,i}(t),\tilde q^{p,i}(t) )_{t\in [0,T]}$ by $(\indiq_{t<\tau^p_M, i\in \cN_t^{\tilde \rho}}(\tilde u^{p,i}(t), \tilde q^{p,i}(t)))_{t\in [0,T]}$ for all $p\in \ig 1,N\id$ and $i\in \cU_M$ since this reduces the entropic cost.
\end{proof}
It remains now to prove the following:
\begin{lemma}\label{lem:existforte}
 Let $\nu_0$ a deterministic measure on $(\rr^d)^N$ and $\sigma$, $b$ and $(\gamma_k)_{k\in \nn}$ such that (A3) holds. There exists a measurable deterministic application $F$ such that for all $N-\mathrm{CIBD}(\nu_0,\sigma, b, \gamma)$
$$
(\Omega,\cF,(\cF^{c}_t)_{t\in [0,T]}, \PP, \rho, \mu^N(\rho)),
$$
with $\mu^{\wW\times \mM,N}(\rho) = N^{-1} \sum_{p=1}^N \delta_{(B^{p}, \overline N^p)}$ and $\E[\gC (\mu^N(\rho))] < \infty$,
we have 
$$
(\mu^{\gM,N}_t(\rho))_{t\in [0,T]} = F\Big(\Big(\Big(B^{p,i}_t + \int_0^t u^{p,i}(s)\dd s\Big)_{t\in [0,T]}\Big)_{p\in \ig 1,N\id, i\in \cU}, (N^{p,q^p})_{p\in \ig 1,N\id}\Big),
$$
where for all $p\in \ig 1,N\id$, all $i\in \cU$, all $k\in \ig 0,K\id$ and all $A\in \cB (\rr)$,
$$
N^{p,q^p}([0,t],\{i\}, \{k\},  A) = \int_0^t \int_0^\infty \indiq_{r\le q^{p,i}_k(s)}\indiq_A(r) \overline N^p (\dd s,\{i\},\{k\}, \dd r).
$$
\end{lemma}
\begin{proof}
Fix $N\ge 1$.
{\it Step 1.} We first prove the result for $N$-CIBD (see Definition \ref{def:CIBD})
$$
(\Omega, \cF, (\cF_t)_{t\in [0,T]},\PP,(\rho^p)_{p\in\ig 1,N\id},\mu^N(\beta))
$$
with $\rho^p = (0,q^p)$ for all $p\in \ig 1,N\id$. 

\vip 

We write
$$
\mu^{\gM,N}(\beta) = \frac1N \sum_{p=1}^N \delta _{m^p(\beta)},
$$
as in Definition \ref{def:IBD}. We define for all $p\in \ig 1,N\id$ the sequence of stopping time $(\sigma^p_k)_{k\ge 0}$ by induction as follows : we set $\sigma^p_0 = 0$ and for all $k\ge 0$, we set
$$
\sigma^p_{k+1} = \inf \Big\{ t\ge \sigma^p_k : \cN_t(m^p(\beta)) \ne \cN_{\sigma^p_k}(m^p(\beta)) \Big\},
$$
with the convention $\inf \emptyset = T$. By definition of a $N-\mathrm{CIBD}$, there exists a sequence of explicit measurable deterministic functions $(f^p_k)_{p\in \ig 1,N\id, k\ge 0}$ and $(g^p_k)_{p\in \ig 1,N\id, k\ge 0}$ such that for all $p\in \ig 1,N\id$, all $k\ge 0$, 
$$
\sigma^p_k = f^p_k(N^{p,q^p}) \quad \mbox{ and } \quad \cN_{\sigma^p_{k+1}}(m^p(\beta)) \setminus \cN_{\sigma^p_{k}}(m^p(\beta)) = g^p_k(N^{p,q^p}).
$$
 Then, according to (A3)-(b), and an induction argument, we get that for every $k\ge 0$, the process $(\mu^{\gM,N}_t(\beta))_{t\in [0,\sigma_k]}$ is a deterministic measurable function of $(B^{p})_{p\in \ig 1,N\id}$ and $ ( N^{p,q^p})_{p\in \ig 1,N\id}$. Since $(\mu^{\gM,N}_t(\beta))_{t\in [0,\sigma_k]}$ converges a.s. to $(\mu^{\gM,N}_t(\beta))_{t\in [0,T]}$ as $k\to \infty$ according to Lemma \ref{lem:nonextinct}-(i), we get the existence of a deterministic measurable application $F$ such that 
$$
(\mu^{\gM,N}_t)_{t\in [0,T]} = F((B^{p})_{p\in \ig 1,N\id}, (N^{p,q^p })_{p\in \ig 1,N\id})).
$$
The pathwise uniqueness property of the classical SDE and the explicit expression of the sequences $(f^p_k)_{p\in \ig 1,N\id,k\ge 0}$ and $(g^p_k)_{p\in \ig 1,N\id,k\ge 0}$ imply that this identity still holds with the same $F$ for all $N-\mathrm{IBD}$ with the same coefficients.

\vip

{\it Step 2.} We now prove the result for a general $N-\mathrm{CIBD}$
$$
(\Omega, \cF, (\cF_t)_{t\in [0,T]},\PP,(\rho^p)_{p\in \ig 1,N\id},\mu^N(\rho)).
$$
We set for all $p\in \ig 1,N\id$, the averaged control $\hat\rho^p = (u^p,q^p)$ of $\rho^p$, see Remark \ref{rk:jensen}.

\vip

By using Step 1, localising and using the Girsanov theorem for a finite familly of independent Brownian motions one can show as in \cite[page 81]{bdf} that
$$
(\mu^{\gM,N}_t(\rho))_{t\in [0,T]} = F\Big(\Big((B^{p,i}_t+\int_0^t u^{p,i}(s)\dd s)_{t\in [0,T]}\Big)_{i\in \cU,p\in \ig 1,N\id}, (N^{p,q^p})_{p\in \ig 1,N\id}\Big)\Big),
$$
which concludes.
\end{proof}

\section{Controlled propagation of chaos}\label{sec:CPOC}
In this section, we show a Propagation of chaos type result for localized $N-\mathrm{CIBD}^*$ towards localized $\mathrm{CMVBD}^*$. This will be a crucial ingredient to prove the localized lower-bound and upper-bound. Moreover, because of our strategy to work with localized processes, one needs to show the link between localized $\mathrm{CMVBD}^*$ and $\mathrm{CMVBD}^*$, while the connection between localized $N-\mathrm{CIBD}^*$ and $N-\mathrm{CIBD}^*$ is obvious. This will be done in Proposition \ref{prop:Mtoinfty}

\vip

Take a sequence $(\mu^N(\rho^N))_{N\ge 1}$ of $N$-$\mathrm{CIBD}^*$ each potentially defined on a different probability space. We restrict ourself in the case where for all $N\ge 1$, $\rho^N$ is an averaged relaxed control (see Remark \ref{rk:jensen}). It will be clear in Section \ref{sec:lowerbound} and \ref{sec:upperbound} why this is harmless. We consider for all $N\ge 1$, $\mu^{N,M}(\rho^N) := (\mu^N(\rho^N))^M$ as in Definition \ref{def:restrictM}.

\vip


The scheme of proof is the same as in \cite{bdf}, first we show a tightness and a controlled propagation of chaos result.
\subsection{Tightness}
This section closely follows the strategy of \cite{bdf} except that we have to handle the extra randomness in the cost function coming from the jump rate of the starting IBD.

\vip

To prove the lower bound, it is sufficient to do so for every subsequence $(N_k)_{k\ge 1}$ satisfying
\begin{align}\label{borneEZ}
\mbox{ for all } k\ge 1, \quad \E^{N_k}[\gC_M(\mu^{N_k,M}(\rho^{N_k}))] \le 2\| F\|_\infty,
\end{align}
where $\E^{N_k}$ is the expectation relative to the probability space associated with $\mu^{N_k,M}(\rho^{N_k})$. Indeed,  
\begin{align*}
\liminf_{N\to \infty}& (\E^{N}[\gC_M(\mu^{N,M}(\rho^{N}))] + \E^{N_k} [ F(\mu^{\gM,N,M}(\rho^N))] )\\
=& \lim_{k\to \infty}(\E^{N_k}[\gC_M(\mu^{N_k,M}(\rho^{N_k}))] + \E^{N_k} [ F(\mu^{\gM,N_k,M}(\rho^{N_k}))])
\end{align*}
for some subsequence $(N_k)_{k\ge 1}$. Thus,   if it is not possible to find $k$ large enough such that the above inequality does hold for all the following ranks, then the lower bound holds trivially. For the reader's convenience, we will use the above assumption, but we will not relabel the subsequence. 

\vip

 
\vip

\begin{lemma}\label{lem:tightness}
The family $(\cL (\mu^{N,M}(\rho^{N})))_{N\in \nn}$ is a tight family of $\cP(\cZ_M)$-valued random variables.
\end{lemma}
\begin{proof}
We know that the first marginal of $(\mu^{M,N}(\rho^{N}))_{N\ge 0}$ is tight according to (A5) and \eqref{borneEZ} and the fact that the transformation $\Theta \in \cP(\cZ) \mapsto \Theta^M\in \cP(\cZ_M)$ of course preserves the tightness of the first marginal. The third and the fourth marginals are easily tight. It remains to show that the second marginal is also tight. Observe that
$$
g(\rho) = \int_{[0,T]\times E^M_1\times E^M_2} \Big(\|x\|^2_{E^M_1} + \sum_{i\in \cU_M} \sum_{k=0}^Ky^i_k\log (y^i_k) \Big)\rho(\dd t,\dd x, \dd y)
$$ 
is a tight function for $\cR^M_1$ that is, it is bounded from below by $-TK|\cU_M|e^{-1}$ and has compact level sets in $\cR^M_1$. To verify the last property take $c \in (0, \infty)$ and let $R_c = \{\rho \in \cR^M_1 : g(\rho) \le
c\}$. We will show that $R_c$ is compact in $\cR^M_1$. 
Thanks to $\sigma$-additivity and the Markov inequality we get that for all $A>0$ large enough,
\begin{align}\label{markov}
\sup_{\rho\in R_c} \rho\Big([0,T]\times \Big\{ (x,y)\in E^M_1\times E^M_2 : \|x\|_{E^M_1} + \|y\|_{E^M_2} >2A\Big\}\Big) \le \frac{c}{A^2} + \frac{2c}{A\log (A)}.
\end{align}
The second term comes from the fact that, thanks to the Jensen's inequality, for $A$ large enough and $y \in E^M_2$ such that $\| y\|_{E^M_2} >A$, we have
\begin{align}\label{eq:jensenstyle}
  \|y\|_{E^M_2}\log(\|y\|_{E^M_2})\! &\le\! \sum_{i\in \cU_M}\!\sum_{k=0}^K y^i_k\log(y^i_k) + \log ( K|\cU_M|) \|y \|_{E^M_2} \notag\\
  &\le\! \sum_{i\in \cU_M}\!\sum_{k=0}^K y^i_k\log(y^i_k) + \frac12 \|y \|_{E^M_2}\log (\|y\|_{E^M_2}).  
\end{align}

\vip

Hence $R_c$ is tight and thus relatively compact as a subset of $\cR$. Let $(\rho_n )_{n\in \nn} \subset
R_c$ be such that $(\rho_n)_{n\in \nn}$ converges weakly to $\rho_\infty$ for some $\rho_\infty \in \cR$. We should now show that this convergence also takes place in $\cR_1$ and that  $\rho_\infty \in R_c$. To show the first point, we check that $\rho_\infty$ has finite first moment and that the first moment of $(\rho_n )_{n\in \nn}$ converges to that of $\rho_\infty$. Then, the fact that $\rho_\infty \in R_c$ easily comes from 
a version of Fatou’s lemma (cf. \cite[Thm. A.3.12, p. 307]{bde}).

By the definition of $R_c$ and the same version of Fatou’s lemma (correcting the positivity of the sequence with the good constant),
\begin{align*}
c &\ge  \liminf_{n\to\infty}\int_{[0,T]\times
E_1^M\times E^M_2}
\Big(\|x\|^2_{E^M_1}+\sum_{i\in \cU_M}\sum_{k=0}^K y^i_k\log(y^i_k)\Big)\rho_n (\dd t, \dd x,\dd y) \\
&\ge \int_{[0,T]\times
E^M_1\times E^M_2}
\Big(\|x\|^2_{E^M_1}+\sum_{i\in \cU_M}\sum_{k=0}^K y^i_k\log(y^i_k)\Big)\rho_\infty (\dd t,\dd x ,\dd y).
\end{align*}
This gives that $\rho_\infty$ has a finite first moment thanks to the Cauchy-Schwarz inequality, the fact that there exists $C>0$ such that $x\le C + x\log (x)$ for all $x\ge 0$ and the fact that $\rho_\infty$ has finite mass applying again  the Fatou lemma. Let us show now the convergence of the first moments.
Let $A>0$. We have for all $\rho \in \cR_c$, 
\begin{align*}
    \int_0^T \int_{E^M_1\times E^M_2 }    \indiq_{\{
 \|x\|_{E^M_1}>A\}}
\|x\|_{E^M_1}\rho(\dd t\times\dd x\times\dd y)
\le\int_0^T \int_{E^M_1\times E^M_2 }     
\frac{\|x\|^2_{E^M_1}}{A}\rho(\dd t,\dd x,\dd y)  \le \frac{c}{A}, 
\end{align*}

and
\begin{align*}
\int_0^T \int_{E^M_1\times E^M_2 }   & \indiq_{\{
 \|y\|_{E^M_2}>A\}}
\|y\|_{E^M_1}\rho(\dd t,\dd x,\dd y)\\
&\le \int_0^T \int_{E^M_1\times E^M_2 }    \indiq_{\{
 \|y\|_{E^M_2}>A\}}
\|y\|_{E^M_1}\frac{\log(\|y\|_{E^M_2})}{\log (A)}\rho(\dd t,\dd x,\dd y) \le \frac{2c}{\log (A)}.
\end{align*}
In the last inequality, we used again \eqref{eq:jensenstyle}.

\vip

Therefore, using weak convergence,
\begin{align*}
\limsup_{n\to \infty}& \int_{[0,T]\times E^M_1\times E^M_2}(\|x\|_{E^M_1}+\|y\|_{E^M_2}) \rho_n(\dd t,\dd x,\dd y)\le \frac{c}{A} + \frac{2c}{\log (A)} \\
&+ \int_{[0,T]\times\{(x,y)\in E^M_1\times E^M_2
: \|x\|_{E^M_1}\le A\}}
\|x\|_{E^M_1}\rho_\infty(\dd t, \dd x, \dd y)\\
&+ \int_{[0,T]\times\{(x,y)\in E^M_1\times E^M_2
: \|y\|_{E^M_2}\le A\}}
\|y\|_{E^M_2}\rho_\infty(\dd t, \dd x, \dd y)\\
&\le \frac{c}{A} + \frac{2c}{\log (A)} + \int_{[0,T]\times E^M_1\times E^M_2}
(\|x\|_{E^M_1}+\|y\|_{E^M_2})\rho_\infty(\dd t,\dd x,\dd y).
\end{align*}
Passing to the limit $A\to \infty$ gives us the good upper bound above. The same lower bound  holds by Fatou's lemma.
It follows that 
\begin{align*}
\lim_{n\to \infty} &\int_{[0,T]\times E^M_1\times E^M_2}
(\|x\|_{E^M_1}+\|y\|_{E^M_2})\rho_n(\dd t, \dd x , \dd y) \\
&= \int_{[0,T]\times E^M_1\times E^M_2}
(\|x\|_{E^M_1}+\|y\|_{E^M_2})\rho_\infty(\dd t , \dd x , \dd y ).
\end{align*}
We can thus conclude that $g$ is a tightness function on $\cR^M_1$.
\vip

 Following \cite{bdf}, we can now define a function $G : \cP ( \cZ_M ) \to [0, \infty]$ by
$$
G(\Theta) =
\int_{\cZ_M} g(\rho) \Theta(\dd \mu, \dd \rho , \dd w, \dd \nu).
$$
Then $G$ is a tightness function on second marginals in $\cP ( \cZ_M )$ (see~\cite[Thm. A.3.17, p. 309]{bde}). Thus in order to prove tightness of the second marginals of
$(\mu^{N,M} )_{N\in\nn}$ (as random measures) it is enough to show that
\begin{align}\label{eq:coutfini}
    \sup_{N\in \nn} \E^{N}[G(\mu^{N,M} (\rho^{N}))] < \infty.
\end{align}
First, we get that for all $(x^p)_{p\in \ig 1,N\id} \in E^M_1$, all $p\in \ig 1,N\id$ and all $t\in [0,\tau^p_M]$,
\begin{align*}
    \sum_{i\in \cU_M} \|x^{p,i}\|^2 \le& 2M\Big( \sum_{i\in \cU_M} \|\sigma (X^{p,i}_t,\mu^{\gM,N,M}_t(\rho^N))^{-1}(x^{p,i} - b(X^{p,i}_t,\mu^{\gM,N,M}_t(\rho^N)))\|^2 \\
    &+  \sum_{i\in \cU_M} \|\sigma^{-1}(X^{p,i}_t,\mu^{\gM,N,M}_t(\rho^N))b(X^{p,i}_t,\mu^{\gM,N,M}_t(\rho^N))\|^2 \Big)\\
   \le& 2M\sum_{i\in \cU_M} \|\sigma (X^{p,i}_t,\mu^{\gM,N,M}_t(\rho^N))^{-1}(x^{p,i} - b(X^{p,i}_t,\mu^{\gM,N,M}_t(\rho^N)))\|^2 + 2M^2|\cU_M|.
\end{align*}
Second, from the definition of $h$, we get for all $p\in \ig 1,N\id$, all $(y^p)_{p\in \ig 1,N\id}\in (E^M_2)^N$, all $t\in [0,\tau^p_M]$,
\begin{align*}
 \sum_{i\in \cU_M}\sum_{k= 0}^K y^{p,i}_k \log(y^{p,i}_k)&\le \sum_{i\in \cU_M}h\Big(y^{p,i} \Big|\gamma \Big( X^{p,i}_{t} ,\mu^{\gM,N,M}_t(\rho^N)\Big) \Big)\\
 &+\sum_{i\in \cU_M} \sum_{k= 0}^K y^{p,i}_k \log \Big(\gamma_k \Big( X^{p,i}_t ,\mu^{\gM,N,M}_t(\rho^N)\Big)\Big) + \sum_{i\in \cU_M}\sum_{k=0}^K y^{p,i}_k \quad \mbox{ a.s.},   
\end{align*}
where 
$$
\tau^p_M = \tau_M(m^p(\rho^{N})), \quad m^p(\rho^{N}) = \Big( \sum_{i\in \cU_M} \delta_{X^{p,i}_{t}} \Big)_{t\in [0,T]} \quad \mbox{ and } \quad \mu^{\gM,N}(\rho^{N}) = \frac{1}{N}\sum_{p=1}^N \delta_{m^p(\rho^{N})}.
$$

According to \eqref{eq:cout} and the above, we obtain that there exists a positive constant $C_M>0$ only depending on $M$ such that
\begin{align*}
G(\mu^{N,M}(\rho^{N})) \le& C_M\Big( 1 + \gC_M(\mu^{N,M}(\rho^{N})) \\
&+ \frac1N \sum_{p=1}^N \int_0^{T\wedge \tau^p_M}\sum_{i\in \cU_M} \sum_{k=0}^K y^{p,i}_k \Big( \log \Big(\gamma_k \Big( X^{p,i}_t,\mu^{\gM,N,M}_t(\rho^{N})\Big)\Big) +1\Big) \dd t\Big)\mbox{ a.s.}.
\end{align*}
According to the definition of $\tau^p_M$, even if it means to enlarge the constant $C_M$ we get
\begin{align}\label{eq:zzz}
G(\mu^{N,M}(\rho^{N})) &\le C_M\Big(1+\gC_M(\mu^{N,M}(\rho^{N})) + \frac{1}N \sum_{p=1}^N \int_0^{T\wedge \tau^p_M}\int_{E^M_1\times E^M_2}\|y\|_{E^M_2}\rho_t(\dd x, \dd y) \dd t\Big).
\end{align}
Thanks to a similar reasoning as for \eqref{eq:jensenstyle}, we can find a constant $C>0$ large enough such that
$$
\frac{C_M}N \sum_{p=1}^N \int_0^{T\wedge \tau^p_M}\int_{E^M_1\times E^M_2}\|y\|_{E^M_2}\rho_t(\dd x, \dd y) \dd t \le C + \frac12 G(\mu^{N,M}(\rho^{N})).
$$
The last inequality together with \eqref{eq:zzz} gives us that
$$
G(\mu^{N,M}(\rho^{N})) \le 2C_M(1+\gC_M(\mu^{N,M}(\rho^{N}))) +C,
$$
which concludes according to \eqref{borneEZ}.
\end{proof}
\subsection{Martingale Problem}\label{subsec:martingales}
Having in mind the definition of Controlled McKean-Vlasov branching diffusion as in Remark \ref{rk:thetacuneloi}-(iii), our goal is to define a martingale problem characterizing their laws. We see that we need to define a martingale problem involving several processes that captures the correlations between the motion of the particles and the randomness used to define it. In this section we will always limit ourselves to martingale problems involving only a finite and prescribed amount of Brownian motions labelled in $\cU_M$ with $M\in \nn^*$. We will see in Section \ref{sec:justif} how we will get rid of this.  

We introduce now the canonical coordinates we use  for given $z =(m,\rho,w,\nu) \in \cZ_M$. Classically  the motion of the particles is represented by the empirical measure 
$$
(m^M_t)_{t\in [0,T]} = \Big( \sum_{i\in \cN_{(t\wedge \tau_M(m))^-}(m) \cap \cU_M} \delta_{(i,z^i_{t\wedge \tau_M(m)})}\Big)_{t\in [0,T]},
$$
where
$$
(m_t)_{t\in [0,T]} = \Big( \sum_{i\in \cN_{t}(m)} \delta_{(i,z^i_{t})}\Big)_{t\in [0,T]}.
$$

\vip

 Now, the part representing the Brownian noise would be of course respectively represented by $w$ and it remains to find a way to amount for the Poissonian noise. It is not obvious how to do the latter since we need to have a canonical representation of all the jumps in our population given by $\nu$. We need thus to construct a finite process that keeps track of the points that $\nu$ drew from $[0,T]\times \cD_M$ where $\cD_M = \cU_M\times \ig 0,K\id \times\rr_+$. A naive idea would be to pose for example 
 $$\tilde P_t: = \int_0^t \int_{\cD_M}\indiq_{r\le A}\nu(\dd s,\dd i, \dd k, \dd r),$$
for some $A>0$. The trajectory of this finite process would help  us identify some time instants realized by $\nu$ such that $r\leq A$, but we would not know for example which $r$ exactly corresponds to them. In addition, as we cut with $A$ to have something finite, we miss many outcomes. This is why, we specially design a function $\psi$ that will enable us to get exactly what we need from $\nu$. We set
\begin{align*}
P_t(z) := \int_0^t\int_{\cD_M} \psi(i,k,r)\nu(\dd s,\dd i, \dd k , \dd r).
\end{align*}

Here we fix 
\begin{align}\label{eq:psi}
\psi :(i,k,r)\in \cU_M\times\ig 0,K\id\times \rr_+ \mapsto \sum_{p\ge 0}\indiq_{r\in I_p} \exp (-r-m(i,k,p))
\end{align}
 where for all $p\ge 0$, $I_p = [p,p+1)$ and where the application $m : \cU_M\times\ig 0,K\id\times \nn \to \nn$ is a bijection such that for all $(i,k)\in \cU_M\times \ig 0,K\id$, $m(i,k,\cdot)$ is increasing. The crucial point of this choice is that
 \begin{itemize}
     \item $\psi$ is injective,
     \item by Fubini, we have that \begin{align}\label{eq:massepsi}
    \sum_{i\in\cU_M}\sum_{k= 0}^K \int_0^\infty \psi(i,k,r) \dd r = \int_0^\infty e^{-r}\dd r =1 <\infty,
    \end{align}
     \item the set
     \begin{align}\label{eq:domainepsi}
\cD_\psi := \{ (i,k,r) \in \cU_M\times \ig 0,K\id\times \rr_+ : \psi \mbox{ is not continuous at } (i,k,r)\} = \cU_M\times \ig 0,K\id\times \nn,
\end{align}
is Lebesgue negligeable,
\item if $r$, $r'\in I_p$ for some $p\in \nn$, then $|\psi (r) - \psi(r')|\le |r-r'|$.
\end{itemize}

\vip

We are now ready to give the definition of the process that is typically used in martingale problems:

Let $z = (m,\rho,w,\nu) \in \cZ_M$,  $\Theta \in \cP(\cZ_M)$,  $F\in C^2(\rr^{2+d|\cU_M|})$,  $\varphi \in C^2(\cU_M\times \rr^{d})$, $t\in [0,T]$ and $\cH : \cU_M \times \{1, \dots,d\} \to \{ 3, \dots 2+|\cU_M|d \}$  a bijection. We denote  by $\Theta|_\gM(t)$ the time marginals of $\Theta|_\gM$. Let us  now define 
\begin{align*}
 M^{\Theta}_{t}&(z) := F(\langle \varphi, m^M_t\rangle,P_t(z), w_t)-F(\langle \varphi ,m^M_0\rangle,0,0) \\
 &- \int_0^t C^{\Theta}_s(z) \dd s - \int_0^t \int_{\cD_M} \indiq_{r\le y^i_k}J^1_s(i,k,r,z) \dd r \   \pi^i_k\# \rho_s(\dd y^i_k) \ \dd s\\
 &- \int_0^t \int_{\cD_M}\int_0^\infty \indiq_{r>y^i_k}J^2_s(i,k,r,z) \dd r \   \pi^i_k\# \rho_s(\dd y^i_k) \ \dd s.
\end{align*}
where $\pi^i_k : (x,y)\in E^M_1\times E^M_2 \mapsto y^i_k$ and for all $s\in [0,T]$, $i\in \cN_s(m^M)$, $k\in \ig 0,K\id $, $r\geq 0$, $y_k^i\geq 0$
\begin{align*}
C^{\Theta}_s(z) =& \Big[\partial_1 F(\langle \varphi , m^M_{s}\rangle, P_s(z), w_{s}) \langle\cL^{\Theta}_s \varphi,m^M_s\rangle \\
&+ \frac12 \partial^2_1 F (\langle \varphi , m^M_{s}\rangle, P_s(z), w_{s}) \sum_{i\in \cN_s(\mu^M)} \| \sigma(z^i_s,\Theta^\gM_s)  \nabla \varphi (i,z^i_s)\|^2\\
&+\frac12\sum_{i\in \cU_M}\sum_{p=1}^{d}\partial^2_{\cH (i,p)} F (\langle \varphi , m^M_s\rangle, P_s(z), w_{s}) \\
&+\frac12 \sum_{i\in \cN_s(m^M)}\sum_{p=1}^d\sum_{\ell=1}^{d}\partial^2_{1,\cH (i,p)}F(\langle \varphi , m^M_s\rangle, P_s(z), w_{s})\partial_p \varphi (i,z^i_s) \sigma_{p,\ell}(x^i_s,\Theta^\gM_s)\Big],\\
J^1_s(i,k,r,z) =& F(\langle \varphi,m^M_{s^-} +\indiq_{\cN_s(m^M)}(- \delta_{(i,z^i_s)} + \sum_{j=1}^k\delta_{(ij,z^{i}_s)})\rangle,P_{s^-}(z)+\psi(i,k,r),w_s)\\
&- F(\langle \varphi,m^M_{s^-}\rangle,P_{s^-}(z),w_s) ,\\
J^2_s(i,k,r,z) =& F(\langle \varphi,m^M_{s^-}\rangle,P_{s^-}(z)+\psi(i,k,r),w_s)\\
&- F(\langle \varphi,m^M_{s^-}\rangle,P_{s^-}(z),w_s) ,
\end{align*}
where we write $m^M = \Big(\sum_{i\in \cN(m^M)} \delta_{(i,z^i_t)}\Big)_{t\in [0,T]}$ ( and omit to write the stopping times for the sake of conciseness ) and for all $i \in \cU_M$ all $\xi\in \rr^d$,
$$
\cL^{\Theta}_s\varphi (i,\xi)= \nabla \varphi(i,\xi) \cdot\int x \rho_s(\dd x\times \dd y) + \frac12 \sum_{p,\ell=1}^d \partial_{p,\ell} \varphi (i,\xi)(\sigma (\xi,\Theta^\gM_s )\sigma^T(\xi,\Theta^\gM_s))_{p,\ell}.
$$
\begin{rk}\label{rk:randomnesscontamination}
Observe in the previous expressions that if $\rho \in \mathrm{Adm}$ with 
$$
(\rho_s)_{s\in [0,T]} = (\delta_{u(s),q(s)})_{s\in [0,T]}
$$
then we have for example
\begin{align}\label{eq:dirac=mesure}
      \int_0^t\sum_{i\in \cU_M} \sum_{k=0}^K \int_0^\infty  &\indiq_{r\le q^i_k(s)}J^1_s (i,k,r,z)\dd r \dd s \notag\\
      &= \int_0^t\sum_{i\in \cU_M} \sum_{k=0}^K \int_0^\infty \int_0^\infty \indiq_{r\le y^i_k}J^1_s (i,k,r,z)\dd r \pi^i_k\# \rho_s (\dd y^i_k) \dd s.
\end{align}
Even if the left hand side of \eqref{eq:dirac=mesure} still have meaning for a relaxed control, setting $$
q^i_k(s) = \int y^i_k \pi^i_k \# \rho_s(\dd y^i_k),
$$
this expression is not continuous in $\rho$ contrary to the right hand side of \eqref{eq:dirac=mesure}, which is the reason of the expression of $(M^{\Theta}_t)_{t\in [0,T]}$.
Therefore, one needs to interpret the right hand side of \eqref{eq:dirac=mesure} as the part of a martingale problem concerning the jumps. To this end we perfom the following interversion of integrals thanks to Fubini : 
\begin{align*}
\int_0^t\sum_{i\in \cU_M} \sum_{k=0}^K \int_0^\infty& \int_0^\infty \indiq_{r\le y^i_k}J^1_s (i,k,r,z)\dd r \pi^i_k\# \rho_s (\dd y^i_k) \dd s \\
&= \int_0^t\sum_{i\in \cU_M} \sum_{k=0}^K \int_0^\infty F^{i,k}_{\rho_s}(r) J^1_s (i,k,r,z)\dd r  \dd s\\
&= \int_0^t\sum_{i\in \cU_M} \sum_{k=0}^K \int_0^\infty \int_0^1 \indiq_{a\le F^{i,k}_{\rho_s}(r)} J^1_s (i,k,r,z)\dd a\dd r  \dd s,
\end{align*}
where we have set $F^{i,k}_{\rho_s} (r) = \pi^i_k\#\rho_s (\{ y^i_k : r\le y^i_k\})$. In the same manner, we get
\begin{align*}
  \int_0^t\sum_{i\in \cU_M} \sum_{k=0}^K \int_0^\infty& \int_0^\infty \indiq_{r > y^i_k}J^2_s (i,k,r,z)\dd r \pi^i_k\# \rho_s (\dd y^i_k) \dd s \\
&=    \int_0^t\sum_{i\in \cU_M} \sum_{k=0}^K \int_0^\infty \int_0^1 \indiq_{a\ge F^{i,k}_{\rho_s}(r)} J^2_s (i,k,r,z)\dd a\dd r  \dd s.
\end{align*}

\vip

This illustrates that if $\rho_n \to \rho$ as $n\to \infty$, with $\rho_n \in \mathrm{Adm}$ for all $n\ge 0$ and $\rho \notin \mathrm{Adm}$ the convergence is in a so weak sense that if $\rho$ is too singular with respect to the sequence $(\rho_n)_{n\ge0}$, this creates randomness at the limit, which is represented by the extra parameter $a\in [0,1]$.
\end{rk}
The previous remark incites us to introduce the notion of extended $CMVBD^*$: 
\begin{defi}\label{def:eCMVBD}
Let $K\ge 2$, $\nu_0 \in \cP(\rr^d)$. We say that the tuple
$$
(\Omega,\cF,(\cF_t)_{t\in [0,T]},\PP,\rho, (m_t(\rho))_{t\in [0,T]},B, \overline N )
$$
is an extended $\mathrm{CMVBD}^*(\nu_0,\sigma,b,\gamma)$ if the following holds.
\begin{enumerate}
    \item[i)] The tuple $(\Omega,\cF,(\cF_t)_{t\in [0,T]},\PP,B,\bar N)$ is a stochastic basis on which is defined the couple $(\rho,(m_t(\rho))_{t\in [0,T]})$.
\item[ii)] There exists a Poisson point process $\check N$ with intensity measure $\dd s\otimes\sum_{i\in \cU}\delta_i\otimes \sum_{k\in \ig 0,K\id}\delta_k\otimes  \dd r\otimes \dd a$ such that $\check N (\cdot \times [0,1]) = \overline{N}(\cdot)$ and for all $t\in [0,T]$, $\check N([0,t),\cdot)$ is $\cF_t$-previsible.
\item[iii)] $\rho$ is a relaxed control with respect to the filtration $(\cF_t)_{t\in [0,T]}$ and we write its averaged relaxed control $\hat\rho (\dd t,\dd x,\dd y) = \delta_{(u(t),q(t))} \dd t$, 
\item[vi)]  $m \in \gM$ is a $(\cF_t)_{t\in [0,T]}$-adapted process given by
\begin{itemize}
\item Let us denote for all  $t\in [0,T]$, the set of live individuals at time $t$ by $\cN_t(m)$. Consider for all $s\in [0,T]$, all $i_0\in \cU$, all $k_0\in \nn$, the process $(N^{\rho,i_0,k_0,e}_t)_{t\in [0,T]}$ defined as
\begin{align*}
    \mbox{ for all } t\in [0,T], \quad N^{\rho,i_0,k_0,e}_t = \int_0^t\int_{\cD\times [0,1]}\indiq_{a\le F^{i,k}_{\rho_s}(r)} \check N (\dd s,\dd i,\dd k,\dd r,\dd a)
\end{align*}

. If  $(N^{\rho,i,k,e}_t)_{t\in [0,T]}$ jumps at the time $t$, then 
\begin{itemize}
    \item if $i\notin \cN_t(m)$ nothing happens, i.e. $\cN_{t}(m) = \cN_{t-}(m)$,
    \item if $i\in \cN_t(m)$ and $k\ge 1$, the individual $i$ is removed from $\cN_t(m)$ and replaced by $i1,\dots, ik$, i.e. $\cN_{t}(m) = (\cN_{t-}(m)\setminus \{i\})\cup \{i1,\dots,ik\}$
    \item if $i\in \cN_t(m)$ and $k=0$, $i$ is removed without being replaced, i.e., $\cN_{t}(m) = \cN_{t-}(m)\setminus \{i\}$.
\end{itemize}
\item there exists a family of $\rr^d$-processes $((X^i_t)_{t\in [0,T]})_{i\in \cU}$ such that for all $t\in [0,T]$,
$$
m_t(\rho) = \sum_{i\in \cN_t(m)} \delta_{(i,X^i_t)},
$$
and for all two consecutive jump times of $(\cN_t(m))_{t\in [0,T]}$ $T_1$ and $T_2$,we have for all $i\in \cN_{T_1}(m)\setminus \cN_{T_1-}(m)$,
\begin{align}\label{eq:SDEbtweentime4}
 X^{i}_t = X^{i^-}_{T_1^-} + \int_{T_1}^t \sigma (X^{i}_s,\mu^{\gM}_s )\dd B^{i}_s +\int_{T_1}^t  b(X^{i}_s,\mu^{\gM}_s )\dd s,\quad \mbox{ for all } t\in [T_1,T_2],
\end{align}
and for all $i\in \cN_{T_1}(m)\cap \cN_{T_1-}(m)$,
\begin{align*}
 X^{i}_t = X^{i}_{T_1^-} + \int_{T_1}^t \sigma (X^{i}_s,\mu^{\gM}_s )\dd B^{i}_s +\int_{T_1}^t  b(X^{i}_s,\mu^{\gM}_s )\dd s,\quad \mbox{ for all } t\in [T_1,T_2],
\end{align*}
where for all $s\in [0,T]$, $\mu^\gM_s$ is the law of $m_s$ and $X_0^{\emptyset}$ follows the law $\nu_0$.
\end{itemize}

\end{enumerate}
\end{defi}

We set 
$$
\cZ^e = \gM \times \cR_1\times \wW\times \mM^e
$$
where $\mM^e$ is the space of $\sigma$-finite point measures on $[0,T]\times \cD\times [0,1]$ which is endowed with the weak convergence topology.
\begin{rk}\label{rk:extendedtosimple}
  (i) Notice that if 
  $$
  (\Omega,\cF,(\cF_t)_{t\in [0,T]},\PP,\rho, (m_t(\rho))_{t\in [0,T]},B, \overline N )
  $$ 
  is an extended $\mathrm{CMVBD}^*(\nu_0,\sigma,b,\gamma)$ and if $\rho$ is an averaged control (see \ref{rk:jensen}), then the tupple is a $\mathrm{CMVBD}^*(\nu_0,\sigma,b,\gamma)$. Indeed, in this case, for all $i\in \cU$, all $k\in \ig 0,K\id$, all $s\in [0,T]$ and all $r\ge 0$,  $F^{i,k}_{\rho_s}(r) = \indiq_{r\le q^i_k(s)}$ so that for all $a\in (0,1]$,
  $$
  \indiq_{a\le F^{i,k}_{\rho_s}(r)} = \indiq_{a\le 1} \indiq_{r\le q^i_k(s)}.
  $$
  This implies that for all $i_0\in \cU$, all $k_0\in \ig 0,K\id$ and all $t\in [0,T]$,
  $$
  N^{\rho,i_0,k_0,e}_t = \int_0^t \int_{\cD\times [0,1]} \indiq_{k_0 = k, i_0=i,r\le q^i_k(s)} \overline N (\dd s,\dd i,\dd k,\dd r) =  N^{\rho,i_0,k_0}_t,
  $$
 see \eqref{def:jumpprocess}, since $\check N(\cdot,[0,1]) = \overline N (\cdot)$ by definition.

 \vip

 (ii) One can also define in the same way the notion of $M$-localized extended $\mathrm{MCVBD}^*$ as in Definition \ref{def:locCMVBD}. We would write similarly $\cZ^e_M = \gM\times \cR^M_1\times \wW_M\times \mM^e_M.$
\end{rk}
We are now ready to give the following lemma explaining the correspondence between localized extended $\mathrm{CMVBD}$ and the above process $M$. Recall \eqref{eq:tauM} for the definition of $\tau_M$.
\begin{lemma}\label{lemma:problememartingalegeneral}
   (i) Let $\Theta_M \in \cP(\cZ_M)$ such that $\Theta_M ( \{ (m,\rho,w,\nu) : w_0 = 0\}) = 1$. Then, $\Theta_M$ is the law of a $M$-localized extended $\mathrm{CMVBD}^*$ if and only if $(M^{\Theta_M}_{t\wedge \tau_M}(z))_{t\ge 0}$ is a local martingale under $\Theta_M$ for the canonical filtration $(\cG_t)_{t\ge 0}$ for all $F\in C^2((\rr)^{2+d|\cU_M|})$, all $\varphi \in C^2(\cU_M\times \rr^d)$.

    \vip

    Moreover, in order to show that $\Theta_M$ is the law of a $M$-localized extended $CMVBD^*$, it is enough to check the local martingale property for those $(M^{\Theta_M}_{t\wedge \tau_M})_{t\ge 0 }$ with $F \in \cI_1\cup \cI_2$ and $\varphi\in \cI_3$ where
    \begin{gather*}
\cI_1 = \Big\{ x \in \rr^{d|\cU_M|+2}\mapsto  x^i, i \in \ig 1, d|\cU_M|+2\id \Big\}\cup\Big\{ x \in \rr^{d|\cU_M|+2}\mapsto  x^ix^j, i,j \in \ig 1, d|\cU_M|+2\id \Big\},\\
\cI_2 = \Big\{ x \in \rr^{d|\cU_M|+2} \mapsto e^{i(u_1x^1 + u_2x^2)}, u_1,u_2\in \QQ\Big\} ,\\
\cI_3 = \Big\{ (\indiq_{j\in A})_{j\in \cU_M}, A\in \cP(\cU_M) \Big\}\cup\Big\{(\indiq_{j=i}\mathrm{Id})_{j\in \cU_M}, i\in \cU_M \Big\}.
\end{gather*}

\vip

(ii) Let $\Theta \in \cP(\cZ)$ such that $\Theta ( \{ (m,\rho,w,\nu) : w_0 = 0\}) = 1$. Then, $\Theta$ is the law of an extended $\mathrm{CMVBD}^*$ if and only if for all $M>0$, $(M^{\Theta}_{t\wedge \tau_M}(z))_{t\ge 0}$ is a local martingale under $\Theta$ for the canonical filtration $(\cG_t)_{t\ge 0}$ for all $F\in C^2((\rr)^{2+d|\cU_M|})$, all $\varphi \in C^2(\cU_M\times \rr^d)$.

    \vip

    Moreover, in order to show that $\Theta$ is the law of an extended $\mathrm{CMVBD}^*$, it is enough to check the local martingale property for all $M>0$ for those $(M^{\Theta}_{t\wedge \tau_M})_{t\ge 0 }$ with $F \in \cI_1\cup \cI_2$ and $\varphi\in \cI_3$.

\end{lemma}
\begin{proof}
We first prove (i). The direct sense classicaly comes from the Itô's formula, so we now focus on the indirect sense. Suppose that under $\Theta_M \in \cP(\cZ_M)$, $(M_{t\wedge \tau_M}^{\Theta_M}(z))_{t\in [0,T]}$ is a local martingale for all $F\in \cI_1\cup \cI_2$, $\varphi \in \cI_3$.

\vip

According to \cite{jpbmart}[Theorem 13.55 page 436], (for which in the proof we can restrict ourself to the first and second degree monomials and to the functions $f_u(x) = \exp (i u\cdot x)$ with $u\in \QQ^2$ by density of $\QQ^2$ in $\rr^2$) in the cases where $F$ only depends on its first two coordinates and fixing $i\in \cU_M$ and choosing $\varphi = (\indiq_{j^-=i})_{j\in \cU_M}$, and using Lemma \ref{lemma:representationpoisson} we get that there exists, even if it means to enlarge the probability space, a point process $\hat N^i$ on $[0,T]\times\cD_M\times [0,1]$ with random intensity measure $\dd s\otimes\sum_{i\in \cU_M}\delta_i\otimes\sum_{k=0}^K \delta_k\otimes  \dd r\otimes \dd a$ such that for all $t\in [0,T]$,
\begin{align*}
\Big|\{ j\in \cU_M : j\in \cN_{t\wedge d^i}(m^M)&\mbox{ and } j^-=i\}\Big|=\sum_{k=0}^K \langle \indiq_{j=ik},m^M_{t\wedge d^i}\rangle \\
=& \int_{b^i}^{(b^i\vee t)\wedge d^i} \int_{\cD_M\times [0,1]} (k-1)\indiq_{i=j,a\le F^{i,k}_{\rho(s)}(r)} \check N^i (\dd s,\dd j,\dd k, \dd r,\dd a),
\end{align*}
and
\begin{align*}
P_t =& \int_0^t\int_{\cD_M\times[0,1]}\psi(i,k,r) \check N^i(\dd s,\dd i ,\dd k,\dd r, \dd a) \\
=& \int_0^t\int_{\cD_M} \psi(i,k,r)\check N^i(\dd s,\dd i,\dd k, \dd r,[0,1]). 
\end{align*}
By definition of $P_t$, and writing $(\mu,\rho, W,\overline N)$ the canonical process under $\Theta_M$, we get that for all $t\in [0,T]$,
$$
\int_0^t \int_{\cD_M} \psi(i,k,r) \overline{N} (\dd s,\dd i,\dd k,\dd r) =\int_0^t\int_{\cD_M}\psi(i,k,r) \check N^i(\dd s,\dd i,\dd k,\dd r, [0,1]).
$$
Since $\psi$ is injective and since for all $t\ge 0$, $\overline N ( \{t\}\times \cD_M)$ and $\check N^i (\{t\}\times \cD_M\times [0,1])$ belongs to $\{0,1\}$, we get that $\overline N (\cdot) = \check N^i(\cdot\times [0,1])$, which concludes for the existence of the Poissonian noise setting 
$$
\check N(\dd s,\dd j, \dd k, \dd r, \dd a) = \sum_{i\in \cU_M} \indiq_{j=i}\check N^i(\dd s, \dd j, \dd k, \dd r, \dd a).
$$
Moreover, fixing $i\in \cU_M$, according to \cite{jpbmart}[Theorem 13.55 page 436] again and some density argument applied in the case where $F$ does not depend on its second variable and $\varphi=(\indiq_{j=i}\mathrm{Id})_{j\in \cU_M}$, we get, even if it means to enlarge the probability space, the existence of a Brownian motion $(B^i_t)_{t\ge 0}$ such that for all $t\in [b^i(m),d^i(m)]$,
\begin{align*}
X^i_t =& X^{i^-}_{b^i(m)} + \int_{b^i(m)}^t \sigma (X^i_s,\Theta_M^\gM(s))\dd B^i_s +\int_{b^i(\mu)}^t \int_{E_1\times E_2} x^i\rho_s(\dd x,\dd y) \dd s \\
W^i_t =& B^i_t, 
\end{align*}
which concludes.

\vip

We now prove point (ii), but this follows from the same arguments as in point (i) and Lemma \ref{lem:nonextinct}-(i).
\end{proof}

\begin{rk}
    As explained in Budhiraja, Dupuis, Fischer \cite[Remark 4.2]{bdf} one needs to consider a filtration that does satisfy the usual conditions when dealing with SDE's. However, since the martingales involved would be, choosing an adequate localizing sequence of stopping times, stochastically continuous and uniformly bounded, it will always be possible to work with the filtrations $(\cG^{\Theta_M}_{t^+})_{t\in [0,T]}$ or $(\cG^{\Theta^e}_{t^+})_{t\in [0,T]}$, where $(\cG^{\Theta_M}_{t})_{t\in [0,T]}$ ( respectively $(\cG^{\Theta^e}_{t})_{t\in [0,T]}$) denotes the $\Theta_M$-augmentation (respectively the $\Theta^e$-augmentation ) of $(\cG_{t})_{t\in [0,T]}$. Indeed, every martingale under $\Theta_M$ (respectively $\Theta^e$) with respect to the filtration $(\cG_t)_{t\ge 0}$ is also a martingale with respect to the filtration $(\cG^{\Theta_M}_{t^+})_{t\in [0,T]}$ (respectively $(\cG^{\Theta^e}_{t^+})_{t\in [0,T]}$). 
\end{rk}

\begin{rk}\label{rk:slightmodification}
    The martingale problem we will consider in the next section is a slight modification of the one we have introduced in Lemma \ref{lemma:problememartingalegeneral} even though the proof is the same. The point is to avoid even heavier notations and technicalities because of the definition of several different stopping times for different processes we consider in the same martingale problem.
\end{rk}

\subsection{Controlled Propagation of chaos}\label{subsec:controlledPOC}
The main result of this subsection is the the following crucial Lemma \ref{lem:controlledPOC}.  

\begin{lemma}\label{lem:controlledPOC}
Let $M\in \nn\cup\{\infty\}$ and suppose that $(\tilde \mu^{N,M})_{N\ge 1}$ is tight and fix $\mu^M$ an accumulation point. Then there exists 
 $\Theta^{e,M} \in\cP(\cZ^e_M)$ the law of a $M$-localized extended $\mathrm{CMVBD}^*$ such that $\mu^M = \Theta^{e,M}$ a.s.
\end{lemma}
\begin{rk}
(i) In the preceeding susbsection, we only proved tightness for $M\in \nn$. However, this result in the case $M=\infty$ will be usefull for Proposition \ref{prop:Mtoinfty}.

\vip

(ii) The fact that the probability space can be enlarged (because of the extra parameter $a$) is a problem here since we do not recover an element of $\cP^M_\infty$. We will see at the end of this section how to handle this issue.
\end{rk}
\begin{proof}
Let $(\mu^{N_j,M})_{j\ge 0}$ a subsequence of $(\mu^{N,M})_{N\ge 1}$ converging to some $\mu^M \in \cP(\cZ_M)$ in law. Using the Skorohod  representation theorem, we can achieve the almost sure convergence even if it means to change the original probability space to some $(\tilde \Omega,\tilde \cF,\tilde \PP)$. Let us from now on consider that $(\mu^{N,M})_{N\ge 1}$ converges almost surely to a random variable $\mu^M$ without relabelling. We will now characterize this limit $\mu^M$.

\vip

We will consider a slight modification of the martingale problem introduced in Subsection \ref{subsec:martingales} because one wants to use randomized stopping time to ensure continuity as in \cite{bdf} and it will be more comfortable to use two different stopping time to bound both the continuous trajectories part and the jump part, which is specific to our problem. Indeed, if one wanted to use one single stopping time for all the processes involved, then it amounts to show some continuity of one process stopped at the stopping time related to the other process, which is tedious. 

\vip 

Let us define the measurable space $(\hat \cZ_M, \cB(\hat \cZ_M))$ where $ \hat \cZ_M = \cZ_M\times [0,1]$ and $\cB(\hat \cZ_M)$ is the associated Borel $\sigma$-algebra. We introduce for all $A >0$ large enough all $z = (m,\rho,w,\nu)\in \cZ_M$, all $\Theta \in \cP(\cZ_M)$ and all $u\in [0,1]$,
\begin{gather*}
\tau^1_A(z,u) := \inf \Big\{ t\ge 0 : v(z,t) \ge A + u \Big\}\wedge \tau^1_{M-u/A}(m),\\
\tau^2_A(z,u) := \inf \Big\{ t\ge 0 : \sup_{s\in [0,t]} P_s(z) \ge A+u \Big\},
\end{gather*}
with $\tau^1_{M-u/A}(m)$ defined  in \eqref{eq:tau1M} and
$$
v(z,t) = \int_0^t \int_{E_1^M\times E_2^M} (\|x\|_{E^M_1}+\|y\|_{E^M_2})\rho_s(\dd x\times \dd y)\dd s + \sup_{s\in [0,t]}\sup_{i\in \cU_M} \|w^i_s\|.
$$
 Finally we set for all $A>0$ large enough, all $t\ge 0$,
\begin{align*}
 M^{\Theta,A}_{t}&(z,u) := F(\langle \varphi, m^M_{t\wedge \tau^1_A}\rangle,P_{t\wedge \tau^2_A}(z), w_{t\wedge \tau^1_A})-F(\langle \varphi ,m^M_0\rangle,0,0) \\
 &- \int_0^{t}\indiq_{s\le \tau^1_A} C^{\Theta,A}_s(z) \dd s - \int_0^{t} \sum_{i\in \cU_M}\sum_{k=0}^K \int_0^\infty \int_0^\infty \indiq_{r\le y^i_k}J^{1,A}_s(i,k,r,z)\dd r \   \pi^i_k\# \rho_s(\dd y^i_k) \ \dd s\\
 &- \int_0^{t} \sum_{i\in \cU_M}\sum_{k=0}^K \int_0^\infty \int_0^\infty \indiq_{r> y^i_k}J^{2,A}_s(i,k,r,z) \dd r \   \pi^i_k\# \rho_s(\dd y^i_k) \ \dd s,
\end{align*}
where $\tau^1_A$ and $\tau^2_A$ respectively stand for $\tau^1_A(z,u)$ and $\tau^2_A(z,u)$ and for all $s\in [0,T]$, 
\begin{align*}
C^{\Theta,A}_s(z) =& \partial_1 F(\langle \varphi , m^M_{s}\rangle, P_{s\wedge \tau^2_A}(z), w_{s}) \langle\cL^{\Theta}_s \varphi,m^M_{s}\rangle \\
&+ \frac12 \partial^2_1 F (\langle \varphi , \mu^M_{s}\rangle, P_{s\wedge \tau^2_A}(z), w_{s}) \sum_{i\in \cN_{s}(\mu)} \| \sigma(x^i_{s},\Theta^\gM_s)  \nabla \varphi (i,z^i_{s})\|^2\\
&+\frac12\sum_{i\in \cU_M}\sum_{p=1}^{d}\partial^2_{\cH (i,p)} F (\langle \varphi , m^M_{s}\rangle, P_{s\wedge \tau^2_A}(z), w_{s}) \\
&+\frac12 \sum_{i\in \cN_{s}(\mu^M)}\sum_{p=1}^d\sum_{\ell=1}^{d}\partial^2_{1,\cH (i,p)}F(\langle \varphi , m^M_{s}\rangle, P_{s\wedge \tau^2_A}(z), w_{s})\partial_p \varphi (i,z^i_{s}) \sigma_{p,\ell}(z^i_{s},\Theta^\gM_s),
\end{align*}
where $\cH$ is as in Subsection \ref{subsec:martingales} and for all $i\in \cU_M$, $k\in \ig 0,K\id $, $r\geq 0$, $y_k^i\geq 0$
\begin{align*}
J^{1,A}_s&(i,k,r,z) =\indiq_{s\le \tau^1_A\vee \tau^2_A}\Big[ F(\langle \varphi,m^M_{(s\wedge \tau^1_A)^-} +\indiq_{s\le \tau^1_A,i\in \cN_{s^-}(m^M)}(- \delta_{(i,z^i_{s})} + \sum_{j=1}^k\delta_{(ij,z^{i}_{s})})\rangle,\\
&P_{(s\wedge \tau^2_A)^-}(z)+\indiq_{s\le \tau^2_A}\psi(i,k,r),w_{s\wedge \tau^1_A})- F(\langle \varphi,m^M_{(s\wedge \tau^1_A)^-}\rangle,P_{(s\wedge \tau^2_A)^-}(z),w_{s\wedge \tau^1_A})\Big],\\
J^{2,A}_s&(i,k,r,z) = \indiq_{s\le \tau^2_A} \Big[F(\langle \varphi,m^M_{(s\wedge\tau^1_A)^-} \rangle,P_{s^-}(z)+\psi(i,k,r),w_{ s\wedge\tau^1_A})\\
&- F(\langle \varphi,m^M_{(s\wedge\tau^1_A)^-}\rangle,P_{s^-}(z),w_{s\wedge\tau^1_A})\Big],
\end{align*}
According to Lemma \ref{lemma:problememartingalegeneral} (as mentionned in Remark \ref{rk:slightmodification}, here we use a slight modification of this Lemma because of the two different stopping times we use but the proof is exactly the same) it is sufficient in order to conclude to show that for all $F\in \cI_1\cup \cI_2$, all $\varphi \in \cI_3$, all $A>0$, all $t_0<t_1 \in [0,T]\cap \QQ_+$, all $\Psi$ in a countable family of $\cG_{t_0}$-measurable elements of $C_b(\hat \cZ_M,\rr)$ generating the $\sigma$-algebra $\cG_{t_0}$, $\Phi(\mu^M) = 0$ a.s. where $\Phi = \Phi_{F,\varphi,A,\Psi,t_1,t_0}$ with
\begin{align*}
\Phi_{F,\varphi,A,\Psi,t_1,t_0}: \Theta \in \cP(\cZ_M) \mapsto \E_{\Theta\otimes \lambda} \Big[\Psi ( M^{\Theta,A}_{t_1}-M^{\Theta,A}_{t_0})\Big],
\end{align*}
with $\lambda$ the Lebesgue measure on $[0,1]$. Indeed this quantity is c\`adl\`ag in $t_0$ and $t_1$ according to the c\`adl\`ag property of $M^{\Theta,A}_\cdot$ and the dominated convergence theorem. Moreover, according to Definition \ref{def:restrictM}, we only need to show the martingale property for times strictly less than $\tau_M$ (see \eqref{eq:tauM} for its definition). Then, checking the martingale property for the trajectory process stopped at $\tau^1_A$ for all $A>0$ is sufficient to conclude, recalling \eqref{eq:tau1M}, since for all $u\in [0,1]$ and all $m \in \gM$,
\begin{align*}
    \tau^1_{M-u/A}(m) \to \tau^1_M(m) \quad \mbox{ as } A \to \infty.
\end{align*}
 We now establish this result and we split the proof in several steps. We fix $F\in \cI_1\cup \cI_2$, $\varphi\in \cI_3$, $A\in \nn$, $t_0< t_1 \in [0,T]\cap \QQ_+^*$ and $\Psi$ a $\cG_{t_0}$-measurable element of $C_b(\hat \cZ_M,\rr)$.

\vip

{\it Step 1.} We show that this is sufficient to show that for all $\tilde K\in \nn$, $\Phi_{\tilde K}(\mu^M) = 0$ a.s. where
\begin{align*}
\Phi_{\tilde K} : \Theta \in \cP(\cZ_M) \mapsto \E_{\Theta\otimes \lambda} \Big[\Psi ( M^{\Theta,A,\tilde K}_{t_1}-M^{\Theta,A,\tilde K}_{t_0})\Big], 
\end{align*}
with for all $t\in [0,T]$,
\begin{align}\label{martpoisson}
 M^{\Theta,A,\tilde K}_t&(z,u) := F(\langle \varphi, m^M_{t\wedge \tau^1_A}\rangle,P^{\tilde K}_{t\wedge \tau^2_A}, w_{t\wedge \tau^1_A})-F(\langle \varphi ,m^M_0\rangle,0,0)\notag \\
 &- \int_0^t \indiq_{s\le \tau^1_A}C^{\Theta,A,\tilde K}_s(z) \dd s -\int_0^t \sum_{i\in \cU_M} \sum_{k=0}^K\int_0^\infty \int_0^\infty \indiq_{r\le y^i_k}J^{1,A,\tilde K}_s(i,k,r,z)\dd r \pi^i_k\# \rho_s(\dd y^i_k)\dd s\\
 &-\int_0^t \sum_{i\in \cU_M} \sum_{k= 0}^K\int_0^\infty \int_0^\infty \indiq_{r> y^i_k}J^{2,A,\tilde K}_s(i,k,r,z)\dd r \pi^i_k\# \rho_s(\dd y^i_k)\dd s,\notag
\end{align}
where for all $s\in [0,T]$, 
\begin{align*}
C^{\Theta,A,\tilde K}_s(z) =& \partial_1 F(\langle \varphi , m^M_{s}\rangle, P^{\tilde K}_{s\wedge \tau^2_A}, w_{s}) \langle\cL^\Theta_s \varphi, m^M_s\rangle \\
&+ \frac12\partial^2_1 F (\langle \varphi , m^M_s\rangle, P^{\tilde K}_{s\wedge \tau^2_A}, w_{s}) \sum_{i\in \cN_s(m^M)} \| \sigma(x^i_s,\Theta^\gM_s)  \nabla \varphi (x^i_s)\|^2\\
&+\frac12\sum_{i\in \cU_M}\sum_{p=1}^d\partial^2_{\cH(i,p)} F (\langle \varphi , m^M_s\rangle, P^{\tilde K}_{s\wedge \tau^2_A}, w_{s}) \\
&+\frac12 \sum_{i\in \cN_s(m^M)}\sum_{p=1}^d\sum_{\ell=1}^d\partial_{1,\cH(i,p)}F(\langle \varphi , m^M_s\rangle, P^{\tilde K}_{s\wedge \tau^2_A}, w_{s})\partial_k \varphi (x^i_s) \sigma_{p,\ell}(x^i_s,\Theta^\gM_s),
\end{align*}
where $\cH$ is as in Subsection \ref{subsec:martingales} and
\begin{align*}
J^{1,A,\tilde K}_s&(i,k,r,z) =\indiq_{s\le \tau^1_A\vee \tau^2_A}\Big[F(\langle \varphi,m^M_{(s\wedge \tau^1_A)^-} + \indiq_{s\le \tau^1_A,i\in \cN_{s^-}(m^M)}(- \delta_{(i,z^i_{s})} + \sum_{j=1}^k\delta_{(ij,z^{i}_{s})})\rangle,\\
&P^{\tilde K}_{(s\wedge \tau^2_A)^-}+\indiq_{s\le\tau^2_A}\psi(i,k,r),w_{s\wedge \tau^1_A }) - F(\langle \varphi,m^M_{(s\wedge \tau^1_A)^-}\rangle,P^{\tilde K}_{(s\wedge \tau^2_A)^-},w_{s\wedge \tau^1_A})\Big],\\
J^{2,A,\tilde K}_s&(i,k,r,z) =\indiq_{s\le \tau^2_A} \Big[ F(\langle \varphi,m^M_{( s\wedge\tau^1_A)^-}\rangle,P^{\tilde K}_{s^-}+\psi(i,k,r),w_{s\wedge\tau^1_A}) \\
&- F(\langle \varphi,m^M_{(s\wedge\tau^1_A)^-}\rangle,P^{\tilde K}_{s^-},w_{s\wedge\tau^1_A})\Big],
\end{align*}
and for all $t\in [0,T]$, all $z = (m,\rho,w,\nu)\in \cZ$,
\begin{align*}
P^{\tilde K}_t(z) =  \int_0^t \int_{\cD_M}\indiq_{r<\tilde K} \psi(i,k,r)\nu(\dd s, \dd i,\dd k, \dd r),
\end{align*}
with $\psi$ given by \eqref{eq:psi}.

\vip

First, we see that according to the mean value inequality, for all $s\in [0,T]$, all $(i,k,r)\in \cD_M$, 
\begin{align}\label{eq:premieremajo}
    |J^{1,A,\tilde K}_s(i,k,r,z)& -J^{1,A}_s(i,k,r,z)|\le \indiq_{s\le \tau^1_A\vee \tau^2_A}2\| \partial_2 F \|_{\infty, K_A} |P^{\tilde K}_{(s\wedge \tau^2_A)^-}-P_{(s\wedge \tau^2_A)^-}|,
\end{align}
where $\|\cdot \|_{\infty,K_A}$ denotes the supremum on $K_A$, a compact set only depending on $A$. Then, we see that one can write
\begin{align}\label{eq:j2asadifference}
J^{2,A,\tilde K}_s(i,k,r,z) = f(P^{\tilde K}_{s^-}) \quad \mbox{ and } \quad J^{2,A}_s(i,k,r,z) = f(P_{s^-}),
\end{align}
with
\begin{align*}
    \mbox{ for all } x\in \rr_+, \quad 
    f(x) = \indiq_{s\le \tau^2_A}\int_{x} ^{x + \psi (i,k,r)} \partial_2F (\langle \varphi,m^M_{(s\wedge \tau^1_A)^-}\rangle,v,w_{s\wedge \tau^1_A}) \dd v.
\end{align*}
According to the mean value inequality again, we deduce that
\begin{align}\label{eq:deuxiememajo}
|J^{2,A,\tilde K}_s(i,k,r,z)-J^{2,A}_s(i,k,r,z)|\le& \indiq_{s\le \tau^2_A}\psi(i,k,r) \| \partial^2_2 F \|_{\infty,K_A} |P^{\tilde K}_{s^-}-P_{s^-}|.
\end{align}
Using \eqref{eq:premieremajo} and \eqref{eq:deuxiememajo}, we deduce that for all $t\in \{t_0,t_1\}$, $\tilde \PP$-a.e $\omega \in \Omega$,
\begin{align*}
\Big|\E_{\gM^{M}(\omega)\otimes \lambda}[M^{\gM^{M}(\omega),A}_t - M^{\gM^{M}(\omega),A,\tilde K}_t]\Big| \le D^1_{\tilde K} + D^2_{\tilde K} + D^3_{\tilde K},
\end{align*}
where
\begin{align*}
D^1_{\tilde K} =& \E_{\mu^M(\omega)\otimes \lambda}\Big[\Big|\ F(\langle \varphi, m^M_{t\wedge\tau^1_A(\mu^M(\omega))}\rangle,P_{t\wedge \tau^2_A}, w_{t\wedge \tau^1_A(\mu^M(\omega))}) \\
&- F(\langle \varphi, m^M_{t\wedge \tau^1_A(\mu^M(\omega))}\rangle,P^{\tilde K}_{t\wedge \tau^2_A}, w_{t\wedge \tau^1_A(\mu^M(\omega))}) \\
&-\int_0^t \indiq_{s\le \tau^1_A(\mu^M(\omega))}(C^{\mu^M(\omega),A}_s -  C^{\mu^M(\omega),A,\tilde K}_s ) \dd s\Big|\ \Big],\\
D^2_{\tilde K} =& 2\|\partial_2 F\|_{\infty,K_A} \E_{\mu^M(\omega)\otimes \lambda}\Big[ \int_0^{T} |P_{(s\wedge \tau^2_A)^-} - P^{\tilde K}_{(s\wedge \tau^2_A)^-}|\sum_{i\in \cU_M} \sum_{k= 0}^K \int_0^\infty y^i_k\pi^i_k\#\rho_s(\dd y^i_k) \dd s\Big]\\
D^3_{\tilde K} =&\| \partial^2_2 F\|_{\infty,K_A}\E_{\mu^M(\omega)\otimes \lambda} \Big[\sum_{i\in \cU_M}\sum_{k=0}^K \int_0^{T\wedge \tau^2_A} \int_0^\infty \int_{y^i_k}^\infty \psi(i,k,r)|P_{s^-}-P^{\tilde K}_{s^-}|\pi^i_k\#\rho_s(\dd y^i_k) \dd s\Big]\\
\le & C_A\E_{\mu^M(\omega)\times \lambda} \Big[ \int_0^{T\wedge \tau^2_A}|P_{s^-}-P^{\tilde K}_{s^-}|\dd s\Big],
\end{align*}
with
$$
C_A :=\| \partial^2_2 F\|_{\infty,K_A}\sum_{i\in \cU_M} \sum_{k=0}^K \int_0^\infty \psi (i,k,r) \dd r < \infty,
$$
because $\int_0^\infty\pi^i_k\#\rho_s(\dd y^i_k) = 1$ for all $s\in [0,T]$.

\vip

Since by the monotone convergence theorem, a.s. for all $t\in [0,T]$, $P^{\tilde K}_{t\wedge \tau^2_A} \to P_{t\wedge \tau^2_A}$ and $P^{\tilde K}_{(t\wedge \tau^2_A)^-} \to P_{(t\wedge \tau^2_A)^-}$ as $\tilde K \to \infty$, we get by continuity and the dominated convergence theorem that $D^1_{\tilde K} + D^3_{\tilde K}\to 0$ as $\tilde K \to \infty$. Indeed, for all $s\in [0,\tau^2_A]$, $|P_{s^-}-P^{\tilde K}_{s^-}| \le 2(A+1)$ by definition of $\tau^2_A$.

\vip

Finally, according to the definition of $\tau^2_A$ again, we have $D^2_{\tilde K} \to 0$ as $\tilde K\to \infty$ thanks to the dominated convergence theorem since the random variable in the expectation is bounded by 
$$
2(A+1)\int_{E^M_1\times E^M_2}\|y\|_{E^M_2}\rho_s(\dd x,\dd y) \dd s,
$$
which is $\tilde \PP$-a.e. integrable by definition of $\rho$

\vip

{\it Step 2} Fix $\tilde K\in \nn$. The goal of this step is to show that $\Phi_{\tilde K}$ is a continuous application at $\mu^M(\omega)$ for $\tilde \PP$-a.e $\omega \in \tilde\Omega$.

\vip

{\it Step 2.1} This first step is devoted to show that 
$$
S:(z,u)\in \cZ_M\times [0,1] \mapsto (\tau^1_A(z,u),\tau^2_A(z,u),m^M_{(\tau^1_A(z,u))^-})
$$
is continuous at every $(z,u) \in \cZ_M\times [0,1]$ such that $\nu$ does not charge $\cD_\psi$ and $u\notin \cA_z$ where $\cA_z$ is a countable set we will define in the proof. 

\vip

According to Lemma \ref{lemma:contpoisson}-(ii), we have that $\tau^2_A$ is continuous at every $(z,u)$ with $z = (m,\rho,w,\nu)$ such that $A+u \notin \cA^2_z$ and $\nu$ does not charge $\cD_\psi$, where
 $$
 \cA^2_z = \{ c\in \rr_+ : \mbox{ there exists } t\in [0,T] \mbox{ such that } P_t(z) = c\}.
 $$ 
 Moreover, using the same reasoning as in Bhudiraja-Dupuis-Fischer \cite{bdf}, $\tau^1_A$ is non continuous only at $(z, u)$ such that $A+u \in \cA^{1,v}_z$ where
\begin{gather*}
 \cA^{1,v}_z = \Big\{c\in \rr_+ : v(z,s) = c \mbox{ for all } s \in [t,t+\delta], \mbox{ for some } t\in [0,T], \mbox{ some } \delta >0\Big\}.
\end{gather*}
Finally, $m^M_{(\tau^1_A)^-}$ discontinuous only at $(z,u)$ such that $\tau^1_A$ is discontinuous at $(z,u)$ or $\tau^1_A(z,u) \in J(z)$ with $J(z)$ the set of the instants of jump of $m^M$.

\vip

We conclude setting
$$
\cA_z = \Big\{ u\in [0,1] : A+u \in \cA^{1,v}_z\cup \cA^2_z \quad \mbox{ or } \quad \tau^1_A(z,u) \in J(z)\Big\},
$$
which is countable since $\cA^{1,v}_z$, $\cA^2_z$ and $J(z)$ are and for all $z\in \cZ_M$, $\tau^1_A$ is increasing in $u$.

\vip

{\it Step 2.2} We prove that a.s. $(\mu^M_t)_{t\in [0,T]}$ is continuous. According to \cite[Theorem 10.2, page 148]{ek}, it is sufficient to show that a.s.
$$
\sup_{t\in [0,T]} d_{LP}( \mu^{\gM,N,M}_t(\rho^N), \mu^{\gM,N,M}_{t^-}(\rho^N)) \to 0 \quad \mbox{as } N \to \infty.
$$
Write for all $t\in [0,T]$, $\mu^{\gM,N,M}_t(\rho^N) = \frac1N \sum_{p=1}^N \delta_{m^p_t}$, by the definition of $\mu^{N,M}(\rho^N)$ and by the usual properties of Poisson point processes, a.s. for all $t\in [0,T]$ there exists at most one $p\in \ig 1,N\id$ such that $m^p_t \ne m^p_{t^-}$, so that accoring to Lemma \ref{lem:levyprokoexpicite}-(i), a.s. for all $t\in [0,T]$, $d_{LP}( \mu^{\gM,N,M}_t(\rho^N), \mu^{\gM,N,M}_{t^-}(\rho^N))\le 1/N$, which implies the result.

\vip

{\it Step 2.3} We prove here that for $\tilde \PP$-a.e $\omega \in \tilde \Omega$, $S = (\tau^1_A,\tau^2_A,m^M_{(\tau^1_A)^-})$ is a.s. continuous at $(z,u)$ for $\mu^M(\omega)\otimes \lambda$-a.e. $(z,u)\in \hat \cZ_M$.

\vip

According to Step 2.2 and by definition of $\mu^M$, there exists a borelian set $\tilde\Omega_0\subset \tilde \Omega$ such that $\tilde \PP (\tilde \Omega_0) = 1$ and for all $\omega \in \tilde \Omega_0$, $(\mu^{\gM,M}_t(\omega))_{t\in [0,T]}$ is continuous and $\mu^{\mM_M,M}(\omega)$ is the law of a Poisson point process with intensity $\dd s \otimes \sum_{i\in \cU_M}\delta_i\otimes \sum_{k= 0}^K\delta_k\otimes \dd r$. We fix $\omega \in \tilde \Omega_0$.

\vip

\vip

According to steps 2.1, by definition of $\omega$ and the Fubini's theorem,
\begin{align*}
\mu^M(\omega) \otimes \lambda &\Big(\Big\{ (z,u) \in \cZ\times [0,1] : S \mbox{ discontinuous at } (z,u) \Big\}\Big) \\
\le& \mu^M(\omega)\otimes \lambda \Big(\Big\{ (z,u) \in \hat\cZ_M : u \in \cA_z\Big\}\Big)\\
&+\mu^M(\omega)\otimes \lambda \Big( \Big\{ (z,u)\in \hat\cZ_M : \nu (\cD_\psi)>0 \Big\}\Big) \\
=&\int_{\cZ_M} \int_0^1 \indiq_{u \in \cA_z}\dd u \mu^M(\omega) (\dd z)\\
=& 0,
\end{align*}
where we used that under $\mu^{\mM_M,M}(\omega)$ is the law of a Poisson point process with intensity $\dd s \otimes\sum_{i\in \cU_M}\delta_i\otimes \sum_{k=0}^M \delta_k\otimes \dd r$ and that $\cA_z$ is countable according to Step 2.1.

\vip

{\it Step 2.4} We show that for all $t_1> t_0 \in [0,T]$, all $\Psi$ bounded and $\cG_{t_0}$-measurable, the application
$$
\tilde \Phi_{\tilde K} : \Theta \in \cP(\cZ_M) \mapsto \E_{\Theta\otimes \lambda} \Big[ \Psi \Big( \int_{t_0}^{t_1} \indiq_{s\le \tau^1_A}C^{\Theta,A,\tilde K}_s \dd s\Big)\Big],
$$
is continuous at $\mu^M(\omega)$ for $\tilde \PP$-a.e. $\omega \in \tilde \Omega$. \bla

\vip

Fix $\omega \in \tilde \Omega_0$. Let $(\Theta_n)_{n\ge 0}$ a sequence of elements of $\cP(\cZ_M)$ such that $\Theta_n$ converges to $\mu^M(\omega)$ as $n\to \infty$. In particular, according to the Skorokhod representation theorem, there exists a probability space $(\Omega^*,\cF^* , \PP^*)$ on which are defined a sequence $((Z_n,U_n))_{n\ge0}$ of $\hat\cZ_M$-valued random variables with law $\Theta_n\otimes \lambda$ and a $\hat\cZ_M$-valued random variable $(Z,U)$ with law $\mu^M(\omega)\otimes \lambda$ such that $(Z_n,U_n)\to (Z,U)$ $\PP^*$-a.s. as $n\to \infty$.

\vip

Observe that  if $\tilde \Theta_n  \to \mu^M(\omega)$ as $n\to \infty$ then the family $\{\tilde \Theta_n, n\ge 0\}\cup \{ \mu^M(\omega)\}$ is tight so is the family $\{\tilde \Theta_n^\gM, n\ge 0\}\cup \{ \mu^{\gM,M}(\omega)\}$. From this and Step 2.2 we deduce that the application
$$
(z,\Theta,u)\in \cZ_M \times \cP(\cZ_M)\times [0,1]\mapsto \int_{t_0\wedge \tau^1_A}^{t_1\wedge \tau^1_A}C^{\Theta,A,\tilde K}_s(z)\dd s
$$
is continuous at $(z,\mu^M(\omega),u)$ for $\mu^M(\omega)\otimes \lambda$-a.e. $(z,u)\in \hat\cZ_M$, where we used also Lemma \ref{lemma:contpoisson}, Step 2.3, hypothesis (A2), the fact that and the dominated convergence theorem.

\vip

The later implies that since we have $(Z_n,\Theta_n,U_n) \to (Z,\mu^M(\omega),U)$ $\PP^*$-a.s as $n\to \infty$ , we get
$$
\int_{t_0\wedge \tau^1_A}^{t_1\wedge \tau^1_A}C^{\Theta_n,A,\tilde K}_s(Z_n)\dd s \to \int_{t_0\wedge \tau^1_A}^{t_1\wedge \tau^1_A}C^{\mu^M(\omega),A,\tilde K}_s(Z)\dd s \quad \PP^*\mbox{-a.s. as } n\to \infty.
$$
The dominated convergence allows us to conclude.

\vip

{\it Step 2.5} To conclude Step 2 by showing that $\Phi_{\tilde K}$ is a.s. continuous at $\mu^M$, using the same reasoning as in Step 2.4, it is sufficient to show that for all $\omega \in\tilde\Omega_0$ (see Step 2.2), for all $t_0\in [0,T]$,
\begin{align*}
\cJ : (z,u) \in \cZ_M\times[0,1] \mapsto 
&\int_0^T\sum_{i\in \cU_M}\sum_{k=0}^K G_s(i,k,y^i_k,z)\# \rho_s(\dd y^i_k)\dd s,
\end{align*}
is continuous at $(z,u)$ for $\mu^M(\omega)\otimes \lambda$-a.e. $(z,u)\in \hat\cZ_M$ where for all $i\in \cU_M$, all $k \in \ig 0,K\id$, $s\in [0,T]$, all $y\in \rr_+$,
$$
G_s(i,k,y,z) = \indiq_{s\le t_0}\Big(\int_0^y J^{1,A,K}_s(i,k,r,z)\dd r + \int_y^\infty J^{2,A,K}_s (i,k,r,z)\dd r\Big).
$$

\vip

Take $t_0\in [0,T]$, $z = (m,\rho,w,\nu)\in \cZ_M$ and $u\in [0,1]$ such that
\begin{itemize}
    \item $u \notin \cA_z$ (see Step 2.1),
    \item for all $t\in [0,T]$, $\nu ( \{t\}\times \cD_M) \le 1$,
    \item $\nu ([0,T]\times \cD_M) = 0$
    \item$\nu ( [0,T]\times \cD_M) < \infty$
\end{itemize}
and a sequence $(z^n,u^n)_{n\ge 0}$ of elements of $\cZ_M\times [0,1]$ with $z^n = (m^n, \rho^n,w^n,\nu^n)$ such that $(z^n,u^n)\to (z,u)$ as $n\to \infty$. We show that $\cJ (z^n,u^n) \to \cJ (z,u)$ as $n\to \infty$. This will conclude since for all $\omega \in \tilde \Omega_0$, $(\mu^M(\omega)(t))_{t\in [0,T]}$ is continuous by definition of $\omega$ and the other conditions holds for $\mu^M(\omega)\otimes \lambda$-a.e. $(z,u)\in \hat\cZ_M$ thanks to classical properties of Poisson point processes and Step 2.1.

\vip

According to Lemma \ref{lem:contrho}, it is sufficient to show that for all $i\in \cU_M$, all $k\in \ig 0,M\id$,
\begin{align}\label{cond:cont}
(x,y,s)\in E^M_1\times E^M_2\times [0,T] \mapsto G_s(i,k,y,z) \quad \mbox{is continuous
}\\
\exists C\in \rr_+^* : \forall y\in \rr_+, \forall s\in [0,T], \quad |G_s(i,k,y,z)| \le C(1+y)\notag
\end{align}
and 
\begin{gather}\label{cond:petit}
 \exists C\in \rr_+^*, (I_n)_{n\ge 0} \mbox{ a non increasing sequence of set}, \mbox{ and a sequence } (C^n_{i,k})_{n\ge 0}:\\
 \lim_{n\to \infty}\lambda(I_n)= \lim_{n\to\infty} C^n_{i,k} = 0 \mbox{ and }\forall y\in \rr_+,\forall s\in [0,T],\notag\\
|G_s(i,k,y,z^n) - G_s(i,k,y,z)| \le (1+y)(C^n_{i,k} +  C\indiq_{s\in I_n}).\notag
\end{gather}
We conclude the proof by showing \eqref{cond:cont} and \eqref{cond:petit} in several steps. 

\vip

{\it Step 2.4.1} We show \eqref{cond:cont}.

\vip

The inequality is clear since $J^{1,A,\tilde K}_\cdot (i,k,\cdot,z)$ and $J^{2,A,\tilde K}_\cdot (i,k,\cdot,z)$ are bounded respectively by $2\|F\|_{\infty,K_A}$ and $\|\partial_2 F\|_{\infty,K_A}\psi(i,k,r)$ (where we recall \eqref{eq:j2asadifference}), with the later integrable in $r$ by definition of $\psi$.

\vip

Then, the number of jumps related to the indicator functions in their expression is bounded by an explicit deterministic constant for each and the processes $(m^M_t)_{t\in [0,T]}$ and $(P^K_t)_{t\in [0,T]}$ jump a finite number of time and so that there exists a finite set $\cD \subset [0,T]$ such that for all $i\in \cU_M$, all $k\in \ig 0,K\id$, $J^{1,A,\tilde K}_\cdot(i,k,r,z)$ and $J^{2,A,\tilde K}_\cdot (i,k,r,z)$ are continuous at every $s\notin \cD$ for every $r\in \rr_+$. Fix $i\in \cU_M$, $k\in \ig 0,K\id$, $s\notin \cD$, $y\ge 0$ and two sequences $(s_n)_{n\ge 0}$ and $(y_n)_{n\ge 0}$ such that $s_n\to s $ as $n\to \infty$ and $y_n\to y$ as $n\to \infty$. We show that $G_{s_n}(i,k,y_n,z) \to G_s(i,k,y,z)$ as $n\to \infty$ and this will end this step.

\vip

We recall that $J^{1,A,\tilde K}$ is bounded by $2\|F\|_{\infty,K_A}$ and $J^{2,A,\tilde K}$ is bounded by $\|\partial_2 F\|_{\infty,K_A} \psi(i,k,r)$ which is integrable with respect to $r$. We deduce that
\begin{align*}
|G_{s_n}(i,k,y_n,z) - 
G_s(i,k,y,z)| \le& \int_0^{y} |J^{1,A,\tilde K}_{s_n} (i,k,r,z) - J^{1,A,\tilde K}_s (i,k,r,z)|\dd r \\
&+ \Big|\int_y^{y_n}J^{1,A,\tilde K}_s (i,k,r,z)\dd r\Big| \\
&+ \int_{y}^\infty |J^{2,A,\tilde K}_{s_n} (i,k,r,z) - J^{2,A,\tilde K}_s (i,k,r,z)|\dd r\\
&+ \Big| \int_y^{y_n}J^{2,A,\tilde K}_s (i,k,r,z)\dd r \Big|,
\end{align*}
and all of the terms of the RHS converges to $0$ as $n\to \infty$ because for example of the dominated convergence theorem.

\vip

{\it Step 2.4.2} We define a candidate to $(I_n)_{n\ge 0}$ for \eqref{cond:petit}.

\vip

According to Proposition \ref{prop:ferme} and Step 2.1, we can define $(I^1_n)_{n\ge 0}$ a non increasing sequence of finite union of closed intervals such that $\lambda (I^1_n)\to 0$ as $n\to \infty$ and for all $n\ge 0$,
\begin{gather*}
\cup_{k\ge n}\{ t\in [0,T] : \cN_t(m^k) \ne \cN_t(m) \}\cup |\tau^1_A(z^n,u^n), \tau^1_A(z,u)| \subset I^1_n.
\end{gather*}

\vip

Moreover, $\nu$ is finite on $[0,T]\times \cU_M\times \ig 0,K\id\times [0,\tilde K]$ so that we can write 
$$
\nu|_{[0,T]\times \cU_M\times \ig 0,K\id\times [0,\tilde K]} = \sum_{p=1}^P \delta_{s_p,i_p,k_p,r_p},
$$
where $P$ is a finite integer and for all $p\in \ig 1,P\id$, $(i_p,k_p,s_p,r_p)\in \cZ_M$ and $r_p\notin \nn$. Moreover, we can suppose $s_1<s_2<\dots <s_P$, since for all $t\in [0,T]$, $\nu (\{t\}\times \cD_M) \le 1$. If $n\ge0$ is large enough, since $\nu^n\to \nu$ as $n\to\infty$ and for all for all $p\in \ig 1,P\id$, $r_p\ne K\in \nn$, we can also write
$$
\nu^n|_{[0,T]\times\cU_M\times \ig 0,K\id\times [0,\tilde K]} = \sum_{p=1}^P \delta_{s^n_p,i_p,k_p,r^n_p},
$$
with also $s_1^n< s_2^n<\dots<s^n_P$ and 
$$
\mbox{ for all } i\in \ig 1,P\id,\quad s_i^n \to s_i \quad \mbox{ and } \quad r^n_i \to r_i \quad \mbox{ as } n\to \infty.
$$
We have
\begin{gather*}
\Big\{ t\in [0,T] : |P^{\tilde K}_t(z) - P^{\tilde K}_t(z^n)|> \sum_{p =0}^P |\psi(i_p,k_p,r_p) - \psi(i_p,k_p,r^n_p) | \Big\}\subset \cup_{p=1}^P |s_i, s^n_i|.
\end{gather*}
Indeed, if $t \notin \cup_{p=1}^P |s_i, s^n_i| $, then 
$$
I_t := \{ p\in \ig 1,P\id : s_p \le t\} = \{ p\in \ig 1,P\id : s^n_p \le t\}, 
$$
so that using the triangular inequality,
\begin{align*}
|P^{\tilde K}_t(z) - P^{\tilde K}_t(z^n)| &= \Big| \sum_{p\in I_t} \psi (i_p,k_p,r_p) - \psi (i_p,k_p,r^n_p) \Big|\\
&\le \sum_{p\in I_t} \Big|\psi (i_p,k_p,r_p) - \psi (i_p,k_p,r^n_p) \Big|\\
&\le \sum_{p=1}^P \Big|\psi (i_p,k_p,r_p) - \psi (i_p,k_p,r^n_p) \Big|.
\end{align*}
From the above and Step 2.1, we can define $(I^2_n)_{n\ge 0}$ a sequence of non increasing closed intervals such that $\lambda (I^2_n)\to 0$ as $n\to \infty$ and for all $n\ge 0$,
\begin{gather*}
\cup_{k\ge n}\Big\{ t\in [0,T] : |P^{\tilde K}_t(z) - P^{\tilde K}_t(z^n)|> \sum_{p =0}^P |\psi(i_p,k_p,r_p) - \psi(i_p,k_p,r^n_p) | \Big\} \cup |\tau^2_A(z^n,u^n), \tau^2_A(z,u)|
\end{gather*}
is included in $I^2_n$. We claim that setting for all $n\ge 0$, $I_n := I^1_n\cup I^2_n$, we have for all $n\ge 0$ for all $i\in \cU_M$, all $k\in \ig 0,K\id$, all $y\ge 0$, all $s\in [0,T]$,
$$
|G_s(i,k,y,z^n) - G_s(i,k,y,z)|\indiq_{s\in I_n} \le  (2\|F\|_{\infty,K_A}y + \| \partial_2 F\|_{\infty,K_A})\indiq_{s\in I_n}.
$$
Indeed, for all $i\in \cU_M$, all $k\in \ig 0,K\id$, all $r\ge 0$ and all $z'\in \cZ_M$,
$$
|J^{1,A,\tilde K}_s(i,k,r,z')| \le 2\| F\|_{\infty, K_A}\quad  \mbox{ and } \quad |J^{2,A,\tilde K}_s(i,k,r,z')|\le \|\partial _2 F\|_{\infty,K_A} \psi(i,k,r)
$$
where we have used \eqref{eq:j2asadifference} in the second inequality. Recalling the definition of $G$ and \eqref{eq:massepsi}, we get the result.

\vip

{\it Step 2.4.3} We end the proof of \eqref{cond:petit} (and so of the Step) by showing that there exists a sequence $(C^{n}_{i,k})_{n\ge 0}$ of positive constants such that for all $i\in \cU_M$, all $k\in \ig 0,K\id$, $C^n_{i,k}\to 0$ as $n\to \infty$ and for all $y\ge0$ and all $s\in [0,T]$,
$$
|G_s(i,k,y,z^n) - G_s(i,k,y,z)|\indiq_{s\notin I_n} \le C^{n}_{i,k}\indiq_{s\notin I_n}.
$$  
First, according to \eqref{eq:j2asadifference} and performing in the first integral the change of variable $v' = v + P^{\tilde K}_{s^-}(z) - P^{\tilde K}_{s^-}(z^n)$ we get that for all $s\in [0,\tau^2_A(z,u)]\cap (I_n)^c$, $|J^{2,A,\tilde K}_s(i,k,r,z) - J^{2,A,\tilde K}_s(i,k,r,z^n)|$ is less than
\begin{align*}
   \Big| \int_{P^{\tilde K}_{s^-}(z)}^{P^{\tilde K}_{s^-}(z) + \psi (i,k,r)}  &(\partial_2 F ((\langle \varphi,(m^n)^M_{(s\wedge\tau^1_A(z^n,u^n))^-}\rangle,v +P^{\tilde K}_{s^-}(z^n)- P^{\tilde K} b_{s^-}(z),w^n_{s\wedge\tau^1_A(z^n,u^n)})\notag\\
   &- \partial_2 F(\langle \varphi,m^M_{(s\wedge \tau^1_A(z,u))^-}\rangle,v,w_{s\wedge\tau^1_A(z,u)})) \dd v\Big|.
\end{align*}
From the last inequality we deduce, writting $\| F\|_{Lip,K_A}$ and $\|\partial_2 F\|_{Lip,K_A}$ for respectively the Lipschitz constants of $F$ and $\partial_2F$ on $K_A$, we deduce that for all $n\ge 0$, all $s\notin I_n$
\begin{align}\label{eq:grosseinegalit}
    |G_s(i,k,y,z^n) - G_s(i,k,y,z)| &\le \Big(\|F\|_{\infty,K_A} y + \|\partial_2 F\|_{\infty,K_A} \int_0^\infty\psi(i,k,r) \Big)C^n_{i,k},  
\end{align}
where we have set for all $n\ge0$, 
\begin{align*}
    C^n_{i,k} =& \sup_{s\notin I_n}  \| x^i_{s\wedge \tau^1_A(z^n,u^n)} - (x^n)^i_{s\wedge \tau^1_A(z,u)}\| +  \|(w^n)^i_{\cdot\wedge\tau^1_A(z^n,u^n)} - w^i_{\cdot\wedge \tau^1_A(z,u)}\|\\
    &+\sup_{s\notin I_n}|P^{K}_{(s\wedge\tau^2_A(z^n,u^n))^-}(z^n) -P^{K}_{(s\wedge\tau^2_A(z,u))^-}(z)|.
\end{align*}
Thus it only remains to show that $C^n_{i,k}\to 0$ as $n\to \infty$.

\vip

According to Proposition \ref{prop:ferme}, Lemma \ref{lem:levyprokoexpicite}, by definition of $(I_n)_{n\ge 0}$ and since $(m^n)^M_{(\tau^1_A(z^n,u^n))^-} \to m^M_{(\tau^1_A(z,u))^-}$ thanks to Step 2.1, we get that
\begin{align}\label{eq:trajectoirecontinue}
   \sup_{s\notin I_n} \max_{i\in \cU_M} \| z^i_{s\wedge \tau^1_A(z^n,u^n)} - (z^n)^i_{s\wedge \tau^1_A(z,u)}\|\to 0 \quad \mbox{ as } n\to \infty. 
\end{align}
where for all $s\in [0,T]$, 
$$
m^M_s = \sum_{i\in \cN_s(m^M)} \delta_{(i,z^i_s)} \quad \mbox{ and for all } n\ge 0, \quad (m^n)^M_s = \sum_{i\in \cN_s((m^n)^M)} \delta_{(i,(z^n)^i_s)}.
$$
Moreover, again by definition of $(I_n)_{n\ge 0}$ and thanks to Lemma \ref{lemma:contpoisson}-(iii) we have for all $n\ge 0$,
\begin{align*}
\sup_{s\notin I_n}|P^{\tilde K}_{(s\wedge\tau^2_A(z^n, u^n)^-}(z^n) -P^{\tilde K}_{(s\wedge\tau^2_A(z, u)^-}(z)|\le& \sum_{p=1}^P|\psi (i_p,k_p,r_p) - \psi(i_p,k_p,r^n_p) \\
&+ |P^{\tilde K}_{(\tau^2_A(z^n, u^n)^-}(z^n) -P^{\tilde K}_{(\tau^2_A(z, u)^-}(z)|.
\end{align*}
Since for all $p\in \ig 1,P\id$, $(i_p,k_p,r_p)\notin \cD_\psi$ (see Step 2.5.1), we get that
\begin{align}\label{eq:ptaumaj}
    \sup_{s\notin I_n}|P^{\tilde K}_{(s\wedge\tau^2_A(z^n, u^n)^-}(z^n) -P^{\tilde K}_{(s\wedge\tau^2_A(z, u)^-}(z)| \to 0 \quad \mbox{ as } n\to \infty.
\end{align}
One last ingredient is that according to Step 2.1 which implies that $\tau^1_A(z^n,u^n)\to \tau^1_A(z,u)$ as $n\to \infty$ and due to the fact that $\|(w^n)^i-w^i\|_\infty \to 0$ as $n\to \infty$, we get
\begin{align}\label{eq:cvdew}
    \|(w^n)^i_{\cdot\wedge\tau^1_A(z^n,u^n)} - w^i_{\cdot\wedge \tau^1_A(z,u)}\| \to 0 \quad \mbox{ as } n\to \infty.
\end{align}
Combining \eqref{eq:grosseinegalit} with \eqref{eq:trajectoirecontinue}, \eqref{eq:ptaumaj} and \eqref{eq:cvdew} gives the result. 

\vip 

{\it Step 3} We now prove that $\tilde\E[(\Phi_{\tilde K}(\mu^{N,M})^2] \to 0$ as $N\to \infty$, which will conclude the proof together with steps 1 and 2. 

\vip

By definition of $\mu^{N,M}$ and by the Fubini's theorem, we get for $\tilde \PP$-a.e. $\omega \in \tilde\Omega$, 
\begin{align*}
\Phi_{\tilde K}(\mu^{N,M}(\omega)) = \frac1N \sum_{p=1}^N \int_0^1 \Psi(Z^{p,N}(\omega),u)M^N_p(u,\omega)\dd u,
\end{align*}
where $Z^{p,N}(\omega) = (m^{p,N}(\omega), \rho^{p,N}(\omega), W^p(\omega), \overline N ^p (\omega))$ and for all $p\in \ig 1,N\id$, all $u\in [0,1]$,
$$
M^N_p(u,\omega) := M^{\mu^{N,M}(\omega),A,\tilde K}_{t_1}(Z^{p,N}(\omega),u) - M^{\mu^{N,M}(\omega),A,\tilde K}_{t_0}(Z^{p,N}(\omega),u).
$$
It is classical recalling the definition of $(M^{\mu^{N,M}(\omega),A,\tilde K}_t)_{t\in [0,T]}$ and using the It\^o's formula, to prove that for all $u\in [0,1]$, $(M_p^N(u,\cdot,\omega))_{i\in \ig 1,N\id}$ is a family of independent increments of martingales such that
\begin{align}\label{bbb}
\sup_{p\in \ig 1,N\id, u\in [0,1]} \tilde\E [(M_p^N(u,\cdot))^2] \le C_{A,\tilde K},
\end{align}
with $C_{A,\tilde K}$ a positive finite constant only depending on $A$ and $K$.
This implies, using the Jensen's inequality and the Fubini's theorem, that for all $u\in [0,1]$,
\begin{align*}
\tilde \E[ \Phi_{\tilde K}(\mu^{N,M})^2]\le & \int_0^1 \tilde \E\Big[\frac 1N\sum_{p=1}^N \Psi(Z^{p,N},u)M_p^N(u,\cdot) \Big]^2 \dd u \\
=& \frac{1}{N^2}\sum_{p=1}^N \int_0^1 \E \Big[( \Psi(Z^{p,N},u)M_p^N(u,\cdot))^2 \Big] \dd u\\
\le & \|\Psi\|^2_\infty\frac{C_{A,\tilde K}}{N}.
\end{align*}
This concludes the step. 
\end{proof}

We now give the following and we recall Definition \ref{def:locCMVBD}.
\begin{defi}\label{def:extensiontheta}
Let $\Theta\in \cP_\infty^*$ and $M\ge 1$. There exists a probability space $(\Omega,\cF,\PP)$ on which is defined $(m,\rho,W,\overline N)$ such that $\cL(m,\rho,W,\overline N) = \Theta$ (see the beginning of the Section \ref{sec:strategy}). We write $\Theta^M$ (belonging to $\cP(\cZ_M)$) for a law of $M$-localized $\mathrm{MCVBD}^*$ (if it exists)  such that $\Theta^M= \cL_\PP(m^M,\rho^M,W_M,\overline N_M)$,
see Remark \ref{rk:rhocoupe} for the definition of $\rho^M$
and the beginning of Section \ref{sec:strategy}. According to hypothesis (A4), it is necessary unique.
\end{defi}
\begin{rk}\label{rk:thetalocalaugmenté}
If $M\ge 1$ and  $\Theta \in \cP_\infty^*$,and if one can built on some probability space a tupple $(m_M,\rho,W,\overline N)$ such that $(m_M,\rho^M,W_M,\overline N_M)$ has the law of $\Theta^M$ and $(\mu,\rho,W,\overline N)$ has the law of $\Theta$, then the law of $(m_M,\rho,W,\overline N)$ is necessary unique according to (A4) and we denote it $\overline {\Theta}^M$.
\end{rk}
The existence of such laws is not clear and the end of this Section is devoted to prove it and to show its connection with $\mathrm{CMVBD}^*$:
\begin{prop}\label{prop:Mtoinfty}
    Let $\Theta \in \cP_\infty^*$. For all $M\ge 1$, $\Theta^M$ and $\overline{\Theta}^M$ exists and  $\overline{\Theta}^M\to \Theta$ as $M\to \infty$.
\end{prop}
\begin{proof}
Fix $\Theta \in \cP_\infty^*$ and $M\in \nn$. Let $(m,\rho,W,\overline N)$ be a process canonical process on $\cZ$ under $\Theta$. Then $(\cZ,\cB(\cZ),\Theta, \tilde \cG^{\Theta}_{t^+},m,\rho,W,\overline N)$ is a $\mathrm{CMVBD}^*$ with parameters $\nu$, $\sigma$, $b$, $\gamma$. 

\vip

Define a probability space $(\Omega^\infty, \cF^\infty,\PP^\infty)$ together with a filtration $(\cF^\infty_t)_{t\in [0,T]}$ as the countably infinite product of respectively $(\cZ, \cB(\cZ),\Theta)$ and $(\cG^{\Theta}_{t^+})_{t\in [0,T]}$. For all $\omega =(\omega_1,\omega_2,\dots) \in \Omega^\infty$, we write for all $p\ge 1$,
$$
W^{p,\infty}(\omega,\cdot) = W(\omega^p,\cdot), \quad, \overline{N}^{p,\infty}(\omega,\cdot) = \overline{N}(\omega^p,\cdot) \quad \mbox{ and } \quad \rho^{p,\infty}(\omega,\cdot) = \rho(\omega^p,\cdot).
$$
By construction, the familiy $\{ (\rho^{p,\infty},W^{p,\infty},\overline{N}^{p,\infty}), p\ge 1\}$ is a family of i.i.d random variable with law equal to the one of $(\rho, W,\overline{N})$. 

\vip

For $N\ge 1$, let $(m^{p,N})_{p\in \ig 1,N\id}$ be such that 
$$
\gM^{N} := \frac{1}{N} \sum_{p=1}^N\delta_{(m^{p,N},\rho^{p,\infty},W^{p,\infty},\overline{N}^{p,\infty})}, 
$$
is a $N$-$\mathrm{CIBD}(\nu^N,\sigma,b,\gamma)$. The existence of such a family is guaranteed by hypothesis (A4).

\vip

Since $(\rho^{p,\infty},W^{p,\infty},N^{p,\infty})_{p\ge 1}$ is a family of i.i.d random variable, the second, third and fourth components of $(\mu^{N})_{N\ge 1}$ are tight. The tightness of the first component is a consequence of (A6). Thus, $(\mu^{N})_{N\ge 1}$ is a tight family of $\cP(\cZ)$-valued random variable. We set for all $M\in \nn$, $(\mu^{N,M})_{N\ge 1} := ((\gM^N)^M)_{N\ge 1}$ and $(\overline \mu^{N,M})_{N\ge 0}$ be as $(\mu^{N,M})_{N\ge 1}$ with for all $p\ge 1$, the tupple $((\rho^{p,\infty})^M,(W^{p,\infty})_M, (N^{p,\infty})_M)$ replaced by $(\rho^{p,\infty},W^{p,\infty}, N^{p,\infty})$. The sequences $(\mu^{N,M})_{N\ge 1}$ and $(\overline\mu^{N,M})_{N\ge 1}$ are also tight for the same reasons. 

\vip

Let $( \mu,\mu^M,\overline \mu^M)$ be a limit points of $(\mu^{N}, \mu^{N,M},\overline \mu^{N,M})_{N\ge 1}$ defined on some probability space $(\tilde \Omega, \tilde \cF, \tilde \PP)$. Even if it means to relabel $(\mu^{N}, \mu^{N,M},\overline \mu^{N,M})_{N\ge 1}$, we can suppose that $( \mu^{N},\mu^{N,M},\overline \mu^{N,M})$ converges a.s. to $( \mu, \mu^M,\overline \mu^M)$ as $N\to\infty$. By Lemma \ref{lem:controlledPOC}, $ \mu(\omega)$ is an extended $\mathrm{CMVBD}^*(\nu,\sigma,b,\gamma)$, $\mu^M(\omega) = (\mu(\omega))^M$ and $\overline \mu^M(\omega) = \overline{ \mu(\omega)}^M$ for $\tilde \PP$-almost all $\omega \in \tilde \Omega$  (see Definition \ref{def:extensiontheta}). Moreover, since $(\rho^{p,\infty},W^{p,\infty},\overline{N}^{p,\infty})_{p\ge 1}$ is a family of i.i.d random variable with common distribution under $\PP_\infty$, the same as $(\rho, W,\overline{N})$ under $\Theta$, Varadarajan's theorem \cite[Theorem 11.4.1 page 399] {d} implies that for $\tilde \PP$-almost all $\omega \in \tilde \Omega$, 
\begin{gather*}
 \mu(\omega)^{\cR_1\times \wW\times \mM} = \Theta \circ (\rho,W,\overline{N})^{-1}, \\
\mu^M(\omega)^{\cR^M_1\times \wW_M\times \mM_M} = \Theta \circ (\rho^M,W_M,\overline{N_M})^{-1},\\
\overline\mu^M(\omega)^{\cR_1\times \wW\times \mM} = \Theta \circ (\rho,W,\overline{N})^{-1}.
\end{gather*}
In particular, according to Remark \ref{rk:extendedtosimple}, this gives that $\mu(\omega)$ is a $\mathrm{CMVBD}^*(\nu,\sigma,b,\gamma)$ for $\tilde \PP$-a.e $\omega \in \tilde \Omega$.

\vip

By assumption (A4),it holds that 
$$
 \mu(\omega) = \Theta, \quad \mu^M(\omega) = \Theta^M \quad \mbox{ and } \quad \overline \mu^M(\omega) = \overline \Theta^M.
$$
Moreover, for all $N\ge 1$, according to Lemma \ref{lem:levyprokoexpicite}-(i),
$$
d_{LP}(\mu^N,  \overline\mu^{N,M}) \le \frac{1}{N}\sum_{p=1}^N \indiq_{\tau_M(m^{p,N},\mu^N)\le T} \le \frac{1}{N}\sum_{p=1}^N \phi_M(m^{p,N},\mu^N),
$$
see \eqref{eq:tauM} for the definition of $\tau_M$.
where for all $m \in \gM$, all $\Theta \in \cP(\cZ)$,
\begin{align*}
\Phi_M(m,\Theta) =& \indiq_{\tau^2_{M-1}\le T} + \chi_M \Big(\Big( 1+\sup_{t\in [0,T]}\sup_{i\in \cN_t} \|z^i_t\| \Big)^{-1}\Big),
\end{align*}
with $m = \Big( \sum_{i\in \cN_t(m)} \delta_{(i,z^i_t)}\Big)_{t\in [0,T]}$ and $\chi_M: \rr_+ \to [0,1]$ is a smooth fonction such that for all $u\in [0,1/M]$, $\chi(u) = 1$ and for all $u\ge 2/M$, $\chi (u) = 1$. 

\vip

We set for all $\Xi \in \cP(\gM)$, $\tilde F_M(\Xi) = \int \Phi_M(m,\Xi) \Xi(\dd m)$. We claim that $\tilde F_M$ is bounded and continuous at every $\Xi\in\cP(\gM)$ such that $(\Xi(t))_{t\in [0,T]}$ is continuous. For this to show, according to the Skorokhod's representation theorem, it is sufficient to prove that $\Phi_M$ is continuous at every $(m, \Xi) \in \gM \times \cP(\gM)$ such that $(\Xi(t))_{t\in [0,T]}$ is continuous, but this is clear according to Proposition \ref{prop:ferme} and due to the fact that $f \in \cD([0,T],\rr) \mapsto \sup_{t\in [0,T]} |f(t)|$ is $1$-Lipschitz. 

\vip

Then, passing to the limit $N\to \infty$, we get
$$
d_{LP}(\Theta,\overline \Theta^M) \le \tilde F_M(\Theta).
$$
Using the monotone convergence theorem and Lemma \ref{lem:nonextinct}-(i), $M\to \infty$ gives the desired result. 
\end{proof}

\section{Localized variational lower-bound}\label{sec:lowerbound}
In this section we fix $M\ge 1$. We will show the variational lower-bound for the restricted empirical measure for which the proof follows in broad terms the analogous part of the proof of \cite{bdf}, but with an additional layer of difficulty due to the Poissonian part.

\vip

In this section we want to show that there exists $\Theta \in \cP^*_\infty$ for all $F : \cP(\gM) \to \rr$ continuous 
\begin{align*}
\liminf_{N\to \infty} \E[\gC^*(\mu^{N,M}(\rho^N)) + F(\mu^{\gM,N,M}(\rho^N))] \ge \gC^*(\Theta^M)+ F(\Theta^{\gM,M}),
\end{align*}
see Definition \ref{def:extensiontheta}.

\vip

As explained in the beginning of Section \ref{sec:CPOC}, we restricted ourself in the case where for all $N\ge 1$, $\rho^N$ is an averaged relaxed control. There exists an increasing sequence $(N_k)_{k\ge 0}$ such that
$$
\liminf_{N\to \infty} \E[\gC^*(\mu^{N,M}(\rho^N)) + F(\mu^{\gM,N,M}(\rho^N))] = \lim_{k\to \infty} \E[\gC^*(\mu^{N_k,M}(\rho^{N_k})) + F(\mu^{\gM,N_k,M}(\rho^{N_k}))].
$$
Even if it means to reextract the sequence, according to Lemma \ref{lem:tightness} and Lemma \ref{lem:controlledPOC}, we get the existence of $\Theta^{e,M}$ a law of a $M$-localized extended $\mathrm{CMVBD}^*$ such that $\mu^{N_k,M}(\rho^{N_k}) \to \Theta^{e,M}$ as $k \to \infty.$ According to the Skhorokhod's representation theorem we can suppose that the convergence holds a.s. even if it means to change the filtered probability space for another one which we denote $(\Omega^1,\cF^1,(\cF^1_t)_{t\in [0,T]},\PP^1)$. We write $A^1$ an element of $\cF^1$ such that $\PP^1(A^1) = 1$ on which the convergence holds. For all $\omega^1 \in A^1$, using again the Skorokhod representation theorem, there exists a filtered probability space $(\Omega^2,\cF^2,(\cF^2_t)_{t\in [0,T]},\PP^2)$ on which for all $k\ge 0$ is defined $(m^{k},\rho^k,W^k,\overline N^k)$ with law $\mu^{M,N_k}(\omega^1)$ and a random variable $(m,\rho,W,\overline N)$ with law $\Theta^{e,M}$ such that $(m^k,\rho^k,W^k,\overline{N}^k)\to (m,\rho,W,\overline N)$. We denote $A_2$ the element of $\cF^2$ such that $\PP^2(A^2) = 1$ on which the convergence holds.

\vip

For all $\omega^1\in A^1$, all $\omega^2\in \Omega^2$, using a last time the Skorokhod representation theorem, there exists a filtered probability space $(\Omega^3,\cF^3,(\cF^3_t)_{t\in [0,T]},\PP^3)$ on which for all $k\ge 0$ is defined $(U^k,X^k,Y^k)$ with law $T^{-1}\rho^k(\omega^2)$, $(U,X,Y)$ with law $T^{-1}\rho(\omega^2)$ such that $(U^k,X^k,Y^k) \to (U,X,Y)$ a.s.

\vip

Since for all $\omega^1\in A^1$, $m^{k}(\omega_1) \to m(\omega_1)$, and $\mu^{N,N_k}(\rho^{N_k})(\omega^1) \to \Theta^{e,M}$ as $k\to \infty$, and that $(m_s(\omega_1))_{s\in [0,T]}$ and $(\Theta^{\gM,e,M}_s)_{s\in [0,T]}$ are c\`adl\`ag and for all $\omega^1\in A^1$, $U$ is distributed under $\PP^3$ as the uniform law on $[0,T]$ and independent of $\mu(\omega^1)$ (which is deterministic under $\PP^3$), then
$$
\mbox{ a.s.,}\quad \mu^{k}_{U^k}(\omega_1) \to \mu_{U}(\omega_1)\quad \mbox{ and } \quad \mu^{\gM,M,N_k}_{U^k}(\rho^{N_k}) \to \Theta^{\gM,e,M}_{U} \quad \mbox{ as } k \to \infty.
$$
This implies, using the Fatou Lemma and the continuity of $\gamma$ that
\begin{align*}
    \liminf_{k\to \infty} &\E_{\PP^1}\E_{\PP^2}\E_{\PP^3}\Big[ \sum_{i\in \cU} \frac12\|\sigma^{-1}((z^k)^i_{U^k},\mu^{\gM,N_k,M}_{U^k})(X^{i,k}-b((z^k)^i_{U^k},\mu^{\gM,N_k,M}_{U^k}(\rho^{N_k}))\|^2\Big]\\ &\ge\E_{\PP^1}\E_{\PP^2}\E_{\PP^3}\Big[ \sum_{i\in \cU} \frac12\|\sigma^{-1}(z^i_{U},\Theta^{\gM,e,M}_U)(X^{i}-b(z^i_{U},\Theta^{\gM,e,M}_U)\|^2\Big]
\end{align*}
and
\begin{align*}
\liminf_{k\to \infty} &\E_{\PP^1}\E_{\PP^2}\E_{\PP^3}\Big[ \sum_{i\in \cU} h(Y^{i,k}|\gamma((z^k)^i_{U^k},\mu^{\gM,N_k,M}_{U^k}(\rho^{N_k}))\Big]\\
&\ge \E_{\PP^1}\E_{\PP^2}\E_{\PP^3} \Big[ \sum_{i\in \cU} h(Y^{i}|\gamma(z^i_U,\Theta^{\gM,e,M}_U))\Big],
\end{align*}
where we write for all $s\in [0,T]$, $m^k_s = \sum_{i\in \cN_s(m^k)} \delta_{(i,(z^k)^i_s)}$ and $m_s = \sum_{i\in \cN_s(m)} \delta_{(i,z^i_s)}$. This implies
\begin{align*}
    \liminf_{k\to \infty} \E[\gC_M^*(\mu^{N_k,M}(\rho^{N_k}))] \ge \gC_M^*(\Theta^{e,M}),
\end{align*}
where we extend the meaning of $\gC_M^*$ to elements of $\cP(\cZ^e)$ by an obvious manner. Gathering this with the continuity of $F$, we conclude that
\begin{align*}
\liminf_{N\to \infty} \E[\gC_M^*(\mu^{N,M}(\rho^N) + F(\mu^{\gM,N,M}(\rho^N))] \ge \gC_M^*(\Theta^{e,M}) + F(\Theta^{\gM,e,M}). 
\end{align*}
 We now show that there exists $\Theta \in \cP_\infty^*$ such that $\Theta^{\gM\times \cR^M_1,M} = \Theta^{\gM\times \cR^M_1,e,M}$, which will conclude this Section by definition of $\gC_M^*$.

\vip

According to the proof of Proposition \ref{prop:Mtoinfty}, there exists $\Theta \in \cP_\infty^*$ such that $\Theta^{\cR^M_1\times \wW_M\times \mM_M,M} = \Theta^{\cR^M_1\times \wW_M\times \mM_M,e,M}$. By definition of $\Theta^M$ and $\Theta^{e,M}$, there exists a filtered probability space $(\Omega^1,\cF^1,(\cF^1_t)_{t\in [0,T]},\PP^1)$ on which is defined $(m_1,\rho_1,W_1,\overline N _1)$ and $\check{N}$ as in Definition \ref{def:eCMVBD} such that $(m_1,\rho_1,W_1,\overline N _1)$ has law $\Theta^{e,M}$ and a filtered probability space $(\Omega^2,\cF^2,(\cF^2_t)_{t\in [0,T]},\PP^2)$ on which is defined $(m_2,\rho_2,W_2,\overline N_2)$ such that $(m_2,\rho_2,W_2,\overline N_2)$ has law $\Theta^M$. According to \cite[Lemma 15.2 page 323]{kal}, we have
$$
\cL_{\PP^1} ( \rho^1,W^1,\tilde N^1 ) = \cL_{\PP^2} (\rho^2, W^2, \tilde N^2)
$$
where $\tilde N^1 = ((\tilde N^{1,i,k}_t)_{t\in [0,T]})_{i\in \cU_M,k\in \ig 0,K\id}$, $\tilde N^2 = ((\tilde N^{2,i,k}_t)_{t\in [0,T]})_{i\in \cU_M,k\in \ig 0,K\id}$ with for all $t\in [0,T]$, all $i\in \cU_M$, all $k\in \ig 0,K\id$,
\begin{gather*}
    \tilde N^{1,i,k}_t =\int_0^t\int_0^\infty\int_0^1 \indiq_{a\le F^{i,k}_{\rho(s)}(r)} \check N(\{i\},\{k\},\dd s, \dd r,\dd a),\\
    \tilde N^{2,i,k}_t =\int_0^t\int_0^\infty \indiq_{r\le q^i_k(s)} \overline N^2(\{i\},\{k\},\dd s, \dd r).
\end{gather*}
Indeed, for example the law of $\tilde N^1$ knowing $\rho^1$ is the law of an independent family of Poisson processes with intensities $\lambda : t\mapsto \int_0^t q^i_k(s) \dd s$. According to Hypothesis (A5), we get the result. 

\section{Localized variational upper-bound}\label{sec:upperbound}
Fix $M\in \nn^*$. This section is devoted to the proof of the localized variational upper-bound. The proof follows the same strategy as in \cite{bdf} except for Lemma \ref{lem:cvcoutv2}, which allows us to handle an additional difficulty arising from the use of demographic events.

\vip

Let $\Theta \in \cP_\infty^*$ with parameter $\nu_0$, $\sigma$, $b$ and $\gamma$. There exists a $M$-localized $\mathrm{CMVBD}^*$ 
$$
(\Omega,\cF,(\cF_t)_{t\in [0,T]},\PP, \beta,\mu^{M}(\beta))
$$
associated with $\Theta^M$. Writting $\beta = (u,q)$, we set for all $p\in \ig 1,N\id$, all $i\in \cU$, all $t\in [0,\tau^p_M]$, 
\begin{align*}
\tilde u^{p,i}(t) = \sigma^{-1}(X^{p,i}_t,\mu^{\gM,M}(\beta)(t)) ( u^{p,i}(t) - b(X^{p,i}_t,\mu^{\gM,M}(\beta)(t))) \quad \mbox{ and } \quad \tilde \beta = (\tilde u,q).
\end{align*}
As in the proof of Proposition \ref{prop:Mtoinfty}, it is clear that one can build on the same stochastic basis a sequence of $N$-$\mathrm{CIBD}^*$ controlled by $(\beta^{N,p})_{p\in \ig 1,N\id}$ such that the family $(\tilde \beta^p)_{p\ge 1}$ is i.i.d and for all $p\in \ig 1,N\id$, $\tilde\beta^p$ has the same law as $\tilde \beta$ where $\tilde \beta^{p} = (\tilde u^{p},q^p)$ with $\beta^{N,p} = (u^{N,p},q^p)$ and for all $i\in \cU$, all $t\in [0,\tau^p_M]$,
\begin{align*}
 u^{N,p,i}(t) = \sigma^{-1}(X^{p,i}_t,\mu^{\gM,N,M}_t(\beta))  \tilde u^{p,i}(t) + b(X^{p,i}_t,\mu^{\gM,N,M}_t(\beta)).
\end{align*}
Observe that in this scenario, the sequence $(u^{N,p})_{p\in \ig 1,N\id}$ strongly depends on $N$ which is why we make it explicit with a superscript. 

\vip

We deduce that this sequence converges to $\tilde \mu^M$ which is a.s. equal to $\Theta^M$. We will show that for all $F : \cP(\gM)\to\rr$ continuous,
\begin{align*}
\limsup_{N\to \infty} & \E\Big[\gC^* (\tilde\mu^{N,M}) + F(\tilde\mu^{\gM,N,M})\Big] \le \gC_M^*(\Theta^{M}) + F(\Theta^{\gM,M}).
\end{align*}

\vip

Moreover, we will consider that $\Theta$ (and thus $\Theta^M)$ only charges averaged relaxed control, since according to Remark \ref{rk:jensen}, the dynamic only depends on the averaged relaxed control with a lower cost.

\vip

We have 
\begin{align}
    \E_\infty [\gC(\tilde\mu^{N,M}) + &F(\tilde\mu^{\gM,N,M})] = \int_{\Omega^\infty} F(\mu^{\gM,N,M})\dd \PP^\infty+\int_{\Omega^\infty}\Big[ \frac1N \sum_{p=1}^N \frac{1}{2} \int_0^T \|\tilde u^p(s)\|^2_{E^M_1}\dd s  \notag \\
    &+ \int_{\gM\times \cR_1} \int_0^T\sum_{i\in \cU_M} h(q^i(s)|\gamma (z^i_s,\tilde\mu^{\gM,N,M}_s)  \dd s\Big]\tilde \mu^{\gM\times \cR_1, N,M}(\dd m,\dd \rho) \Big]\dd \PP^\infty.\label{eq:eee}
\end{align}
where we write $m^M = \Big( \sum_{i\in \cN_t(m^M)}\delta_{(i,z^i_t)}\Big)_{t\in [0,T]}$ for $m \in \gM$ and $\Theta \in \cP(\cZ_M)$ (see the beginning of Section \ref{subsec:martingales} for the definition of $m^M$).

\vip

In view of \eqref{eq:eee} and the above identification of the limit points, we see, after developping the Poissonian part of the expression of $h$ (see \eqref{eq:h}) that we can conclude using the following Lemma \ref{lem:cvcoutv2}, recalling the fact that the sequence $(\tilde\beta^p)_{p\in \ig 1,N\id}$ is i.i.d.

\begin{lemma}\label{lem:cvcoutv2}
  Let $(\Theta_n)_{n\ge 0}$ a sequence of $\cP(\cZ)$-valued random variables converging to some random variable $\Theta$ such that
  \begin{align}\label{eq:hypconstant}
  \sup_{n\ge 0} \E\Big[ \E_{\Theta_n} \Big[ \int_0^T \int_{E_1\times E_2} \|y\|_{E_2}\rho_s(\dd x,\dd y) \dd s\Big]\Big] \le \E\Big[\E_{\Theta} \Big[ \int_0^T \int_{E_1\times E_2} \|y\|_{E_2}\rho_s(\dd x,\dd y) \dd s\Big] \Big]< \infty.
  \end{align}
Setting
    \begin{gather*}
        I_n := \E[\E_{\Theta_n}[\cF(m,\rho,\Theta_n)] ]\quad \mbox{ and } \quad 
        I:= \E[\E_\Theta [\cF(m,\rho,\Theta )]],
    \end{gather*}
where for all $m \in \gM$, all $\rho \in \cR^M_1$ and all $\Theta\in \cP(\cZ_M)$, 
$$
\cF(m,\rho,\Theta) = \int_0^T \int_{E_1\times E_2}\sum_{i\in \cN_s(m)} \sum_{k= 0}^K\Big( -y^i_k \log( \gamma_k (z^i_{s},\Theta^\gM_s)) + \gamma_k (z^i_{s},\Theta^\gM_s) \Big) \rho_s(\dd x,\dd y)\dd s,
$$
we have that $I_n \to I$ as $n\to \infty$.
\end{lemma}
\begin{proof}
According to hypothesis (A2), there exists $c,C \in (0,\infty)$ such that for all $k\ge 0$, all $x\in \rr^d$, all $\Xi \in \cP(\gM)$, $c\le \gamma_k(x,\Xi)\le C$. We see that it is equivalent to show the same result with $\gamma^b_k := C\wedge\gamma_k\vee c$ instead of $\gamma_k$ for all $k\in \ig 0,K\id$. Thus we will write $\cF_b$ for $\cF$ where $(\gamma_k)_{k\in \ig 0,K\id}$ is replaced by $(\gamma^b_k)_{k\in \ig 0,K\id}$.

\vip

Fix $\varepsilon>0$. Thanks to the triangular inequality we have for all $B>0$ and all $n\ge 1$, $ |I_n-I|\le \Delta^1_{n,B} + \Delta^2_{n,B} + \Delta^3_B$ where
\begin{gather*}
    \Delta^1_{n,B} = \E \Big[\Big|\E_{\Theta_n}[\phi_B(\rho)\cF_b(m,\rho, \Theta_n) ] - \E_\Theta[\phi_B(\rho)\cF_b(m,\rho,\Theta) ]\Big|\Big],\\
\Delta^2_{n,B}=\E\Big[\E_{\Theta_n}\Big[|(1-\phi_B(\rho))\cF_b(m,\rho, \Theta_n) |\Big]\Big],\\
\Delta^3_B = \E\Big[ \E_{\Theta}\Big[(1-\phi_B(\rho))\cF_b(m,\rho, \Theta)| \Big] \Big],
\end{gather*}
with $\phi_B(\rho) = \chi_B(\int_0^T\int_{E_1\times E_2}\|y\|_{E_2}\rho_s(\dd x,\dd y)\dd s)$, $\chi_B : \rr \to \rr$ being a smooth function such that for all $x\in \rr$, $\indiq_{x\in [0,B]} \le \chi_B(x) \le \indiq_{x\in [0,2B]}$. The rest of the proof consists in proving that $\limsup_{n\to \infty}|I_n-I| \le 3\e$. To this end, we will deal with each term in separate steps.

\vip

{\it Step 1} We prove that  for all $B>0$, $\limsup_{n\to\infty} \Delta^1_{n,B} = 0$.

\vip

Let $A_0 \subset \Omega$ such that $\tilde \PP (A_0) = 1$ and for all $\omega \in A_0$, $\Theta_n(\omega) \to \Theta (\omega)$ as $N\to \infty$.

\vip

Fix $\omega \in A_0$. According to the Skorohod's representation theorem, there exists a probability space $(\Omega^*, \cF^*, \PP^*)$ on which is defined a sequence $(m^n, \rho^n)_{n\ge1}$ of $\gM\times \cR_1$-valued random variables each with law $\Theta_n(\omega)|_{\gM\times \cR_1}$ converging $\PP^*$-a.s. to a $\gM\times \cR_1$-valued random variable $(m, \rho)$ with law $\Theta(\omega)|_{\gM\times\cR_1}$.

\vip

Fix $B>0$. Since for all $m \in \gM$, all $\rho\in \cR_1$ and all $\tilde\Theta \in \cP(\cZ_M)$,
\begin{align}\label{eq:Fonctborne}
|\cF_b(m,\rho,\tilde\Theta)| \le  \tilde C\Big(1+\int_0^T \int_{E_1\times E_2}  \|y\|_{E_2}\rho_s(\dd x,\dd y)\dd s \Big),
\end{align}
where $\tilde C\in (0,\infty)$ is a constant, we get that $|\phi_B(\rho)\cF_b(m,\rho,\Theta)|\le \tilde C(1+2B)$ so that to apply the dominated convergence theorem, it is sufficient to show that
$$
\cF_b(m^n,\rho^n,\Theta_n(\omega)) \to \cF_b(m,\rho,\Theta(\omega)) \quad \PP^*\mbox{-a.s. as } n\to \infty,
$$
since it is clear that $\phi_B(\rho^n) \to \phi_B(\rho)$ $\PP^*$-a.s. We want to prove this point using Lemma \ref{lem:contrho}. The regularity condition is clearly satisfied by the application $f^{\Theta,m}$ where for all $\tilde\Theta \in \cP(\cZ_M)$, all $m'\in \gM$,
$$
f^{\tilde\Theta,m'} : (y,s) \in E^M_2\times [0,T] \mapsto \sum_{i\in \cN_s(m')} \sum_{k=0}^K\Big( -y^i_k \log( \gamma^b_k (z^i_{s},\tilde\Theta ^\gM_s) + \gamma^b_k (z^i_{s},\tilde\Theta^\gM_s)\Big).
$$
Moreover, by the bound on $\gamma$, for all $y\in E_2$, $\sup_{s\in [0,T]} |f^{\Theta(\omega),m'}(y,s)| \le \tilde C(1+\|y\|_{E_2})$ even if it means to enlarge the constant $\tilde C$. In addition, we have for all $y\in E_2$, all $s\in [0,T]$,
\begin{align*}
    |f^{\Theta_n(\omega),m^n}(y,s)-f^{\Theta(\omega),m}(y,s) | \le& |f^{\Theta_n(\omega),m^n}(y,s)-f^{\Theta_n(\omega),m}(y,s) | \\
    &+ |f^{\Theta_n(\omega),m}(y,s)-f^{\Theta(\omega),m}(y,s) |
\end{align*}
with
\begin{align*}
   |f^{\Theta_n(\omega),m^n}(y,s)-f^{\Theta(\omega),m^n}(y,s) |\le&\tilde C (1+\|y\|_{E_2})\sup_{k\in \ig 0,K\id}\sup_{x\in \rr^d} \Big| \gamma^b_k (x,(\Theta_n^\gM)_s(\omega))-\gamma^b_k(x, \Theta^\gM_s(\omega))\Big| \Big)\\
   |f^{\Theta(\omega),m^n}(y,s)-f^{\Theta(\omega),m}(y,s) |\le& \tilde C(1+\|y\|_{E_2})\Big( \indiq_{\cup_{k\ge n}\{\cN_s(m^k)\ne \cN_s(m)\}} \\
   &+ \sup_{s : \cN_s(m^n)= \cN_s(m)} \max_{i\in \cN_s(m)}( \|z^i_{s} - (z^n)^i_{s}\|\Big),
\end{align*}
even if it means to enlarge the constant $\tilde C$.

\vip

The conditions to apply Lemma \ref{lem:contrho} are fulfilled according to Proposition \ref{prop:ferme} and since the application $x\mapsto C\wedge x \vee c$ is $1$-Lipschitz and for a.e. $s\in [0,T]$,
\begin{align}\label{eq:klm}
\sup_{k\in \ig 0,K\id}\sup_{x\in \rr^d} \Big| \gamma_k (x,(\Theta_n^\gM)_s(\omega))-\gamma_k(x, \Theta^\gM_s(\omega))\Big| \to 0 \quad \mbox{ as } n \to \infty,
\end{align}
which is true thanks to hypothesis (A2) and \cite[Lemma 7.7 and Theorem 7.8 page 131]{ek}.

\vip

{\it Step 2.} We now prove that for $B>0$ large enough, for all $n\ge 1$, $\Delta^2_{n,B} + \Delta^3_B \le 2\e$, which will conclude the proof. 

\vip

According to \eqref{eq:Fonctborne}, we get that for all $m\in \gM$, all $\rho\in \cR_1$, all $B>0$, all $\tilde\Theta \in \cP(\cZ)$,
$$
\indiq_{|\cF_b(m,\rho,\tilde\Theta^\gM_s)| \ge B} \le \indiq_{\int_0^T \int_{E_1\times E_2}\|y\|_{E_2}\rho_s(\dd x,\dd y) \dd s \ge B/\tilde C -1 }.
$$
Gathering the last inequality, the fact that for all $x\in \rr$, $1-\phi_B(x)\le \indiq_{x> B}$ and the hypothesis \eqref{eq:hypconstant}, we get
\begin{align*}
    \Delta^2_{n,B} + \Delta^3_B \le 2\tilde C \E \Big[\E_{\Theta} \Big[ \indiq_{ \int_0^T \int_{E_1\times E_2} \|y\|_{E_2} \rho_s(\dd x,\dd y) \dd s \ge B/\tilde C -1}\int_0^T\int_{E_1\times E_2} \|y\|_{E_2} \rho_s(\dd x,\dd y) \dd s \Big]\Big].
\end{align*}

This implies the result
if $B$ is chosen sufficiently large, since by hypothesis,
$$
\E\Big[\E_\Theta \Big[ \int_0^T\int_{E_1\times E_2}\|y\|_{E_2} \rho_s(\dd x,\dd y) \dd s \Big]\Big] <\infty.
$$
\end{proof}

\section{Proof of non explosion}
\begin{lemma}\label{lem:nonextinct}
Let $(\Omega,\cF,(\cF_t)_{t\in [0,T]},\PP,\beta, \mu^N(\beta))$ a $N$-$\mathrm{CIBD}^*(\nu^N_0,\sigma,b,\gamma)$ with coefficients satisfying hypothesis (A) such that $\E[\gC(\mu^N(\beta))]<\infty$. Then $\sup_{s\in [0,T]}\E[\int_\cZ m_s(\cU\times \rr^d)\mu^{\gM,N}(\beta) (\dd m)]<\infty$ a.s.
\end{lemma}
\begin{proof}
Fix $\Theta\in \cP_\infty^*$. There exists a probability space $(\Omega,\cF,\PP)$ on which is defined $(m,\rho,W,\overline N)$ with law $\Theta$. Then, applying the Itô's formula and taking the expectation, we get for all $t\in [0,T]$,
\begin{align}\label{eq:demoeq}
    \E_\Theta [|\cN_t(m)|] = 1 + \E_\Theta\Big[ \int_0^t\sum_{i\in \cN_s(m)}\sum_{k= 0}^K (k-1) q^i_k(s) \dd s \Big],
\end{align}
where for all $i\in \cU$, all $k\in  \ig 0,K\id$, all $s\in [0,T]$, $q^i_k(s) = \int_{E_1\times E_2} y^i_k \rho_s(\dd x,\dd y)$. By only considering birth of particles, we deduce that for all $t\in [0,T]$,
\begin{align*}
    \E_\Theta [|\cN_t(m)|] \le 1 + \E_\Theta\Big[ \int_0^t\sum_{k=1}^K\sum_{i\in \cN_s(m)} q^i_k(s) \dd s \Big]. 
\end{align*}
According to \cite{rock}, we have for all $s\in [0,T]$, all $k\in \ig 1,K\id$,
\begin{align}\label{eq:jkl1}
\sum_{i\in \cN_s(m)} q^i_k(s) \le& \sum_{i\in \cN_s(m)}q^i_k(s)\log (q^i_k(s)/\gamma_k(X^i_s,\Theta^\gM_s)) - q^i_k + \gamma_k(X^i_s,\Theta^\gM_s) \notag\\
&+ (e-1)\sum_{i\in \cN_s(m)}\gamma_k(X^i_s,\Theta^\gM_s) \notag\\
\le& \sum_{i\in \cN_s(m)} h(q^i(s),\gamma (X^i_s,\Theta^\gM_s)) + (e-1)C_{\gamma,\Theta}|\cN_s(m)|, 
\end{align}
where $C_{\gamma,\Theta}$ is given by assumption \ref{ass:A2} since $(\Theta^\gM_s)_{s\in [0,T]}$ is relatively compact in $\cP(\gM)$. Since by definition of $\Theta$, and according to Remark \ref{rk:jensen} we have
\begin{align}\label{eq:jkl2}
\E_\Theta \Big[ \int_0^T \sum_{i\in \cN_s(m)}h(q^i(s),\gamma (X^i_s,\Theta^\gM_s)\dd s\Big] <\infty, 
\end{align}
there exists $M>0$ and a time interval $I_M$ such that
\begin{gather}
 \sum_{i\in \cN_s(m)} h(q^i(s),\gamma (X^i_s,\Theta^\gM_s))  \le M + \indiq_{s\in I_M},\label{eq:jkl3}\\
 \E_\Theta \Big[\int_{I_M} \sum_{i\in \cN_s(m)} h(q^i(s),\gamma (X^i_s,\Theta^\gM_s)) \dd s\Big] \le 1.\label{eq:jkl4}
\end{gather}
Gathering \eqref{eq:jkl1}, \eqref{eq:jkl2}, \eqref{eq:jkl3}, \eqref{eq:jkl4} and using Fubini,  we get the existence of $C>0$ such that
\begin{align*}
    \E_\Theta [|\cN_t(m)|] \le 2 + C\int_0^t \E_\Theta[|\cN_s(m)|]\dd s,
\end{align*}
which immediately gives that $\sup_{t\in [0,T]} \E_\Theta [|\cN_t(m)|] \le 2e^{CT}$. 
\end{proof}

\section{Justification of the localization argument}\label{sec:justif}
This section is devoted to conclude the proof of Theorem \ref{mainthm}.

\vip

Fix $F : \cP(\gM)\to\rr$ bounded and Lipschitz. We have for all $N\ge 1$, 
\begin{align*}
\E\Big[ e^{-NF(\mu^{\gM,N})}\Big] &= \E\Big[ e^{-NF(\mu^{\gM,N,M})} e^{N(F(\mu^{\gM,N,M}) - F(\mu^{\gM,N}))}\Big].
\end{align*}
According to the proof of Proposition \ref{prop:Mtoinfty} we have
\begin{align*}
|F(\mu^{\gM,N,M}) - F(\mu^{\gM,N})|&\le \|F\|_{Lip} \tilde F_M(\mu^{\gM,N,M}).
\end{align*}
We end up for all $N\ge 1$ with 
\begin{align*}
\E\Big[ e^{-N(F+\|F\|_{Lip}\tilde F_M)(\mu^{\gM,N,M})}\Big]\le \E\Big[ e^{-NF(\mu^{\gM,N})}\Big]\le \E\Big[ e^{-N(F-\|F\|_{Lip}\tilde F_M)(\mu^{\gM,N,M})}\Big].
\end{align*}
Since $F-\| F\|_{Lip}\tilde F_M$ and $F+\| F\|_{Lip}\tilde F_M$ are bounded and continous, applying the localized variational lower and upper bound of Section \ref{sec:lowerbound} and \ref{sec:upperbound} we end up with
\begin{align}
     \limsup_{N\to \infty}-\frac1N \log \E \Big[ e^{-NF(\mu^{\gM,N})}\Big] \le\inf_{\Theta \in (\cP^M_\infty)^*} \{\gC_M^*(\Theta) + (F+ \|F\|_{Lip}\tilde F_M)(\Theta^\gM)\},\label{eq:ubM}\end{align}
and the existence of $\Theta\in \cP_\infty^*$ such that
\begin{align}
     \liminf_{N\to \infty}-\frac1N \log \E \Big[ e^{-NF(\gM^{\gM,N})}\Big] \ge \gC_M^*(\Theta^M) + (F- \|F\|_{Lip}\tilde F_M),(\Theta^{\gM,M}),\label{eq:lbM}
\end{align}
with $\gC_M^*$ defined in the beginning of Section \ref{sec:lowerbound}.
Take $\Theta \in \cP_\infty^*$. Since $h$ is non negative, we have for all $M>0$, $\limsup_{N\to \infty}-\frac1N \log \E \Big[ e^{-NF(\mu^{\gM,N})}\Big]$ is less than
\begin{align*}
\E_{\Theta^M}\Big[&\int_0^{T} \sum_{i\in \cN_t(m)\cap\cU_M} \Big( \frac12 \|\sigma^{-1}(X^i_t,\Theta^{\gM,M}_t)(u^i(t) - b(X^i_t,\Theta^{\gM,M}_t))\|^2 \\
&+ h\Big(q^i(t)|\gamma(X^i_s,\Theta^{\gM,M}_t)\Big) \Big)\dd t \Big]+ F(\Theta^{\gM,M}) +\|F\|_{Lip}\tilde F_M(\Theta^M)\\
&=\E_{\overline\Theta^M}\Big[\int_0^{T} \sum_{i\in \cN_t(m)\cap\cU_M} \Big( \frac12 \|\sigma^{-1}(X^i_t,\Theta^{\gM,M}_t)(u^i(t) - b(X^i_t,\Theta^{\gM,M}_t))\|^2 \\
&+ h\Big(q^i(t)|\gamma(X^i_s,\Theta^{\gM,M}_t)\Big) \Big)\dd t \Big]+ F(\Theta^{\gM,M}) +\|F\|_{Lip}\tilde F_M(\Theta^M)\\
&\le E^{1,M}+E^{2,M} + E^{3,M}
\end{align*}
with
\begin{gather*}
E^{1,M} = \E_{\overline\Theta^M}\Big[\int_0^{T} \sum_{i\in \cN_t(m)} \Big(  \frac12 \|\sigma^{-1}(X^i_t,\Theta^{\gM,M}_t)(u^i(t) - b(X^i_t,\Theta^{\gM,M}_t))\|^2\dd t\Big],\\
E^{2,M} = \E_{\overline\Theta^M}\Big[\int_0^{T} \sum_{i\in \cN_t(m)}h\Big(q^i(t)|\gamma(X^i_s,\Theta^{\gM,M}_t)\Big) \Big)\dd t \Big],\\
E^{3,M} = F(\Theta^{\gM,M}) +\|F\|_{Lip}\tilde F_M(\Theta^M).
\end{gather*}
We first show that $E^{3,M}\to 0$ as $M\to \infty$. According to Proposition \ref{prop:Mtoinfty} we get that $F(\Theta^{\gM,M}) = F(\overline\Theta^{\gM,M}) \to F(\Theta^\gM)$ as $M\to \infty$. Moreover, if we fix $M_0 \ge 1$, then for all $M\ge M_0$, by monotonicity,
$$
0\le\tilde F_M(\Theta^{\gM,M}) \le \tilde F_{M_0}(\Theta^{\gM,M}).
$$
Then by continuity of $\tilde F_{M_0}$, we get that $\limsup_{M\to \infty} \tilde F_M(\Theta^{\gM,M}) \le \tilde F_{M_0}(\Theta^\gM)$, which tends to $0$ as $M_0\to \infty$ according to Lemma \ref{lem:nonextinct}-(i). 

\vip 

We now show that 
$$
E^{1,M} \to \E_{\Theta}\Big[\int_0^{T} \sum_{i\in \cN_t(m)} \Big(  \frac12 \|\sigma^{-1}(X^i_t,\Theta^\gM(t))(u^i(t) - b(X^i_t,\Theta^\gM(t)))\|^2\dd t\Big] \quad \mbox{ as } M\to \infty,
$$
but this is clear according to the dominated convergence theorem since $\E_{\Theta}\Big[\int_0^{T} \sum_{i\in \cN_t(m)} u^i(t) \dd t\Big] <\infty$ by definition of $\cP^*_\infty$ and according to hypothesis (A2). 

\vip

We conclude conclude the upper bound by showing that 
$$
E^{2,M}\to  \E_{\Theta}\Big[\int_0^{T} \sum_{i\in \cN_t(m)}h\Big(q^i(t)|\gamma(X^i_t,\Theta^\gM_t)\Big) \Big)\dd t \Big]\quad \mbox{ as } M\to \infty,
$$ 
thanks to Proposition \ref{prop:Mtoinfty} and Lemma \ref{lem:cvcoutv2}. Indeed, condition \eqref{eq:hypconstant} is satisfied since for all $M>0$,
\begin{align*}
\E_{\overline{\Theta}_M} \Big[\int_0^T \int_{E_1\times E_2} \|y\|_{E_2} \rho_s(\dd x,\dd y) \dd s \Big] &= \E_{\Theta} \Big[\int_0^T \int_{E^M_1\times E^M_2} \|y\|_{E^M_2} \rho_s(\dd x,\dd y) \dd s \Big] \\
&\le \E_{\Theta} \Big[\int_0^T \int_{E_1\times E_2} \|y\|_{E_2} \rho_s(\dd x,\dd y) \dd s \Big] <\infty,
\end{align*}
by definition of $\overline{\Theta}_M$.

\vip

We now consider the lower bound. For the same reasons as before, we get that 
$$
(F-\|F\|_{Lip}\tilde F_M)(\Theta^{\gM,M}) \to F(\Theta^\gM) \quad \mbox{ as } M\to \infty.
$$
Thus, it only remains to show that $\gC^*_M(\Theta^M) \to \gC^*(\Theta)$ as $M\to \infty$ in order to conclude the proof. As for the upper bound, it is clear that the part relative to the Brownian motion converges well. Then, applying Lemma \ref{lem:cvcoutv2}, we see that it is thus sufficient in order to conclude to show that
\begin{align*}
     \int_{\cZ}& \int_0^T \int_{E_1\times E_2} \sum_{i\in \cN_t(m)\cap\cU_M} \sum_{k= 0}^K( y^i_k \log(y^i_k) - y^i_k )\rho_s(\dd x,\dd y) \dd s \Theta(\dd m,\dd \rho,\dd w, \dd \nu) \\
    & \to \int_{\cZ} \int_0^T \int_{E_1\times E_2} \sum_{i\in \cN_t(m)} \sum_{k= 0}^K( y^i_k \log(y^i_k) - y^i_k )\rho_s(\dd x,\dd y) \dd s \Theta(\dd m,\dd \rho,\dd w, \dd \nu),
\end{align*}
as $M\to \infty$. By the monotone convergence theorem since for all $x\ge 0$, $x\log (x) - x +1 \ge 0$, we get that
\begin{align}\label{eq:cvmonotonefin}
     \int_{\cZ}& \int_0^T \int_{E_1\times E_2} \sum_{i\in \cN_t(m)\cap\cU_M} \sum_{k= 0}^K( y^i_k \log(y^i_k) - y^i_k +1)\rho_s(\dd x,\dd y) \dd s \Theta(\dd m,\dd \rho,\dd w, \dd \nu) \notag\\
    & \to \int_{\cZ} \int_0^T \int_{E_1\times E_2} \sum_{i\in \cN_t(m)} \sum_{k= 0}^K( y^i_k \log(y^i_k) - y^i_k +1)\rho_s(\dd x,\dd y) \dd s \Theta(\dd m,\dd \rho,\dd w, \dd \nu).
\end{align}
Finally, using Lemma \ref{lem:nonextinct}-(i), we get
$$
\int_{\cZ} \int_0^T \int_{E_1\times E_2} \sum_{i\in \cN_t(m)\cap\cU_M} \sum_{k=0}^K1\rho_s(\dd x,\dd y) \dd s \Theta(\dd m,\dd \rho,\dd w, \dd \nu) = K \E_{\Theta}[|\cN_t(m)\cap\cU_M|] 
$$
which converges to $K \E_{\Theta}[|\cN_t(m)|]$
as $M\to \infty$ by the dominated convergence theorem, which concludes the proof when substracting this to \eqref{eq:cvmonotonefin}.

\section{Appendix}

\subsection{Lipschitz coefficients and binary branching}\label{subsec:exemple}
Here we show that our example from the introducion indeed satisfies the hypothesis $(A1)-(A5)$.

It has now become classical to algorithmically construct such a model (see e.g. \cite{jc} or \cite{FontbonaMunoz2022}). If we suppose that at the initial state there is only one individual, the empirical measure of the population that we denote here by $\nu$ classically satisfies the following  SDE
\begin{align}
\label{eq:nu1particle}
\langle \nu_t,f\rangle = &\langle \nu_0,f\rangle + \int_0^t \langle \nu_s, \nabla f \cdot  b+ \frac{1}{2} \triangle f    \rangle ds  + \int_0^t \sum_{i\in \cN_s(\nu) } \nabla f(X_s^i) \cdot dW_s^i \\
&+ \int_0^t \int_\cD \indiq_{i\in \cN_s(\nu) } \indiq_{r\leq \gamma_k(X_s^i, \nu_s)} \overline{N}(\dd s,\dd i,\dd k,\dd r). \nonumber
\end{align}
Here we use our notation for the Poisson measure $\overline{N}$. Due to the fact that the rates are bounded, the process does not explode in finite time and we have that 
$$
\E[\langle \nu_t,1 \rangle] \le K_{\|C\|_\infty, \|a\|_\infty,T}
$$


\vip

Now, if we start with $N$ individuals at $t=0$, such a model is exactly an $N$-$\mathrm{IBD}$ in the sense of Definition \ref{def:IBD}. In order to apply our result on it, 
we should verify the set of assumptions (A) on this model. In particular (A3),(A4) and (A5). 

It is obvious that (A3)-(b) holds due to the Lipschitz character of $K$. 

In order to verify (A3)-(a) we should check that  for all $N\ge 1$, given a stochastic basis $(\Omega,\cF,(\cF_t)_{t\in [0,T]},\PP, (B^p,\bar N^p)_{p\in \ig 1,N\id})$, there exists $\mu^N$ such that 
$$
(\Omega,\cF,(\cF^{c}_t)_{t\in [0,T]}, \PP, \mu^N)
$$
is a $N-\mathrm{IBD}$ with $\mu^{\wW\times \mM,N} = N^{-1}\sum_{p=1}^N \delta_{(B^{p}, \overline N^p)}$ and $(\cF^{c}_t)_{t\in [0,T]}$ the canonical filtration with respect to  $((B^{p,i}_t)_{t\in [0,T]})_{p\in \ig 1,N\id,i\in \cU}$ and $((\overline N^p([0,t)\times \cdot))_{t\in [0,T]})_{p\in \ig 1,N\id})$. Moreover, if there exists $\tilde\mu^N$ such that 
$$
(\Omega,\cF,(\cF^{c}_t)_{t\in [0,T]}, \PP, \tilde\mu^N)
$$
is also a $N-\mathrm{IBD}$ with $\mu^{\wW\times \mM,N}=\tilde\mu^{\wW\times \mM,N}$ then $(\mu^{\gM,N}_t)_{t\in [0,T]}$ and $(\tilde\mu^{\gM,N}_t)_{t\in [0,T]}$ are indistinguishable. The algorithmic  construction  mentioned above justifies the existence of $\mu^N$. As all the coefficients are Lipschitz and bounded, the uniqueness is also clear by induction on the successive jump times using (A3)-(b).

Hence it remains to show (A5), that is the tightness of the controlled ansatz of our model. More precisely, if we look at $N-\mathrm{CIBD}(1, b, \gamma)$ with our $b$ and $\gamma$, one should prove that the restriction $ \mu^{\gM,N}_T$ is tight. As $ \mu^{\gM,N}_T$ is an empirical measure of particles in $\mu$, we could apply the criterion of Sznitman and only prove the tightness of one particle $m^1$. However, this only holds for exchangable particles, which is not necessarily our case as the initial data is deterministic. In order not to introduce the randomness of initial condition, we make here a naive hypothesis that all the initial points in each tree are the same. Now, we can apply Sznitman's criterion and focus on the tightness of $m^1$. Notice that $m^1$ satisfies an equation similar to \eqref{eq:nu1particle} but with additional terms for the controls. 


We have $m^N = \frac1N \sum_{p=1}^N \delta_{\tilde m^{p,N}}$ where for all $p\in \ig 1,N\id$, $\tilde m^{p,N} = m^{\sigma (p),N}$ with $\sigma$ an independent r.v. following the uniform law on $S_N$ the set of the permutations of $\ig 1,N\id$. Thus, according to Sznitman's criterion, it is sufficient to prove tightness for $\tilde m^{1,N}$.

\vip

In order to show the latter, we follow the usual strategy of tightness criterions of Meleard- Roelly et Roelly. We follow line by line the proof of tightness in   \cite{demircigiltomasevic2025convergence}, Section 4.1). We comment here only one tricky part  leaving to the reader to repeat the rest of the proof.  Indeed, we only show here how the fact that $\sup_{N\ge 2}\E[\gC(\mu^N)]<\infty$  implies that that for all $t\in [0,T]$, all $\e >0$ there exists $\delta >0$ and $N_0\ge 2$ such that

$$
\sup_{N\ge N_0} \sup_{\tau \in [0,\delta]} \PP ( |\langle \tilde m^{1,N}_{t+\tau},f\rangle - \langle \tilde m^{1,N}_{t},f\rangle|>\e )<\e.
$$
Fix $t\in [0,T]$. According to the Markov inequality, it is sufficient to show that there exits a deterministic constant $C>0$ such that for $\delta$ small enough, $\sup_{N\ge 2}\sup_{\tau \in [0,\delta]} \E [|\langle \tilde m^{1,N}_{t+\tau},f\rangle - \langle \tilde m^{1,N}_{t},f\rangle|] \le C\delta^{1/2}$.
\vip

Fix $\delta >0$ and $\tau \in [0,\delta]$. First, we have by definition of $\sigma$,
\begin{align*}
\E [|\langle \tilde m^{1,N}_{t+\tau},f\rangle - \langle \tilde m^{1,N}_{t},f\rangle|] &= \frac{1}{N!} \sum_{\sigma \in S_N} \E [|\langle m^{\sigma (1),N}_{t+\tau},f\rangle - \langle m^{\sigma (1),N}_{t},f\rangle|]\\
&=\frac1N \sum_{p=1}^N \E [|\langle m^{p,N}_{t+\tau},f\rangle - \langle m^{p,N}_{t},f\rangle|].
\end{align*}
Applying the Ito formula and using the triangular inequality, we find that for all $\tau \in [0,\delta]$,
\begin{align*}
    \frac1N \sum_{p=1}^N|\langle m^{p,N}_{t+\tau},f\rangle - \langle m^{p,N}_t,f\rangle| \le |M^{1,N}_t| + |M^{2,N}_t|+|D^{N}_t| + |C^{1,N}_t| + |C^{2,N}_t|,
\end{align*}
where
\begin{gather*}
    M^{1,N}_t = \frac1N \sum_{p=1}^N \int_t^{t+\tau} \sum_{i\in \cN_s(m^{p,N})} \nabla f(X^{p,i}_s)\cdot \dd W^{p,i}_s,\\
    M^{2,N}_t = \frac1N \sum_{p=1}^N\int_t^{t+\tau} \int_\cD (k-1)f(X^{p,i}_{s^-}) \indiq_{i\in \cN_s(m^{p,N}) } \indiq_{r\leq q^{p,i}_k(s) \gamma_k(X_s^{p,i}, m^{1,N}_s)} \overline{N}^p(\dd s,\dd i,\dd k, \dd r),\\
    D^{N}_t = \frac1N \sum_{p=1}^N\int_t^{t+\tau} \langle m^{p,N}_s, \nabla f\cdot b + \frac12\Delta f\rangle \dd s,\\
    C^{1,N}_t = \frac1N \sum_{p=1}^N \int_t^{t+\tau} \sum_{i\in \cN_s(m^{p,N})}  \nabla f (X^{p,i}_s)\cdot u^{p,i}_s \dd s.
\end{gather*}
First of all, using the Cauchy-Schwartz inequality and the bound on $\nabla f$, we get thanks to the Cauchy-Schwarz inequality,
\begin{align}
    \E[|M^{1,N}_t|] &\le \Big(  \frac1N \sum_{p=1}^N \int_t^{t+\tau} \E\Big[ \sum_{i\in \cN_s(m^{p,N})} \|\nabla f(X^{p,i}_s)\|^2\Big]\dd s\Big)^{1/2}\notag\\
    &\le \|\nabla f\|_\infty \sqrt{\tau} \Big( \sup_{N\ge 2}\E \Big(\sup_{s\in [0,T]} \frac1N \sum_{p=1}^N |\cN_s(m^{p,N})|\Big)\Big)^{1/2}.
\end{align}
According to the hypothesis on $b$ and $f$, we easily get that there exists a positive constant $C>0$ such that $|D^N_t| \le \tau \sup_{s\in [0,T]} \frac1N \sum_{p=1}^N|\cN_s(m^{p,N})|$. Moreover, since $\nabla f$ is bounded, we get using the Cauchy-Schwarz inequality,
\begin{align*}
\E[|C^{1,N}_t|] &\le \|\nabla f\|_\infty \E\Big[ \frac1N \sum_{p=1}^N\int_t^{t+\tau} \sum_{i\in \cN_s(m^{p,N})} \|u^{p,i}_s\| \dd s\Big] \\&\le \|\nabla f\|_\infty \tau^{1/2}\Big(\E[|\sup_{s\in [0,T]} \frac1N \sum_{p=1}^N|\cN_s(m^{p,N})|] \Big)^{1/2} \Big(\E[\gC(\mu^N(\beta^N))]\Big)^{1/2}.
\end{align*}
Then we deal with $M^{2,N}_t$. Since $f$ is bounded we have
\begin{align}
  \E[|M^{2,N}_t|]\le \|f\|_\infty\E \Big[\frac1N \sum_{p=1}^N\int_t^{t+\tau}\int_{\{0,2\}}\sum_{i\in \cN_s(m^{p,N}) }q^{p,i}_k(s) \gamma_k(X_s^{p,i}, m^{1,N}_s)\dd s \Big].
\end{align}
We set $E = \Omega\times\ig 1,N\id\times [t,t+\tau]\times\cU \times \{0,2\}$ (endowed with the classical borelian sigma field) and $\nu$ the measure on $E$ such that for all measurable $f : E \mapsto \rr$
\begin{align}\label{eq:orliczholder}
\int_E f\dd \nu= \E\Big[\frac1N\sum_{i=1}^N\int_t^{t+\tau} \sum_{i\in \cN_s(m^{p,N})} \sum_{k\in \{0,2\}} f(\omega,p,s,i,k) \gamma_k(X^{p,i}_s,\mu^{\gM,N}_s) \dd s\Big].
\end{align}
Then we set for all $x\in \rr$, $\Phi(x) = \exp (|x|)-1$ and for all $y\in \rr$, $\Phi^*(y) = \sup_{x\in \rr}(yx - \Phi (x)) = |y|\log(|y|) - |y| +1$. Using \cite{leonard_orlicz}[Proposition 1.14 page 4] we get that for all $p\in \ig 1,N\id$,
\begin{align*}
    \int f \dd \nu \le 2 \|f \|_{\Phi^*} \|1\|_{\Phi},
\end{align*}
where for all measurable $\varphi$,
\begin{gather*}
    \|\varphi\|_\Phi = \inf \Big\{ b>0 : \int_E \Phi (\varphi/b) \dd \nu \le 1 \Big\} \quad \mbox{ and }\quad   \|\varphi\|_{\Phi^*} = \inf \Big\{ b>0 : \int_E \Phi^* (\varphi/b) \dd \nu \le 1 \Big\}.
\end{gather*}
It is clear by definition that $\|1\|_{\Phi} \le 1/\log(1+1/\nu ( E))$. Since 
\begin{align}\label{eq:massmu}
 \nu (E) = 2\E\Big[\frac1N\sum_{i=1}^N\int_t^{t+\tau} |\cN_s(m^{p,N}|)\dd s \Big]\le C\tau,
\end{align}
where $C = 2\sup_{N\ge 2} \E\Big[\frac1N\sum_{i=1}^N\int_t^{t+\tau} |\cN_s(m^{p,N}|)\Big] < \infty$ according to Lemma \ref{lem:nonextinct}-(i), we get that 
\begin{align}\label{eq:mass1}
    \|1\|_{\Phi} \le 1/\log(1+1/(C\tau)).
\end{align}
Moreover there exists a positive constant $C_1$ such that for $\tau$ small enough and for all measurable $\varphi$ we have
$$
\|\varphi\|_{\Phi^*} \le C_1\Big(1+\int \Phi^*(\varphi) \dd \mu\Big).
$$
Indeed, by definition of $\|\varphi\|_{\Phi^*}$ we get that $\int \Phi^*(\varphi / \|\varphi\|_{\Phi^*}) \dd \nu \ge 1$, so that
$$
\int (\varphi \log (\varphi / \|\varphi\|_{\Phi^*}) - \varphi)\dd \nu + \|\varphi\|_{\Phi^*} \nu ( E) \ge \|\varphi\|_{\Phi^*},
$$
which implies for $\tau$ small enough according to \eqref{eq:massmu},
$$
\int \Phi^*(\varphi)\dd \nu  + \log( 1/\|\varphi\|_{\Phi^*})\int \varphi\dd \nu \ge \frac12\|\varphi\|_{\Phi^*}.
$$
We get the result by distinguishing whether $\|\varphi\|_{\Phi^*}$ is bigger or smaller than $1$. We thus deduce, gathering this with \eqref{eq:orliczholder} and \eqref{eq:mass1}

\begin{align*}
    \E[|M^{2,N}_t|] &\le 2 \|f\|_\infty \|1\|_\Phi \Big(1 +\E\Big[ \frac1N\sum_{i=1}^N\int_t^{t+\tau}\sum_{i\in \cN_s(m^{p,N})} \sum_{k\in \{0,2\}} \Phi^*(q^{p,i}_k(s))\gamma_k(X^{i,p}_s,\mu^{\gM,N}_s)\dd s\Big]\Big)\\
    &\le \tilde C /\log (1 + 1/(C\tau)),
\end{align*}
where $\tilde C := 2\|f\|_\infty C_1 (1+\sup_{N\ge 2} \E[\gC(\mu^N)]) < \infty$ by hypothesis.

\subsection{Proof of Proposition \ref{prop:ferme}}\label{sec:appBP}
Before giving the proof proof,  we first show two technical lemmas that are going to be useful. In the first one, it is crucial to understand the stationary behaviour of the labels. The second one is just about a small useful property of the distance $d_{LP}$.
\begin{lemma}\label{massesegales}
Let $\mu$, $\nu \in \cM_{f}(\cU\times\rr^d)$ such that $d_{LP}(\mu,\nu)<1$. Then, for all $i\in \cU$, $\mu(\{i\}\times \rr^d) = \nu (\{ i\}\times \rr^d)$. In paticular, $\mu(\cU\times \rr^d) = \nu (\cU\times \rr^d)$.
\end{lemma}
\begin{proof}
Fix $r\in (d_{LP}(\mu,\nu),1)$. Then, by definition of $r$, we have
$$
\mu ( \{i\}\times \rr^d) \le \nu ((\{i\}\times \rr^d)^r) + r,
$$
where $(\{i\}\times \rr^d)^r$ is the $r$-neighborhood of $\{i\}\times \rr^d$. Since $r<1$, we have $(\{i\}\times \rr^d)^r = \{i\}\times \rr^d$ since $d_\cU$ takes its values in $\nn$. Moreover, since $\mu ( \{i\}\times \rr^d)$, $\nu ( \{i\}\times \rr^d)\in \nn$, we get that 
$$
\mu ( \{i\}\times \rr^d)\le \nu ( \{i\}\times \rr^d).
$$
We get similarly the reverse inequality, which leads to the result. 
\end{proof}

We prove a technical describing several usefull facts concerning the Lévy-Prokorhov distance. For every set $A$ include in a metric space $(E,d)$, we denote for all $\e >0$, $A^\e$ the $\e$-enlargement of $A$ with respect to $d$.
\begin{lemma}\label{lem:levyprokoexpicite}
(i) Let $N\ge 1$, $(E,d)$ a metric space and $\mu = N^{-1}\sum_{p=1}^N\delta_{x_p}$, $\nu = N^{-1}\sum_{p=1}^N\delta_{y_p}$ with $(x_p)_{p\in \ig 1,N\id}$, $(y_p)_{p\in \ig 1,N\id}$ two sequences of elements of $E$ such that 
$$
|\mathrm{Supp}(\mu) \cap \mathrm{Supp}(\nu)| = k\in \ig 0,N\id.
$$
Then, $d_{LP}(\mu,\nu) \le (N-k)/N$.

\vip

(ii)If $\mu$, $\nu \in \cM_f(\cU\times \rr^d)$ then
\begin{equation*}
    \begin{split}
        d_{LP}(\mu,\nu) \geq 1 \wedge \max \Big\{\|x^i-y^i\| : i \in \mathrm{Supp}(\mu(\cdot\times \rr^d))\cap\mathrm{Supp}(\nu(\cdot\times \rr^d)),\\ \mu (\{i\}\times \{ x^i\}) = \nu (\{i\}\times \{ y^i\})=1 \Big\}.
    \end{split}
\end{equation*}
\end{lemma}
\begin{proof}
We prove (i). Even if it means to relabel $(x_p)_{p\in \ig 1,N\id}$ and $(y_p)_{p\in \ig 1,N\id}$, one can suppose that for all $p\in \ig 1,k\id$, $x_p = y_p$. Let $A$ a borelian set of $E$. We have
$$
\mu(A) \le \frac1N\sum_{p=1}^k\indiq_{x_p\in A} +\frac{N-k}{N} = \nu ( A^{(N-k)/N}) + \frac{N-k}{N}, 
$$
which proves that $d_{LP}(\mu,\nu)\le (N-k)/N$.

\vip

We now prove (ii). If $\mathrm{Supp}(\mu(\cdot\times \rr^d))\ne\mathrm{Supp}(\nu(\cdot\times \rr^d))$, let us fix $i$ belonging, for example, to $\mathrm{Supp}(\mu(\cdot\times \rr^d))$ and not to $\mathrm{Supp}(\mu(\cdot\times \rr^d))$. Since $\nu (\{i\}\times \rr^d)=0$, we have that for all $\e<1$,
$$
\mu(\{i\}\times \rr^d) \ge \nu (\{i\}\times \rr^d) + \e.
$$ 
This implies that $d_{LP}(\mu,\nu) \geq 1$  since for $\varepsilon<1$ 
we have $(\{ i\}\times \rr^d)^\e = \{i\}\times \rr^d$.

\vip

It only remains to prove the result when $\mathrm{Supp}(\mu(\cdot\times \rr^d))=\mathrm{Supp}(\nu(\cdot\times \rr^d))$. We write $m = |\mathrm{Supp}(\mu(\cdot\times \rr^d))|$ and $\{(i,x^i), i\in \mathrm{Supp}(\mu(\cdot\times \rr^d))\}$ and $\{(i,y^i), i\in \mathrm{Supp}(\mu(\cdot\times \rr^d))\}$ the elements of respectively the support of $\mu$ and $\nu$. We set  $A = \mathrm{Supp}(\mu)$. For all
$$
\e <  1 \wedge \max \Big\{\|x^i-y^i\| : i \in \mathrm{Supp}(\mu(\cdot\times \rr^d))\cap\mathrm{Supp}(\nu(\cdot\times \rr^d)),\mu (\{i\}\times \{ x^i\}) = \nu (\{i\}\times \{ y^i\})=1 \Big\}
$$
we have that $\mathrm{Supp}(\nu) \not\subset A^\e$. 
 Then,
$$
\mu(A) = m \ge m-1+\varepsilon \ge \nu(A^\e) +\varepsilon.
$$
This implies the result.

\vip

\end{proof}

\begin{proof}[Proof of Proposition \ref{prop:ferme}]
Take $(x^n)_{n\ge 0}$ a sequence of elements of $\gM$ converging to some $x\in \gM$ as $n\to \infty$.

\vip

{\it Step 1.} We show that for all $t\in [0,T]$, $x_t\in \cM_{f}(\cU\times\rr^d)$. We know that $(x_n)_{n\ge 0}$ converges to $x$, in particular, there exists for all $n\ge 0$ an increasing function $(\lambda_n(t))_{t\ge 0}$ such that $\lambda_n(0) = 0$, $\lambda_n(T) = T$, $\sup_{t\in [0,T]}|\lambda_n(t)-t| \to 0$ as $n\to \infty$ and 
\begin{align}\label{ccc}
\sup_{t\in [0,T]}d_{LP}(x^n_{t},x_{\lambda_n(t)}) \to 0 \quad \mbox{ as } n\to \infty.
\end{align}
$$
$$
For all $i\in \cU$ and $t\in [0,T]$ we have according to the definition of $d_{LP}$ that  for $n$ large enough
$$
x^n_{t}(\{i\}\times \rr^d) \le x_{\lambda_n(t)}(\{ i\}\times \rr^d) + d_{LP}(x^n_{t},x_{\lambda_n(t)}) + \frac1n,
$$
since if $r\in (0,1)$, the $r$-neighbourhood of $\{i\}\times \rr^d$ is $\{i\}\times \rr^d$. We get the same inequality but inverting the roles of $x^n$ and $x_{\lambda_n(t)}$ with the same argument, which gives
$$
x^n_{t}(\{i\}\times \rr^d) - x_{\lambda_n(t)}(\{i\}\times \rr^d) \to 0 \quad \mbox{ as } n\to \infty. 
$$
Since for all $n\ge 0$, all $t\in [0,T]$, one has $x^n_{t}(\{i\}\times \rr^d)\in \{0,1\}$, we get that $x_t(\{i\}\times \rr^d)$ or $x_{t^-}(\{i\}\times \rr^d)$ belongs to $\{0,1\}$ and that $x_T(\{i\}\times \rr^d) \in \{ 0,1\}$.  Hence,  for all $t\in [0,T]\setminus\cJ$, we have $x_t (\{i\}\times \rr^d)\in \{0,1\}$. According to Lemma \ref{countable}, and the fact that $x$ is c\`adl\`ag, we get finally that for all $t\in [0,T]$, $x_t (\{i\}\times \rr^d)\in \{0,1\}$.

\vip

It only remains to prove that, fixing $i\in \cU$ and $t\in [0,T]$ such that $x_t(\{i\}\times\rr^d) = 1$, there exists $z\in \rr^d$ such that for all $A\in \cB(\rr^d)$, $x_t(\{i\}\times A ) = \delta_{z}(A)$. 

\vip

Since $(x_t(\{i\}\times \cdot))_{t\in [0,T]}$ is c\`adl\`ag, we have that for any $t\in [0,T]$, the sequence $(x_{\lambda_n(t)}(\{i\}\times \cdot))_{n\ge 0}$ is tight. The latter, together with \eqref{ccc},  implies that for all $t\in [0,T]$, the sequence $(x^n_t(\{i\}\times \cdot))_{n\ge 0}$ is tight. We conclude as follows: 
\begin{itemize}
\item If $t\in [0,T]\setminus \cJ$, then $(x^n_t(\{i\}\times \cdot))_{n\ge 0}$ converges to $x_t(\{i\}\times \cdot)$ which is of mass $1$ as assumed above. This implies that for all $n\ge 0$ large enough, we have that $x^n(\{i\}\times \rr^d)=1$. Thus, as $x^n\in \gM $,  there exists $z_n \in \rr^d$ such that $x^n_t(\{i\}\times \cdot) = \delta_{i,z_n}(\cdot)$. The tightness of $(x^n(\{i\}\times \cdot)_{n\ge 0}$ implies the tightness of the sequence $(z_n)_{n\ge 0}$, so that, up to extraction, there exists $z\in \rr^d$ such that $z_n\to z$ as $n\to \infty$. This implies that $x_t(\{i\}\times \cdot) = \delta_{z}(\cdot)$.

\vip

\item If $t\in \cJ$, since $[0,T]\setminus \cJ$ is dense in $[0,T]$, one can find a sequence $(t_k)_{k\ge 0}$ of elements of $[0,T]\setminus \cJ$ such that $t_k \ge t$ for all $k\ge 0$ and $t_k\to t$ as $k\to \infty$. Since $x$ is c\`adl\`ag, $x_{t_k}\to x_t$ as $k\to \infty$ and it implies that for $k$ large enough, $x_{t_k}(\{i\}\times \rr^d) = 1$.  The latter and the previous point imply that  there exists $z_k\in \rr^d$ such that $x_{t_k}(\{i\}\times \cdot) = \delta_{z_k}(\cdot)$ . By the same reasoning as in the previous point, we get the result. 
\end{itemize}

\vip

{\it Step 2.} We conclude. According to \eqref{ccc} and Lemma \ref{massesegales}, we get that for all $n$ large enough, all $i\in \cU$ and all $t\in [0,T]$, 
$$
x^n_t(\{i\}\times\rr^d) = x_{\lambda_n(t)}(\{i\}\times\rr^d).
$$
Since $x^n\in \gM$, it implies that there exists $m\in \nn^*$, $0<t_1<\dots<t_m = T$ and a sequence $(\cN_k)_{k\in \ig 1,m\id}$ of subsets of $\cU$ such that (i) and (ii) of Definition \ref{def:bp} are fulfilled for $x$ and that for all $k\in \ig 1,m\id$, all $t\in [t_k,t_{k+1})$, 
$$
x_t(\{i\}\times \rr^d) = 1 \quad \mbox{if and only if} \quad i\in \cN_k.
$$
According to Step 1, we can define for all $k\in \ig 1,m\id$ all $i\in \cN_k$ a fonction $(z^i_t)_{t\in [t_k,t_{k+1})}$ such that for all $t\in [t_k,t_{k+1})$, 
$$
x_t = \sum_{i\in \cN_k} \delta_{(i,z^i_t)}.
$$
Since $x$ is c\`adl\`ag, so are $(z^i_t)_{t\in [t_k,t_{k+1})}$ for every $k\in \ig 1,m\id$, every $i\in \cN_k$.

\vip

According to Lemma \ref{lem:levyprokoexpicite}-(ii), we get that for $n$ large enough, for all $k\in \ig 1,m\id$, all $i\in \cN_k$,
$$
\sup_{t\in [t_k,t_{k+1})} \| z^i_{\lambda_n^{-1}(t)}(x^n) - z^i_t\| \to 0 \quad \mbox{ as } n\to \infty. 
$$
Since for all $n\ge 0$, $(z^i_t(x^n))_{t\in [t_k(x^n),t_{k+1}(x^n)]}$ is a continuous fonction and since by construction,
\begin{align}\label{eq:expressiont}
\lambda^{-1}_n(t_k) = t_k(x^n)\quad \mbox{ and } \quad \lambda^{-1}_n(t_{k+1}) = t_{k+1}(x^n),
\end{align}
we conclude that $(z^i_t)_{t\in [t_k,t_{k+1})}$ is a continuous fonction that we can extend to $(z^i_t)_{t\in [t_k,t_{k+1}]}$ by continuity with 
$$
z^i_{t_k(x^n)}(x^n) \to z^i_{t_k},
$$
and, together with the fact that $\sup_{t\in [0,T]}|\lambda_n(t)-t| \to 0$ as $n\to \infty$, that
$$
\sup_{t :\cN_t(x^n)=\cN_t(x)}\sup_{i\in \cN_t(x)} \|z^i_t(x^n) - z^i_t(x)\| \to 0 \quad \mbox{ as } n\to\infty. 
$$
Moreover, since $z^{i^-}_{t_k(x^n)}(x^n) = z^i_{t_k(x^n)}(x^n)$, letting $n\to \infty$ leads us to $z^{i^-}_{t_k} = z^i_{t_k}$. Combining all the conclusions above, we obtain that all the points of Definition~\ref{def:bp} are satisfied. Inspecting the above proof, we remark that in order to finish the proof of Proposition~\ref{prop:ferme}, it remains to check that for all $k\in \ig 1,m\id$, $t_{k+1}(x^n) \to t_{k+1}$ as $n\to \infty$, but this is clear according to \eqref{eq:expressiont} and the fact that for all $t\in [0,T]$, $\lambda_n^{-1}(t) \to t$ as $n\to \infty$.
\end{proof}
Above we used the following lemma:

\subsection{Some technical lemmas}
\begin{lemma}\label{cvinf}
Let $A\geq 1$,  $I$ be an abstract set and $f :I \to \rr_+\cup \{\infty\}$ and $g: I \to \rr$. Then, 
$$
\inf_{x\in I}(f(x) + A\vee g(x) \wedge (-A)) \to \inf_{x\in I} (f(x) + g(x)), \quad \mbox{ as } A\to \infty. 
$$
\end{lemma}
\begin{proof}
For all $A>0$, all $x\in I$, we have, 
$$
f(x) + A\wedge g(x) \vee (-A) \ge f(x) + A\wedge g(x) .$$
If $g(x)<A$, then obviously $f(x) + A\wedge g(x) = f(x) + g(x)$, and if $g(x)\ge A$, then $f(x) + A\wedge g(x) = f(x) + A \ge A$ because $f\ge 0$. We end up with
$$
f(x) + A\wedge g(x) \vee (-A) \ge (f(x) + g(x)) \wedge A.
$$

Hence $$
\inf_{x\in I}(f(x) + A\vee g(x) \wedge (-A)) \ge  \Big( \inf_{x\in I} (f(x) + g(x))\Big) \wedge A.
$$
This implies that 
\begin{align*}
\liminf_{A\to \infty}\inf_{x\in I}(f(x) + A\vee g(x) \wedge (-A))  \ge \inf_{x\in I} (f(x) + g(x)).
\end{align*}
According to the previous inequality, it remains now to prove that 
$$
\limsup_{A\to \infty} \inf_{x\in I}(f(x) + A\vee g(x) \wedge (-A))  \le \inf_{x\in I} (f(x) + g(x)).
$$
One can suppose that $\inf_{x\in I} (f(x)+ g(x)) < \infty$ because the claim is trivial otherwise. For all $A>0$, all $x\in I$, we have
\begin{equation}\label{eq:majinfsup}
f(x) + A\wedge g(x) \vee (-A) \le f(x) + g(x) \vee (-A) = (f(x) + g(x)) \vee (f(x) - A).
\end{equation}
By defintion of the infimum, for every $\e >0$, there exists $x_\e \in I$ such that $f(x_\e) + g(x_\e) \le \inf_{x\in I} (f(x) + g(x)) + \e$. This implies that for all $\e >0$,
$$
\inf_{x\in I} [(f(x)+g(x))\vee (f(x) - A)] \le [(f(x_\e)+g(x_\e))\vee (f(x_\e) - A)] \le \Big( \inf_{x\in I} (f(x) + g(x)) + \e \Big) \vee (f(x_\e) - A).
$$
Notice that $f(x_\e)<\infty$ (as $g(x_{\e})$ is finite by assumption). Hence we get, by letting $A\to \infty$,
$$
\limsup_{A\to \infty}\inf_{x\in I} [(f(x)+g(x))\vee (f(x) - A)]  \le \inf_{x\in I} (f(x) + g(x)) + \e.
$$
Combining this with \eqref{eq:majinfsup} and letting $\e \to 0$, we conclude.

\end{proof}

\begin{lemma}\label{countable}
For any $x\in \gM$, the set $\cJ := \{ t\in [0,T] : x_t\ne x_{t^-}\}$ is countable.
\end{lemma}
\begin{proof}
Fix $x\in \gM$. It is sufficient to prove that for all $n\ge 1$, the set 
$$
\cJ_n := \Big\{ t\in [0,T] :\quad  d_{LP}(x_t,x_{t^-})>\frac1n \Big\}
$$
is finite, since $\cJ = \cup_{n\ge 1} \cJ_n$.

\vip

Fix $n\ge 1$. Suppose by contradiction that $\cJ_n$ is infinite. Then there exists a sequence $(t_k)_{k\ge 0}$ of elements of $\cJ_n$ and $t_0 \in [0,T]$ such that $t_k$ converges to $t_0$ with for all $k\ge 0$, $t_k> t_0$ or for all $k\ge 0$, $t_k\le t_0$. 

\vip

In the case where for all $k\ge 0$, $t_k> t_0$, the triangular inequality gives 
$$
d_{LP}(x_{t_k},x_{t_0}) + d_{LP}(x_{t_k^-},x_{t_0}) \ge \frac1n,
$$ 
by definition of $\cJ_n$. Since $x$ is c\`adl\`ag and for all $k\ge 0$, $t_k>t_0$, we can find a sequence $(\e_k)_{k\ge 0}$ such that $t_k-\e_k >t_0$ and $d_{LP}(x_{t_k-\e_k},x_{t_k^-}) \le 1/(2n)$. The later and the triangular inequality implies that
$$
d_{LP}(x_{t_k},x_{t_0}) + d_{LP}(x_{t_k-\e_k},x_{t_0}) \ge \frac{3}{2n},
$$
which is absurd by letting $k\to \infty$ since $x$ is c\`adl\`ag, $t_k-\e_k \to t_0$ as $k \to \infty$ and for all $k\ge 0$, $t_k-\e_k \ge t_0$. 

\vip

In the case where for all $k\ge 0$, $t_k\le t_0$, we can find a sequence $(\e_k)_{k\ge 0}$ such that 
$$
d_{LP}(x_{t_k-\e_k},x_{t_k^-}) \le \frac{1}{2n}
$$
and $\e_k \to 0$ as $k \to \infty$ which exists since $x$ is c\`adl\`ag. We get according to the triangular inequality
$$
d_{LP}(x_{t_k},x_{t_0^-}) + d_{LP}(x_{t_0^-},x_{t_k-\e_k}) + d_{LP}(x_{t_k-\e_k},x_{t_k^-}) \ge \frac1n.
$$
According to the definition of $(\e_k)_{k\ge 0}$, this implies that
$$
d_{LP}(x_{t_k},x_{t_0^-}) + d_{LP}(x_{t_0^-},x_{t_k-\e_k}) \ge \frac{1}{2n}.
$$
We conclude as before since the sequences $(x_{t_k})_{k\ge 0}$ and $(x_{t_k-\e_k})_{k\ge 0}$ converge to $x_{t_0^-}$. 
\end{proof}

\begin{lemma}\label{lemma:representationpoisson}
    If $(E,\cE,\ell)$ is a measured space with $\ell$ a $\sigma$-finite measure and if  $T>0$, 
    $$
    (\Omega, \cF,(\cF_t)_{t\in [0,T]},\PP)
    $$
    is a filtered probability space on which is defined a Poisson process $(N_t)_{t\in [0,T]}$ with (random) $(\cF_t)_{t\in [0,T]}$-adapted intensity $(\ell (A_s))_{s\in [0,T]}$ where for all $s\in [0,T]$, $A_s \in \cE$, then, even if it means to enlarge the probability space, it exists a Poisson point process $\overline N$ on $\rr_+\times E$ with intensity measure $\dd t \times \dd \ell$ such that
    $$
    \mbox{ for all } t\in [0,T], \quad N_t = \int_0^t \int_E \indiq_{x\in A_s} \overline{N}(\dd s, \dd x).
    $$
    \end{lemma}
    \begin{proof}
        Let $(E,\cE,\ell)$, $(N_t)_{t\ge 0}$ and $(A_s)_{s\in [0,T]}$ as above. Denote by $(T_i)_{i\ge0}$ the sequence of ordered jump time of $(N_t)_{t\ge0}$, where we set $T_i = T$ for $i$ large enough. We set 
        $$
        \mbox{ for all } t\in [0,T], \quad \overline N (\dd s,\dd x) = \sum_{T_i< T} \indiq_{\ell (A_{T_i})\ne 0}\delta_{(T_i, U_i)} + \indiq_{x\notin A_s} \hat N (\dd s, \dd x),
        $$
        where, knowing $(T_i)_{i\ge 0}$, the sequence $(U_i)_{i\ge 0}$ is constituted of independent random variables such that for all $i\ge 0$, the law of $U_i$ is distribut $\ell (A_{T_i})^{-1}\ell |_{A_{T_i}}$ if $\ell (A_{T_i}) \ne 0$, deterministically equal to some reference point $x_0\in E$ if $\ell (A_{T_i})=0$ and $\hat N$ is a Poisson point process with intensity measure $\dd t\times \ell$ independent from all the other variables.

        \vip
        If one succeed to show that $\overline N$ is a Poisson point process on $\rr_+\times E$ with intensity measure $\dd t \times \dd \ell$, it is sufficient to conclude since a.s.,  
        \begin{align*}
        \mbox{ for all } t\in [0,T], \quad N_t &=\int_0^t \indiq_{\ell (A_s)\ne 0}\dd N_s\\
        &= \int_0^t \int_E \indiq_{x\in A_s, \ell (A_s)\ne 0} \overline N (\dd s,\dd x)\\
        &= \int_0^t \int_E \indiq_{x\in A_s} \overline N (\dd s,\dd x),
       \end{align*}
        because a.s., $\int_0^T \indiq_{\ell (A_s)= 0}\dd N_s = \int_0^T \int_E \indiq_{x\in A_s, \ell (A_s)=0} \overline N (\dd s,\dd x) = 0$ since they are both non negative quantities with expectation equal to $0$.

        \vip
        We thus prove it now.  It is sufficient to show that for any measurable $f : \rr_+ \times E \to \rr_+$, 
        $$
        \E \Big[\int_{\rr_+\times E} f(s,x) \overline N (\dd s, \dd x)\Big] = \int_{\rr_+\times E} f(s,x) \dd s \ell (\dd x).
        $$
        Fix such a $f$. It is clear by definition of $\hat N$ that
         \begin{align}\label{eq:poisson1}
        \E \Big[\int_{\rr_+\times E} f(s,x)\indiq_{x\notin A_s} \hat N (\dd s, \dd x)\Big] = \E \Big[\int_{\rr_+\times E} \indiq_{x\notin A_s} f(s,x) \dd s \ell (\dd x)\Big].
      \end{align}
        Moreover, according to the definition of the sequence $(U_i)_{i\ge 0}$, we have
        $$
        \E \Big[\sum_{T_i \le T}\indiq_{\ell (A_{T_i})\ne 0}f(T_i,U_i)\Big] = \E \Big[\sum_{T_i \le T}\int_E \frac{\indiq_{x\in A_{T_i}, \ell (A_{T_i})\ne 0}}{\ell (A_{T_i})}f(T_i,x)\ell (\dd x)\Big].
        $$
        Then, by definition of the sequence $(T_i)_{i\ge0}$ we get
        \begin{align}\label{eq:poisson2}
        \E \Big[\sum_{T_i \le T}\indiq_{\ell (A_{T_i})\ne 0}f(T_i,U_i)\Big] &= \E \Big[\int_0^T\int_E \indiq_{x\in A_t, \ell (A_t) \ne 0}f(t,x)\dd t\ell (\dd x)\Big]\notag\\
        &=\E \Big[\int_0^T\int_E \indiq_{x\in A_t}f(t,x)\dd t\ell (\dd x)\Big].
       \end{align}
        We conclude by summing \eqref{eq:poisson1} and \eqref{eq:poisson2}.
    \end{proof}
\begin{lemma}\label{atom}
Let $(E,d)$ be a metric space and $\mM (E)$ the set of measures $\mu$ which are purely atomic, $\sigma$-finite on $E$ with for all $x\in E$, $\mu (\{x\}) \in \{0,1\}$. Let $\nu \in \mM (E)$ and a sequence $(\nu_n)_{n\ge 0}$ of elements of $\mM (E)$ such that $\nu_n \to \nu$ as $n\to \infty$ for the weak convergence topology. Then if $x\in E$ is such that $\nu (\{ x \}) = 1$, then then exists a sequence $(x_n)_{n\ge 0}$ of elements of $E$ such that $d(x_n,x)\to 0$ and $\hat\nu_n \to \hat\nu$ as $n\to \infty$, where
$$
\mbox{ for all } n\ge 0, \quad \hat\nu_n = \nu_n - \delta_{x_n} \quad \mbox{ and } \quad \hat \nu = \nu - \delta_x.
$$
\end{lemma}
\begin{proof}
First since $\nu (\{x\}) =1$, we get by the monotone convergence theorem that there exists $\rho>0$ such that
$\nu( B_d(x,\rho )) = 1$. Since the boundary of $B_d(x,\rho)$ is not charged by $\nu$, we get by the Portemanteau theorem that 
$$
\nu_n(B_d(x,\rho))\to 1 \mbox{ as } n\to \infty.
$$
Since for all $n\ge 0$, $\nu_n$ is a purely atomic measure with atoms of mass one, this means that there exists a sequence $(x_n)_{n\ge 0}$ of elements of $B_d(x,\rho)$ such that for $n$ large enough, $\nu_n (\{x_n\}) =1$ and $\nu_n$ does not charge a neighborhood of $x_n$. Applying the definition of the weak convergence of $\nu_n$ toward $\nu$ with the application 
$$
\varphi :  y \mapsto d(x,y)\wedge (\rho/2),
$$
we get that $x_n \to x$ as $n\to \infty$. This concludes the proof.
\end{proof}
We recall \eqref{eq:psi} and \eqref{eq:domainepsi} for the definitions of $\psi$ and $\cD_\psi$.
\begin{lemma}\label{lemma:contpoisson}
Let $M\in \nn^*$. If $(z,u) \in \cZ_M \times [0,1]$ with $z = (m, \rho, w,\nu)$ is such that 
$$
\nu (\{ (s,i,k,r) : (i,k,r) \in \cD_\psi \}) = 0
$$
and $(z_n,u_n)_{n\ge 0}$ is a sequence of elements of $\cZ_M \times [0,1]$ such that $z_n \to z$ and $u_n \to u$ as $n\to \infty$, then

\vip

(i) there exists a sequence $(t_p)_{p\ge 0}$ of elements of $[0,T]$ such that for all $t\in [0,T]\setminus \{ t_p, p\ge 0\}$, for all $K\in \nn\cup \{\infty\}$, $ P^{K}_t(z_n) \to P^{K}_t(z)$ as $n\to \infty$, where we recall
\begin{gather*}
\mbox{ for all } K\in \nn, \quad P^{K}_t : z=(m',\rho',w',\nu') \mapsto  \int_0^t \int_{\cD_M}\indiq_{r<K} \psi (i,k,r) \nu'(\dd s,\dd i,\dd k , \dd r),
\end{gather*}
and we set $P^\infty_t = P_t$,

\vip

(ii) for all $A>0$ such that $A+u \notin \cA^2_z$, $\tau^2_A(z_n,u_n) \to \tau^2_A(z,u)$ as $n\to \infty$, where
$$
\cA^2_z = \Big\{ c\in \rr_+ : \mbox{ it exists } t\in [0,T] \mbox{ such that } P_t(z) = c \Big\},
$$

\vip

(iii) for all $A>0$ such that $A+u \notin \cA^2_z$, we have for all $K\in \nn\cup \{\infty\}$, all $t\in [0,T]\setminus \{ t_p, p\ge 0\}$ (with $(t_p)_{p\ge 0}$ defined in (i)), 
$$
P^{K}_{t\wedge\tau^2_A(z_n,u_n)}(z_n) \to P^{K}_{t\wedge\tau^2_A(z,u)}(z)\quad \mbox{ and } \quad P^{K}_{(t\wedge\tau^2_A(z_n,u_n))^-}(z_n) \to P^{K}_{(t\wedge\tau^2_A(z,u))^-}(z) \quad \mbox{ as } n\to \infty.
$$
\end{lemma}
\begin{proof}
The point (i) is easy since by hypothesis,
$$
\nu (\{ (s,i,k,r) : (i,k,r)\in \cD_\psi \}) = 0,
$$
and $\nu$ has only a countable number of dirac masses, so that, there exists a sequence $(t_p)_{p\ge 0}$ of elements of $[0,T]$ such that for all $t\in [0,T]\setminus \{t_p, p\ge 0\}$, for all $K\in \nn\cup\{\infty\}$, the map
$$
(s,i,k,r) \mapsto \indiq_{s\le t}\indiq_{r< K} \psi (i,k,r),
$$
is $\nu$-a.e. continuous, which concludes.

\vip

Let us prove point (ii). Fix $\e >0$ and $A>0$ such that $A+u \notin \cA^2_z$. Let $t \in (\tau^2_A(z,u) - \e, \tau^2_A(z,u))$ such that $t\notin \{ t_p,p\ge 0\}$. Then according to the point (i) with $K = \infty$, $P_t(z_n) \to P_t(z)< A+u$ as $n\to \infty$. Since for all $n\ge 0$, $P_\cdot(z_n)$ is a non-decreasing application, this implies that $ \tau^2_A(z,u) - \e \le t \le \tau^2_A(z_n,u)$ for $n$ large enough.  In the same spirit, take $t\in (\tau^2_A(z,u),\tau^2_A(z,u)+\e)$ such that $t\notin \{ t_p,p\ge 0\}$, we get that
$$
P_t(z_n) \to P_t(z)\quad \mbox{ as } n\to \infty.
$$ 
Since $A+u \notin \cA^2_z$, we get that $P_t(x) > A+u$, so that
so that $\tau^2_A(z_n,u_n) \le t \le \tau^2_A(z,u)+\e$. All in all, we get that $|\tau^2_A(z_n,u_n) - \tau^2_A(z,u)| \le \e$ if $n$ is large enough, which concludes.

\vip

Let us prove point (iii). According to (ii), it is sufficient to prove that for $K\in \nn\cup\{\infty\}$, $A>0$ fixed such that $A+u \notin \cA^2_z$, 
$$
P^K_{\tau^2_A(z_n,u_n)}(z_n) \to P^K_{\tau^2_A(z,u)}(z) \quad \mbox{ and } \quad P^K_{(\tau^2_A(z_n,u_n))^-}(z_n) \to P^K_{(\tau^2_A(z,u))^-}(z)  \quad \mbox{ as } n\to \infty.
$$
By definition of $\tau^2_A$, there exists $(i_0,k_0,r_0)\in \cU_M\times \ig 0,M\id\times \rr_+$ such that $\nu(\{i_0\}\times\{k_0\}\times \{\tau^2_A(z,u)\}\times \{r_0\}) =1$. Applying Lemma \ref{atom}, we get the existence of a sequence $(s_n,i_n,k_n,r_n)_{n\ge 0}$ of elements of $[0,T]\times \cD_M$ such that 
\begin{gather*}
(s_n,i_n,k_n,r_n) \to (\tau^2_A(z,u),i_0,k_0,r_0)\quad \mbox{ as } n\to \infty,\\
\mbox{ for all } n\ge 0, \quad \nu_n(\{ s_n\}\times\{i_n\}\times \{ k_n\}\times  \{ r_n\}) = \nu(\{ \tau^2_A(z,u)\}\times\{i_0\}\times \{ k_0\}\times  \{ r_0\}) = 1,\\
\hat \nu_n := \nu_n - \delta_{(s_n,i_n,k_n,r_n)} \to \hat \nu := \nu - \delta_{(\tau^2_A(z,u),i_0,k_0,r_0)}\quad \mbox{ as } n\to \infty.
\end{gather*}
Writting $z = (m, \rho,w,\nu)$ and for all $n\ge 0$, $z_n =(m_n,\rho_n,w_n,\nu_n)$, we set 
\begin{gather*}
    \hat z = (m,\rho,w,\hat\nu),\\
    \hat z_n = (m_n,\rho_n,w_n,\hat\nu_n).
\end{gather*}
Fix $K\in \nn\cup\{ \infty\}$. We get that
\begin{align}\label{eq:cvb}
P^{K}_{\tau^2_A(z_n,u_n)}(z_n) = P^{K}_{\tau^2_A(z_n,u_n)}(\hat z_n) + \indiq_{r_n< K}\psi (i_n,k_n,r_n).
\end{align}
Fix $\e >0$. Since $\tau^2_A(z_n,u_n) \to \tau^2_A (z,u)$ as $n\to \infty$ according to point (ii), for all $n$ large enough we get
$$
|P^{K}_{\tau^2_A(z_n,u_n)}(\hat z_n) - P^{K}_{\tau^2_A(z,u)} (\hat z_n) | \le \int_0^T\int_{\cD_M} \indiq_{r\le K} \indiq_{[\tau^2_A(z,u)-\e,\tau^2_A(z,u)+\e]}(s) \psi (i,k,r) \hat \nu_n(\dd s,\dd i,\dd k,\dd r).
$$
This gives by weak convergence of $\hat\nu_n$ towards $\hat\nu$ and the Portemanteau Theorem,
\begin{align*}
\limsup_{n\to \infty} |P_{\tau^2_A(z_n,u_n)}&(\hat z_n) - P_{\tau^2_A(z,u)} (\hat z_n) | \\
&\le\int_0^T\int_{\cD_M} \indiq_{r\le K} \indiq_{[\tau^2_A(z,u)-\e,\tau^2_A(z,u)+\e]}(s)\psi (i,k,r) \hat \nu (\dd s,\dd i, \dd k, \dd r),
\end{align*}
and this quanity vanishes as $\e \to 0$ since $\hat \nu (\{ \tau^2_A(z,u)\}\times \cD_M) = 0$ by definition of $\hat \nu$ and thanks to the monotone convergence theorem. We end up with
\begin{align}\label{eq:vbn}
P^{K}_{\tau^2_A(z_n,u_n)}(\hat z_n) -P^{K}_{\tau^2_A(z,u)}(\hat z_n)  \to 0 \quad \mbox{ as } n\to \infty.
\end{align}

\vip

Moreover, we have that 
\begin{align}\label{eq:xcv}
P^{K}_{\tau^2_A(z,u)}(\hat z_n) \to P^{K}_{\tau^2_A(z,u)}(\hat z) \quad \mbox{ as } n\to \infty.
\end{align} 
because of the mapping convergence theorem since $\hat\nu_n \to \hat \nu$ and 
$$
(s,i,k,r) \mapsto \indiq_{s\le \tau^2_A(z,a)}\indiq_{r\le K} \psi (i,k,r)
$$
is $\hat\nu$-a.e. continuous.

\vip

Observe that since
\begin{gather*}
    P^{K}_{\tau^2_A(z^n,u^n)}(\hat z_n) = P^{K}_{(\tau^2_A(z^n,u^n))^-}(z_n) \quad \mbox{ and } \quad P^{K}_{\tau^2_A(z,u)}(\hat z) = P^{K}_{(\tau^2_A(z,u))^-}(z),
\end{gather*}
\eqref{eq:vbn} and \eqref{eq:xcv} gives that $P^{K}_{(\tau^2_A(z^n,u^n))^-}(z_n) \to P^{K}_{(\tau^2_A(z,u))^-}(z)$ as $n\to \infty$.

\vip

Finally, we conclude for the other convergence gathering \eqref{eq:cvb}, \eqref{eq:vbn},\eqref{eq:xcv} and the fact that $(s_n,i_n,k_n,r_n) \to (\tau^2_A(z,a),i_0,k_0,r_0)$ as $n\to \infty$ and that $(i_0,k_0,r_0)\notin \cD_\psi$ by hypothesis.

\end{proof}

\printbibliography

@book{BansayeMeleard2015,
  author    = {Bansaye, Vincent and M{\'e}l{\'e}ard, Sylvie},
  title     = {Stochastic Models for Structured Populations:
               Scaling Limits and Long Time Behavior},
  publisher = {Springer International Publishing},
  year      = {2015},
  series    = {Mathematical Biosciences Institute Lecture Series},
  volume    = {1.4},
  isbn      = {978-3-319-21710-9},
  doi       = {10.1007/978-3-319-21711-6}
}

@article{baradat_lavenant_2025,
  author  = {Baradat Aymeric, Lavenant, Hugo},
  title   = {Regularized unbalanced optimal transport as entropy minimization with respect to branching {Brownian} motion},
  journal = {Ast{\'e}risque},
  volume  = {458},
  pages   = {1--194},
  year    = {2025}
}

@article{grau2026generative,
  title={Generative Modeling via Nonlinear Schrodinger Bridges and Branching Diffusions},
  author={Grau, Mathias and Henry-Labord{\`e}re, Pierre},
  journal={arXiv preprint arXiv:2610.29476},
  year={2026}
}

@article{bdf,
  author  = {Budhiraja, Amarjit and Dupuis, Paul and Fischer, Markus},
  title   = {Large deviation properties of weakly interacting processes via weak convergence methods},
  journal = {The Annals of Probability},
  volume  = {40},
  number  = {1},
  pages   = {74--102},
  year    = {2012},
  doi     = {10.1214/10-AOP616}
}

@article{bdm,
  author  = {Budhiraja, Amarjit and Dupuis, Paul and Maroulas, Vasileios},
  title   = {Variational representations for continuous time processes},
  journal = {Annales de l'Institut Henri Poincar{\'e}, Probabilit{\'e}s et Statistiques},
  volume  = {47},
  number  = {3},
  pages   = {725--747},
  year    = {2011},
  doi     = {10.1214/10-AIHP382}
}

@article{boue1998variational,
  title={A variational representation for certain functionals of Brownian motion},
  author={Bou{\'e}, Michelle and Dupuis, Paul},
  journal={The Annals of Probability},
  volume={26},
  number={4},
  pages={1641--1659},
  year={1998},
  publisher={Institute of Mathematical Statistics}
}

@article{jc,
  author  = {Claisse, Julien and Kang, Jiazhi and Tan, Xiaolu},
  title   = {On {McKean--Vlasov} branching diffusion processes},
  journal = {Journal of Applied Probability},
  pages   = {1--25},
  year    = {2026},
  doi     = {10.1017/jpr.2026.10097}
}

@article{demircigiltomasevic2025convergence,
  author  = {Demircigil, Mete and Tomasevic, Milica},
  title   = {Convergence and Wave Propagation for a System of Branching Rank-Based Interacting Brownian Particles},
  journal = {arXiv preprint arXiv:2505.08563},
  year    = {2025},
  doi     = {10.48550/arXiv.2505.08563}
}

@book{d,
  author    = {Dudley, R. M.},
  title     = {Real Analysis and Probability},
  series    = {Cambridge Studies in Advanced Mathematics},
  volume    = {74},
  edition   = {2},
  publisher = {Cambridge University Press},
  address   = {Cambridge},
  year      = {2002}
}

@book{bde,
  author    = {Dupuis, Paul and Ellis, Richard S.},
  title     = {A Weak Convergence Approach to the Theory of Large Deviations},
  series    = {Wiley Series in Probability and Statistics},
  publisher = {John Wiley \& Sons},
  address   = {New York},
  year      = {1997},
  doi       = {10.1002/9781118165904}
}

@book{ek,
  author    = {Ethier, Stewart N. and Kurtz, Thomas G.},
  title     = {Markov Processes: Characterization and Convergence},
  series    = {Wiley Series in Probability and Mathematical Statistics},
  publisher = {John Wiley \& Sons},
  address   = {New York},
  year      = {1986}
}

@article{FontbonaMeleard2015,
  author  = {Fontbona, Joaquin and M{\'e}l{\'e}ard, Sylvie},
  title   = {Non Local Lotka-Volterra System with
             Cross-Diffusion in an Heterogeneous Medium},
  journal = {Journal of Mathematical Biology},
  year    = {2015},
  volume  = {70},
  number  = {4},
  pages   = {829--854},
  doi     = {10.1007/s00285-014-0781-z}
}

@article{FontbonaMunoz2022,
  author  = {Fontbona, Joaquin and
             Mu{\~n}oz-Hern{\'a}ndez, Felipe},
  title   = {Quantitative Mean-Field Limit for
             Interacting Branching Diffusions},
  journal = {Electronic Journal of Probability},
  year    = {2022},
  volume  = {27},
  pages   = {1--32},
  doi     = {10.1214/22-EJP874}
}

@article{FournierMeleard2004,
  author  = {Fournier, Nicolas and M{\'e}l{\'e}ard, Sylvie},
  title   = {A Microscopic Probabilistic Description of a
             Locally Regulated Population and Macroscopic
             Approximations},
  journal = {The Annals of Applied Probability},
  year    = {2004},
  volume  = {14},
  number  = {4},
  pages   = {1880--1919},
  doi     = {10.1214/105051604000000882}
}

@book{jpbmart,
  author    = {Jacod, Jean},
  title     = {Calcul Stochastique et Probl{\`e}mes de Martingales},
  series    = {Lecture Notes in Mathematics},
  volume    = {714},
  publisher = {Springer},
  address   = {Berlin},
  year      = {1979},
  doi       = {10.1007/BFb0064907}
}

@book{js,
  author    = {Jacod, Jean and Shiryaev, Albert N.},
  title     = {Limit Theorems for Stochastic Processes},
  series    = {Grundlehren der mathematischen Wissenschaften},
  volume    = {288},
  edition   = {2},
  publisher = {Springer},
  address   = {Berlin},
  year      = {2003},
  doi       = {10.1007/978-3-662-05265-5}
}

@book{kal,
  author    = {Kallenberg, Olav},
  title     = {Foundations of Modern Probability},
  series    = {Probability Theory and Stochastic Modelling},
  volume    = {99},
  edition   = {3},
  publisher = {Springer},
  address   = {Cham},
  year      = {2021},
  doi       = {10.1007/978-3-030-61871-1}
}

@unpublished{leonard_orlicz,
  author = {L{\'e}onard, Christian},
  title  = {Orlicz spaces},
  note   = {Unpublished manuscript / Work in progress},
  url    = {https://www.academia.edu/9899637/ORLICZ_SPACES}
}

@book{r,
  author    = {Rachev, Svetlozar T.},
  title     = {Probability Metrics and the Stability of Stochastic Models},
  publisher = {John Wiley \& Sons},
  address   = {Chichester},
  year      = {1991}
}

@book{rock,
  author    = {Rockafellar, R. Tyrrell},
  title     = {Convex Analysis},
  series    = {Princeton Mathematical Series},
  volume    = {28},
  publisher = {Princeton University Press},
  address   = {Princeton},
  year      = {1970}
}

@article{kharroubiStochasticTargetProblem2024,
	title = {A stochastic target problem for branching diffusions},
	author = {Kharroubi, Idris and Ocello, Antonio},
	journal = {Stochastic Processes and their Applications},
	volume = {170},
	year = {2024},
	url = {https://hal.archives-ouvertes.fr/hal-03695036},
}

@misc{claisseMcKeanVlasovBranchingDiffusion2024,
	title = {On {McKean}-{Vlasov} {Branching} {Diffusion} {Processes}},
	author = {Claisse, Julien and Kang, Jiazhi and Tan, Xiaolu},
	year = {2024},
	eprint = {2404.12964},
	archivePrefix = {arXiv},
	url = {https://arxiv.org/abs/2404.12964},
}

@misc{claisseOptimalControlMcKeanVlasov2025,
	title = {Optimal {Control} of {McKean}-{Vlasov} {Branching} {Diffusion} {Processes}},
	author = {Claisse, Julien and Kang, Jiazhi and Lan, Tianxu and Tan, Xiaolu},
	year = {2025},
	eprint = {2512.00633},
	archivePrefix = {arXiv},
	url = {https://arxiv.org/abs/2512.00633},
}

@incollection{sznitman2006topics,
  title={Topics in propagation of chaos},
  author={Sznitman, Alain-Sol},
  booktitle={Ecole d'{\'e}t{\'e} de probabilit{\'e}s de Saint-Flour XIX—1989},
  pages={165--251},
  year={2006},
  publisher={Springer}
}

@misc{caoQuantitativeWeakPropagation2026,
	title = {Quantitative weak propagation of chaos for {McKean}-{Vlasov} branching diffusion processes},
	author = {Cao, Wenjing and Ren, Zhenjie and Tan, Xiaolu},
	year = {2026},
	eprint = {2601.08330},
	archivePrefix = {arXiv},
	url = {https://arxiv.org/abs/2601.08330},
}

@book{athreyaBranchingProcesses1972,
	title = {Branching {Processes}},
	author = {Athreya, Krishna B. and Ney, Peter E.},
	publisher = {Springer},
	address = {Berlin, Heidelberg},
	year = {1972},
}

@incollection{tanaka1984limit,
  title={Limit theorems for certain diffusion processes with interaction},
  author={Tanaka, Hiroshi},
  booktitle={North-Holland Mathematical Library},
  volume={32},
  pages={469--488},
  year={1984},
  publisher={Elsevier}
}

@article{chaintron2022propagationii,
  title={Propagation of chaos: A review of models, methods and applications.II. Applications},
  author={Chaintron, Louis-Pierre and Diez, Antoine},
  journal={Kinetic and Related Models},
  volume={15},
  number={6},
  pages={1017--1173},
  year={2022},
  publisher={Kinetic and Related Models}
}

@article{backhoff2020mean,
  title={The mean field Schr{\"o}dinger problem: ergodic behavior, entropy estimates and functional inequalities: J. Backhoff et al.},
  author={Backhoff, Julio and Conforti, Giovanni and Gentil, Ivan and L{\'e}onard, Christian},
  journal={Probability Theory and Related Fields},
  volume={178},
  number={1},
  pages={475--530},
  year={2020},
  publisher={Springer}
}

@article{Schr32,
 author               = {Schr\"odinger, Erwin},
 doi                  = {http://dx.doi.org/10.1016/j.spa.2005.04.010},
 issn                 = {0304-4149},
 journal              = {Annales de l'Institut Henri Poincar\'e},
 volume               = {2},
 number               = {4},
 pages                = {269 - 310},
 title                = {La th\'eorie relativiste de l'\'electron et l'interpr\'etation de la m\'ecanique quantique},
 url                  = {http://www.sciencedirect.com/science/article/pii/S0304414905000633},
 year                 = {1932},
 }

@article{LeoSch,
 author               = {L{\'e}onard, Christian},
 doi                  = {10.3934/dcds.2014.34.1533},
 issn                 = {1078-0947},
 journal              = {Discrete and Continuous Dynamical Systems},
 number               = {4},
 pages                = {1533-1574},
 title                = {A survey of the {S}chrödinger problem and some of its connections with optimal transport},
 url                  = {http://aimsciences.org/journals/displayArticlesnew.jsp?paperID=9020},
 volume               = {34},
 year                 = {2014},
 }

@article{chaintron2022propagation,
  title={Propagation of chaos: a review of models, methods and applications. I. Models and methods},
  author={Chaintron, Louis-Pierre and Diez, Antoine},
  journal={arXiv preprint arXiv:2203.00446},
  year={2022}
}

@article{dawsont1987large,
  title={Large deviations from the McKean-Vlasov limit for weakly interacting diffusions},
  author={Dawsont, Donald A and G{\"a}rtner, J{\"u}rgen},
  journal={Stochastics: An International Journal of Probability and Stochastic Processes},
  volume={20},
  number={4},
  pages={247--308},
  year={1987},
  publisher={Taylor \& Francis}
}
\end{document}